\documentclass[10pt,reqno,oneside]{amsart}
\usepackage[a4paper,hmargin=0.64in,top=0.62in,bottom=0.64in,headheight=14pt,headsep=13pt]{geometry}
\usepackage{amsmath,amssymb,amsthm,mathtools,enumitem}
\usepackage[expansion=false]{microtype}
\setlist{leftmargin=*,itemsep=0pt,topsep=2pt,parsep=0pt}
\makeatletter
\renewenvironment{proof}[1][\proofname]{\par\pushQED{\qed}%
 \normalfont\topsep3\p@\@plus2\p@\relax
 \trivlist\item[\hskip\labelsep\itshape #1\@addpunct{.}]\ignorespaces
}{\popQED\endtrivlist\@endpefalse}
\makeatother
\usepackage[hidelinks,pdfencoding=auto]{hyperref}
\hypersetup{pdftitle={Almost everywhere convergence of fractional Schrodinger means}}
\newtheoremstyle{compactplain}{4pt plus 1pt minus 1pt}{4pt plus 1pt minus 1pt}
 {\itshape}{}{\bfseries}{.}{.5em}{}
\theoremstyle{compactplain}
\newtheorem{thm}{Theorem}[section]

\newtheorem{lem}[thm]{Lemma}

\newtheorem{proposition}[thm]{Proposition}
\newtheorem{lemma}[thm]{Lemma}
\newtheorem{corollary}[thm]{Corollary}
\newtheoremstyle{compactremark}{4pt plus 1pt minus 1pt}{4pt plus 1pt minus 1pt}
 {\normalfont}{}{\itshape}{.}{.5em}{}
\theoremstyle{compactremark}
\newtheorem{remark}[thm]{Remark}
\theoremstyle{plain}

\newcommand{\R}{\mathbb R}
\newcommand{\one}{\mathbf 1}
\newcommand{\wh}{\widehat}
\newcommand{\supp}{\operatorname{supp}}
\newcommand{\dd}{\,d}
\numberwithin{equation}{section}

\newcommand{\eps}{\varepsilon}
\newcommand{\EE}{\mathcal E}
\newcommand{\ind}{\mathbf 1}
\allowdisplaybreaks[3]
\newcommand{\dist}{\operatorname{dist}}
\newcommand{\diam}{\operatorname{diam}}

\title[Fractional Schr\"odinger means in the plane]{Almost everywhere convergence of fractional\\ Schr\"odinger means in the plane}
\author[J. Chen, D. Fan, Z. Liu, and D. Zheng]{Jiecheng Chen, Dashan Fan, Ziyao Liu, and Dang Zheng}
\hypersetup{pdftitle={Almost everywhere convergence of fractional Schrodinger means in the plane},
 pdfauthor={Jiecheng Chen, Dashan Fan, Ziyao Liu, and Dang Zheng}}
\date{}
\makeatletter
\renewcommand{\@setauthors}{%
  \vskip 3.96bp\relax
  \nointerlineskip\hbox to\textwidth{\hfil\normalfont\scriptsize\MakeUppercase{\authors}\hfil}%
  \vskip -5.66bp\relax
}%
\makeatother
\begin{document}
\begin{abstract}
Let $0<\alpha<1$. We prove that the fractional Schr\"odinger means $e^{it|D|^\alpha}f$ converge to
$f$ almost everywhere as $t\to0$ for every $f\in H^{\alpha/3}(\R^2)$ by a global strong $L^2$ maximal estimate.
We also construct a function
$f\in\bigcap_{s<\alpha/3}H^s(\R^2)$ and a sequence $t_k\downarrow0$ such that
$\limsup_{k\to\infty}|e^{it_k|D|^\alpha}f(x)|=\infty$ for almost every $x\in\R^2$.

\end{abstract}
\maketitle
\setlength{\abovedisplayskip}{4pt plus 2pt minus 1pt}
\setlength{\belowdisplayskip}{4pt plus 2pt minus 1pt}
\setlength{\abovedisplayshortskip}{2pt plus 1pt}
\setlength{\belowdisplayshortskip}{3pt plus 2pt minus 2pt}

\section{Introduction}
Let $0<\alpha<1$, $s_*=\alpha/3$ and $\phi(\xi)=|\xi|^\alpha$. For $f\in\mathcal S(\R^2)$,
\begin{align*}
 \wh f(\xi)&=\int_{\R^2}e^{-ix\cdot\xi}f(x)\dd x,&
 \wh{U_tf}(\xi)&=e^{it\phi(\xi)}\wh f(\xi),\\
 \wh{S_Lf}(\xi)&=\one_{\{|\xi|\le L\}}\wh f(\xi),&
 \|f\|_{H^s}&=\|(1+|D|^2)^{s/2}f\|_2 .
\end{align*}
Here $\|\cdot\|_p=\|\cdot\|_{L^p(\R^2)}$, $\langle x\rangle=(1+|x|^2)^{1/2}$.
Plancherel extends $U_t$ to $L^2$.

For the quadratic phase $|\xi|^2$, Carleson \cite{Carleson} proved one-dimensional convergence
at $s=1/4$; Dahlberg and Kenig \cite{DK} showed failure for $s<1/4$. Sj\"olin \cite{Sjolin}
and Vega \cite{Vega} obtained convergence for $s>1/2$ in higher dimensions. For the local maximal estimate,
$s\ge n/(2(n+1))$ is necessary by Bourgain \cite{BourgainMax}, and strict inequality suffices by Du, Guth and Li \cite{DGL} for $n=2$ and Du and Zhang \cite{DZ} for $n\ge3$.
For $|\xi|^\alpha$ with $\alpha>1$ in the plane, Cho and Ko \cite{CK} give convergence for $s>1/3$.

For $0<\alpha<1$ in the plane,
\[
 \det\nabla^2\phi(\xi)=\alpha^2(\alpha-1)|\xi|^{2\alpha-4}<0
 \qquad(\xi\ne0).
\]
Negative curvature here does not give the same threshold as the saddle phase
$\xi_1^2-\xi_2^2$, for which the sharp pointwise convergence range is $s\ge1/2$ \cite{RVV}.
For $|\xi|^\alpha$, Sobolev embedding in time gives convergence for $s>\alpha/2$ \cite{Cow}.
Walther obtained a global maximal estimate for $s>\alpha/4$ in one dimension \cite{WalConcave}
and a local estimate in higher dimensions for radial $f$ and $s$ just above $\alpha/4$
\cite[Theorem C]{Wal}.

\begin{thm}\label{main}
Let \(0<\alpha<1\). For every \(f\in H^{\alpha/3}(\R^2)\), \(U_tf\) has a representative
continuous in \(t\in[0,1]\) for almost every \(x\), and
\begin{equation}\label{mainmax}
 \left\|\sup_{0<t<1}|U_tf|\right\|_2\le C_\alpha\|f\|_{H^{\alpha/3}}.
\end{equation}
\[
 \lim_{t\downarrow0}U_tf(x)=f(x)\qquad\text{for a.e. }x\in\R^2.
\]
\end{thm}
\begin{thm}\label{divergence}
There exist a function
\[
 f\in\bigcap_{s<\alpha/3}H^s(\R^2),\qquad f\notin H^{\alpha/3}(\R^2),
\]
and a sequence $t_k\downarrow0$ such that
\begin{equation}\label{blowup}
 \limsup_{k\to\infty}|U_{t_k}f(x)|=\infty\qquad\text{for a.e. }x\in\R^2.
\end{equation}
\[
 \lim_{L\to\infty}U_tS_Lf(x)=U_tf(x)
 \quad\bigl(t\in\{0\}\cup\{t_k:k\ge1\},\ \text{a.e. }x\in\R^2\bigr).
\]
\end{thm}
The sharp range is $s\ge\alpha/3$, without radiality or angular restrictions.
For prescribed sequences of times, see Dimou and Seeger \cite{DS} in dimension one
and Cho, Ko, Koh and Lee \cite{CKKL} for fractional Schr\"odinger means in higher dimensions.

For $j\ge0$ write
\[
 N_j=2^j,\qquad A_j=\{\xi:N_j\le|\xi|<2N_j\},\qquad
 \wh{P_j f}=\one_{A_j}\wh f .
\]
Write
\[
 E_\psi g(x,t)=\int e^{i(x\cdot\xi+t\psi(\xi))}g(\xi)\dd\xi,\qquad \phi_0=\phi .
\]
The endpoint proof uses the single-annulus estimate and reconstruction in
Lemma~\ref{epapp:thm:annulus} and the separated-annuli estimate in
Proposition~\ref{epapp:mixed:cross}.

\setlength{\abovedisplayskip}{3.5pt plus 1.5pt minus 1pt}
\setlength{\belowdisplayskip}{3.5pt plus 1.5pt minus 1pt}
\setlength{\jot}{2pt}
\linespread{0.95}\selectfont
\section{Some lemmas}\label{epapp:endpoint:aux}
Write $\phi_0(\xi)=|\xi|^\alpha$ and
\[
 \EE_R g(X,s)=R E_{\phi_0}g(RX,Rs),\qquad
 \nu=\nu_\tau=(X\mapsto(X,\tau(X)))_\#dX,\qquad
 \mu=R^2(z\mapsto Rz)_\#\nu ,
\]
for a measurable $\tau:\R^2\to[0,1]$. Thus $\mu(B(z,r))\lesssim r^2$ and $\supp\mu\subset\R^2\times[0,R]$.
The constants in $\lesssim$ may depend on $\alpha$, the fixed frequency domains and the indicated tolerances.
Partitions are half-open; frequency supports in measurable patches are understood up to null sets.

\subsection{Measures and frequency partitions}\label{epapp:sec:plates}

\begin{lemma}[A square estimate on a time slab]\label{epapp:thm:frac}
Let $R\ge2$ and let $\mu$ be a positive Borel measure supported in $|t|\le C_0 R$. Suppose that
\begin{equation}\label{epapp:eq:plgrowth}
 \mu(B(y,r))\le C_\mu r^2\qquad (y\in\R^3,\ r\ge1).
\end{equation}
If $g$ is supported in a fixed compact annulus $0<a\le|\xi|\le b<\infty$, then for every $\varepsilon>0$,
\begin{equation}\label{epapp:eq:fractal}
 \int |E_{\phi_0}g|^2\,d\mu
 \lesssim_{\alpha,a,b,C_0,\varepsilon}
 C_\mu R^{2/3+\varepsilon}\|g\|_2^2 .
\end{equation}
The bound is uniform in the spatial diameter of the support of the measure and in translations of
the time interval.
\end{lemma}

Time translation replaces $g$ by $e^{it_0\phi_0}g$.

On a sufficiently small initial patch choose $c>0$ with
$\phi=c\phi_0$ and $1/2\le|\det D^2\phi|\le2$. The map $D_c(x,t)=(x,t/c)$ sends a unit normal $n$ to
$D_c^{-\mathsf T}n/|D_c^{-\mathsf T}n|$. Both maps are uniformly bi-Lipschitz in their respective metrics;
on unoriented directions use $\operatorname{dist}_{\pm}(n,n')=\min\{|n-n'|,|n+n'|\}$.

Write $\xi=\varrho\omega$, where $|\omega|=1$, and let $\omega^\perp$ be the vector obtained by
rotating the unit radial vector counterclockwise through $\pi/2$. Set
\begin{equation}\label{epapp:eq:zeronormals}
 v_\pm(\xi)=\frac{\omega\pm\sqrt{1-\alpha}\,\omega^\perp}{\sqrt{2-\alpha}},
 \qquad
 n_\pm(\xi)=
 \frac{(v_\pm(\xi),\,\nabla\phi(\xi)\cdot v_\pm(\xi))}
      {|(v_\pm(\xi),\,\nabla\phi(\xi)\cdot v_\pm(\xi))|}.
\end{equation}
The $v_\pm$ are the two unoriented solutions of $D^2\phi(\xi)[v,v]=0$. For $n_\pm=(n_\pm',n_{\pm,3})$,
\[
 \frac{n_\pm'}{|n_\pm'|}=\operatorname{Rot}_{\pm\vartheta}\omega,\qquad
 \frac{n_{\pm,3}}{|n_\pm'|}=\frac{c\alpha}{\sqrt{2-\alpha}}\,\varrho^{\alpha-1},
 \qquad \vartheta=\arctan\sqrt{1-\alpha}.
\]
The radial derivative of the second ratio is bounded away from zero in modulus.
Thus $\xi\mapsto n_\pm(\xi)$ is bi-Lipschitz on the fixed annulus.

We use one selection argument for slabs and long plates. In a cell $C$ of mass at most $M_C$,
successively choose a test set $P_\ell$ carrying at least half the supremal remaining mass, remove
it, and record its label on the removed part. If $C_M=C\setminus\bigcup_{\ell\le M}P_\ell$, then
\[
 M\mu(P\cap C_M)\le 2 M_C
 \quad\Longrightarrow\quad
 \mu\{P\cap C:\operatorname{dist}(\operatorname{record},\operatorname{label}(P))\ge\delta\}
 \le 2M_C/M+\sum_{\substack{\ell\le M\\
        \operatorname{dist}(\operatorname{label}(P_\ell),\operatorname{label}(P))\ge\delta}}
          \mu(P\cap P_\ell).
\]
The first term includes all points not removed by step $M$. Use a fixed label on the final remainder
or when the supremum is zero. The construction is measurable and independent of $\delta$.

\begin{lemma}[A choice of normal for plane neighborhoods]\label{epapp:lem:plgreedy}
Fix $1\le H\le D$ and a cube of side $D$. Denote the cube by $B$. There is a measurable field of
unoriented unit vectors $n_{H,D}(y)$ with the following property. For every unit vector $n$, every
real $b$ and every $0<\beta\le1$, the slab $T=T(n,b)=\{y:|y\cdot n-b|\le H\}$ satisfies
\begin{equation}\label{epapp:eq:plgreedy}
 \mu\{y\in B\cap T:
        \operatorname{dist}_{\pm}(n,n_{H,D}(y))\ge\beta\}
 \lesssim D^2\min\{1,(D\beta/H)^{-1/2}\}.
\end{equation}
\end{lemma}
\begin{proof}
Apply the selection in $B$ to slabs labeled by their unoriented normals, with cutoff $\lceil D/H\rceil+1$.
For $D\beta\le H$ use $\mu(B)\lesssim D^2$. Otherwise two slabs with normals separated by $\beta$
intersect in $B$ inside a cylinder of radius $O(H/\beta)$ and length $O(D)$, hence have
intersection mass $O(DH/\beta)$. Taking $M=\lceil(D\beta/H)^{1/2}\rceil$ gives
\[
 D^2/M+MDH/\beta\lesssim D^2(D\beta/H)^{-1/2}.
\]
\end{proof}

For each dyadic $1\le H\le D\le R^2$, apply the lemma on the half-open $D$-grid, and use the same
$\mathcal N(y)=\{n_{H,D}(y):1\le H\le D\le R^2\text{ dyadic}\}$ for all tests. Then
$\#\mathcal N(y)\lesssim(1+\log R)^2$.

For a long plate $\Pi$ let $H\le D\le T$ be the thin, wide and time scales, $H\gtrsim1$, and let
$u$ and $v$ be its bounded velocity and unit thin direction. For a second such plate $\Pi'$, use
coordinates $Y=x+tu$ in the first plate. Its spatial section is covered by $O(D/H)$ squares of
side $O(H)$; over each square, the thin inequality for $\Pi'$ reads
\[
 |v'\cdot Y+t\,v'\cdot(u'-u)-b'|\lesssim H .
\]
If $|v'\cdot(u'-u)|\gtrsim\delta$, $0<\delta\lesssim1$, the admissible times lie in an interval of
length $O(H/\delta)$ per square. The inverse shear is uniformly Lipschitz, so
\begin{equation}\label{epapp:eq:plate-intersection}
 \mu(\Pi)\lesssim DT,\qquad
 \mu(\Pi\cap\Pi')\lesssim
   \frac{D}{H}\frac1\delta H^2=\frac{DH}{\delta}.
\end{equation}
The one-plate bound uses a cover along the long axis by $O(T/D)$ balls of radius $O(D)$.

Suppose the label distance $\ge\delta$ implies this velocity separation, and every plate meets
$O(1)$ cells of mass $\lesssim ADT$, $A\ge1$. The preceding selection yields mass
$\lesssim ADT/M+MDH/\delta$. With $\kappa=(AH/(T\delta))^{1/2}<1$ take
$M=\lceil A/\kappa\rceil$; for $\kappa\ge1$ use \eqref{epapp:eq:plate-intersection}.
Thus the mass with label distance $\ge\delta$ is $\lesssim DT\min(1,\kappa)$. A fixed polynomial
cutoff in the selection suffices when $T,A,\delta^{-1}\lesssim R^C$.

\begin{lemma}[Directional selection and the mass of boxes]\label{epapp:lem:plates}
On a fixed initial frequency patch there are dyadic squares of side
$R^{-1/3}\lesssim\theta\lesssim1$, denoted by $\tau$, and Borel sets
$X_\tau\subset\operatorname{supp}\mu$ with the following properties. At each
$y\in\operatorname{supp}\mu$, the condition $y\in X_\tau$ selects squares $\tau$ that partition the
initial patch up to intersection with that patch. At any fixed scale $\theta$ all frequency squares
are disjoint, and
\begin{equation}\label{epapp:eq:plmultiplicity}
 \sum_{\tau:\,\ell(\tau)=\theta}\mathbf1_{X_\tau}(y)
 \lesssim (1+\log R)^2 .
\end{equation}
We may first split the patch among a bounded number of disjoint squares. All squares are half-open.

Write $\mu_\tau=\mu|_{X_\tau}$. For an invertible two-dimensional matrix $A$ and a center $\xi_0$, put
\[
 L=\|A\|,\quad P=|\det A|,\quad W=P/L,\quad E=L/W,\qquad
 \mathcal L_A(x,t)=\big(A^{\mathsf T}(x+t\nabla\phi(\xi_0)),Pt\big).
\]
Suppose that $\xi_0$ belongs to a fixed slightly larger compact annulus, that
$\operatorname{dist}(\xi_0,\tau)\le C_*\theta$, and that
\begin{equation}\label{epapp:eq:plmatrix}
 L^3\le P,\qquad
 \|A^{\mathsf T}D^2\phi(\xi_0)A/P\|\le10,\qquad
 P\ge c_K/R .
\end{equation}
Here $C_*$ is prescribed, and $c_K>0$ may depend on the fixed parameter $K$. For every side length
$1\le s\le C_K\max(1,RP)$ and every cube $Q_s$ of that side length,
\begin{equation}\label{epapp:eq:plmain}
 \mu_\tau(\mathcal L_A^{-1}Q_s)
 \lesssim_K \frac{s^2}{PW}\min\{1,(E\theta)^{-1/2}\}.
\end{equation}
This includes both $s=K^2$ and the case in which $s$ is a fixed multiple of $\max(1,RP)$. The same
sets $X_\tau$ work simultaneously for all subsequent matrices, centers and cubes.
\end{lemma}

\begin{proof}
\par\noindent\textbf{The frequency partition at a point.}\quad
Fix a large constant $C_2$ as specified below. At each $y$, start with the initial squares and
bisect in both coordinates. Stop at a square $\tau$ as soon as
\begin{equation}\label{epapp:eq:plseparate}
 \inf_{\xi\in\tau,\,\pm,\,n'\in\mathcal N(y)}
         \operatorname{dist}_{\pm}(n_\pm(\xi),n')\ge C_2\ell(\tau)
\end{equation}
holds, or at $\ell(\tau)\asymp R^{-1/3}$. Retain only squares meeting the initial patch and
set $X_\tau=\{y:\tau\text{ is retained at }y\}$, which is Borel.
For every retained noninitial $\tau$ at side $\theta$, its parent $\tau^*$ fails the separation test:
\[
 \tau^*\cap n_\pm^{-1}\bigl(B_{\pm}(n',2C_2\theta)\bigr)\ne\varnothing
 \quad\text{for some }n'\in\mathcal N(y)
\]
with a harmless fixed enlargement of the ball. By bi-Lipschitzness each such preimage has diameter
$O(\theta)$, so meets $O(1)$ parents. Thus $\sum_{\ell(\tau)=\theta}\one_{X_\tau}(y)
\lesssim\#\mathcal N(y)$ at all noninitial scales, including the last. The initial scale is finite.

\par\noindent\textbf{The short axis and the mass of a box.}\quad
By \eqref{epapp:eq:plmatrix} we have $W\le L\le1$ and $E=L^2/P\le P^{-1/3}\lesssim_K R^{1/3}$. Let $v$ be
a unit left singular vector of $A$ corresponding to the largest singular value, and set
\[
 n=\frac{(v,\nabla\phi(\xi_0)\cdot v)}
         {|(v,\nabla\phi(\xi_0)\cdot v)|}.
\]
We have $|D^2\phi(\xi_0)[v,v]|\le10/E$. The quadratic form on the unit circle has uniformly simple
zeros. Thus $n$ has distance from either $n_+(\xi_0)$ or $n_-(\xi_0)$ bounded by $O(1/E)$. Choose
$C_2$ larger than the error coefficient arising from the Lipschitz bound and $C_*$, with a margin of
$4$. If $E\theta$ is sufficiently large and the square is above the last scale,
then \eqref{epapp:eq:plseparate} implies that on $X_\tau$,
\[
 \operatorname{dist}_{\pm}(n,n')\ge\theta
 \qquad(n'\in\mathcal N(y)).
\]
At the last scale $E\theta\lesssim_K1$, so the growth bound alone suffices.

After the shear and singular-vector rotations, $\mathcal L_A^{-1}Q_s$ has side lengths
\[
 h=s/L\le d=s/W\le l=s/P,\qquad
 D/H\asymp d/h=E,\qquad l\lesssim_K R ,
\]
where $H,D$ round $h,d$ upward dyadically. In the original coordinates this box meets $O(l/d)$
$D$-cubes, in each of which it is contained in $O(1)$ slabs of thickness $O(H)$ normal to $n$.
For large $R$ the dyadic scales are in $\mathcal N$; bounded $R$ follows by growth.
Apply \eqref{epapp:eq:plgreedy} with $\beta=\theta$ on $X_\tau$ when $E\theta$ is large,
and use growth otherwise:
\[
 \mu_\tau(\mathcal L_A^{-1}Q_s)
 \lesssim_K (l/d)d^2\min\{1,(E\theta)^{-1/2}\}
 = \frac{s^2}{PW}\min\{1,(E\theta)^{-1/2}\}.
\]
\end{proof}

\begin{remark}\label{epapp:rem:fixedsep}
If all recorded normals are at distance $\ge r$ from both $n_\pm(\xi_0)$ on $X$, then
under \eqref{epapp:eq:plmatrix},
\[
 (\mu|_X)(\mathcal L_A^{-1}Q_s)
 \lesssim_K \frac{s^2}{PW}\min\{1,(Er)^{-1/2}\}.
\]
Use $\beta=r/2$ for large $Er$ and ball covering otherwise. Keep the records under restriction.
For records in original time, pull back the test slab by the fixed time normalization;
lengths and unoriented angles are comparable.
\end{remark}

\subsection{Narrow strip decoupling}\label{epapp:sec:narrow}

Consider frequencies whose velocities lie near a line. As the velocity moves along that line, the
projection of the inverse gradient curve may develop a cusp. We keep a neighborhood of each such
point in a single rectangle and apply planar curve decoupling on the remaining arcs. The family of
frequency rectangles is fixed before the velocity strip is chosen.

In the normalized patch, with $\phi=c\phi_0$ and $1/2\le|\det D^2\phi|\le2$, set
\[
 P=|\det A|,\quad L=\|A\|,\quad
 \Phi(\eta)=P^{-1}\{\phi(\xi_0+A\eta)-\phi(\xi_0)-\nabla\phi(\xi_0)\cdot A\eta\}.
\]
The normalized coordinates $(\xi_0,A)$ satisfy, on $|\eta|\le4$,
\[
 \frac{L^3}{P}\le1,\quad
 H=D^2\Phi,\quad \|H\|,\|H^{-1}\|\le10,\quad
 \operatorname{osc} H\le10^{-2},\quad \|D^j\Phi\|\le1\quad(3\le j\le10).
\]
In particular
\[
 |\nabla\Phi(\eta)-\nabla\Phi(\eta')|\asymp|\eta-\eta'|,\qquad
 P\le L^2\ \Longrightarrow\ L\le1,\qquad
 \|D^j\Phi\|\lesssim_j L^j/P\lesssim_j1\quad(j\ge3).
\]
For the first bound integrate $H$ along the segment and compare with $H(0)$.
The physical fourfold balls lie in the fixed annulus; $c$ stays fixed along a branch.
For $K$ large dyadic, $\delta=K^{-1}$, $\ell(Q)=K^2$ and an orthonormal frame $(e_1,e_2)$, set
\[
 w_Q(y)=(1+\operatorname{dist}(y,Q)/K^2)^{-90},\qquad
 m(\eta)=\chi\big((e_2\cdot\nabla\Phi(\eta)-b)/\delta\big).
\]
Here $\chi$ is supported in a fixed interval, with bounded derivatives; a smooth parent
factor is allowed. A nonempty strip on the support has $|b|\lesssim1$.

\begin{lemma}[Decoupling in a narrow strip]\label{epapp:lem:narrow}
Fix a sufficiently small $c_0>0$. For data supported in $B(0,1)$, with input denoted by $g$, one can
choose functions $h_\theta=g\psi_\theta$ and invertible affine coordinates
$\eta=\eta_\theta+B_\theta z$ independently of $Q,e_1,e_2,b,\chi$. Each function is supported in
$B(0,1)$ in its new coordinates, and
\begin{align}
 \sum_\theta\|h_\theta\|_2^2
 &\lesssim (1+\log K)\|g\|_2^2, \label{epapp:eq:narorth}\\
 c_1\delta\le s_{\min}(B_\theta)
 &\le\|B_\theta\|\le c_0,\qquad |\det B_\theta|\le C\delta ,
 \label{epapp:eq:narsize}
\end{align}
where $s_{\min}$ denotes the least singular value. Set $A'=AB_\theta$, $\xi_0'=\xi_0+A\eta_\theta$
and $P'=|\det A'|$. The new phase
\[
 \Phi_\theta(z)=
 \frac{\Phi(\eta_\theta+B_\theta z)-\Phi(\eta_\theta)
       -\nabla\Phi(\eta_\theta)\cdot B_\theta z}{|\det B_\theta|}
\]
satisfies all the normalization conditions above. For every $\varepsilon>0$,
\begin{equation}\label{epapp:eq:nardec}
 \|E_\Phi(gm)\|_{L^6(Q)}^2
 \le C_\varepsilon K^\varepsilon
        \sum_\theta\|E_\Phi h_\theta\|_{L^6(w_Q)}^2 .
\end{equation}
The constant is uniform in the generation, the eccentricity of $A$ and the choice of strip.
\end{lemma}

Work on a fixed inverse chart, with a margin around the support. In the frame $e_1,e_2$ set
$\Xi(s,t)=(\nabla\Phi)^{-1}(se_1+(b+t)e_2)$.
Put
\[
 v=A^{-\mathsf T}e_1,\quad
 \zeta(s)=\nabla\phi(\xi_0)+P A^{-\mathsf T}(se_1+be_2),\quad
 \kappa=P^2|v|^3=\frac{|Ae_2|^3}{P}\le1 .
\]
The last identity follows from the cofactor formula in dimension two. Set $p=(1-\alpha)^{-1}$. Using
$(\nabla\phi)^{-1}(\zeta)=(c\alpha)^p|\zeta|^{-p-1}\zeta$ together with
\[
 \Xi(s,t)=A^{-1}\big((\nabla\phi)^{-1}(\zeta(s)+Pt A^{-\mathsf T}e_2)-\xi_0\big)
\]
and differentiating, we obtain
\begin{align}
 q(s)&=\partial_s\Xi_1(s,0)=e_1^{\mathsf T}H(\Xi(s,0))^{-1}e_1
 \notag\\
 &=P|v|^2(c\alpha)^p|\zeta(s)|^{-p-1}
 \left(1-(p+1)\frac{(v\cdot\zeta(s))^2}{|v|^2|\zeta(s)|^2}\right).
 \label{epapp:eq:narq}
\end{align}
Write $\zeta=zv/|v|+z_\perp$. On the fixed chart,
\[
 z'=P|v|,\quad z_\perp'=0,\qquad
 q(s)=(c\alpha)^pP|v|^2|\zeta|^{-p-3}(|z_\perp|^2-pz^2),\qquad
 |q'|\lesssim\kappa .
\]
If $a/(P|v|^2)$ is small, then on $|q|\lesssim a$ we have $|z|\gtrsim1$ and
\[
 |\,|z_\perp|^2-pz^2\,|\lesssim a/(P|v|^2),\qquad
 |\partial_s(|z_\perp|^2-pz^2)|\asymp P|v|.
\]
Thus each component on either half-line has length $O(a/\kappa)$. Otherwise $a/\kappa\gtrsim1$
since $P|v|\le1$. In both cases use $O(1)$ intervals of length $O(\min(1,a/\kappa))$.

Put
\[
 a_*=\max(\delta,\sqrt{\kappa\delta}),\quad
 a=\begin{cases}a_*&(|q|\le a_*),\\ \text{dyadic }a\asymp|q|&(|q|>a_*),\end{cases}
 \qquad h=\min(1,a/\kappa),\quad r=\delta/a .
\]
The top level $a=1$ includes $1\le |q|\le10$. Thus
$r\le h$, $\kappa r^2\le\delta$, with $r=h$ centrally. Cover each level by $O(1)$ grid intervals
of length $c_2h$, and normalize doubled-interval bump functions. On a doubled interval,
\[
 \operatorname{osc} q\lesssim c_2\kappa h\le c_2 a,\qquad
 \|\partial_s^\ell\chi_I\|_\infty\lesssim_\ell h^{-\ell}.
\]
Overlapping levels have comparable $a$ and bounded multiplicity. Use the chart margin at endpoints.

Project $(\eta,\lambda)$ to $(X,Y)=(\eta_1,\lambda-b\eta_2)$. At $t=0$, $X'=q$ and $Y'=sq$.
On an outer interval $Y=G(X)$, so
\begin{align*}
 G'&=s,& G''&=q^{-1},& \partial_X^3G&=-q'/q^3,\\
 (X,Y-s_cX)&\mapsto (X/(ah),(Y-s_cX)/(ah^2)),&
 |\widetilde G''|&\asymp1,&
 |\partial_{\widetilde X}^3\widetilde G|&\lesssim\kappa h/a\le1 .
\end{align*}
For $|t|\lesssim\delta$, Taylor's formula relative to the central point at the same $s$ gives
\[
 |\Delta X|\lesssim\delta,\qquad |\Delta Y-s\Delta X|\lesssim\delta^2,\qquad
 |Y-G(X)|\lesssim\delta^2(1+a^{-1})\lesssim\delta^2/a .
\]
These bounds tolerate $O(\delta^2)$ thickening in the original frequency variables.
For $h/r\gg1$ the enlarged graph has horizontal margin $\asymp ah\gg\delta$.
For bounded $h/r$ there are only $O(1)$ pieces.

Let $D(\sigma)$ be the $L^6(\ell^2)$ decoupling constant for the above normalized graph, with horizontal
width $\sigma=r/h$ and vertical thickness $O(\sigma^2)$. For $u=\sigma^{2/3}$, first decouple at width
$u$, then rescale each $u$-interval:
\[
 \sigma^2\le u^2,\qquad
 \text{Taylor remainder}=O(u^3)=O(\sigma^2),\qquad
 (\sigma/u,\sigma^2/u^2)=(\sigma^{1/3},\sigma^{2/3}).
\]
Normalize the quadratic coefficient by a bounded dilation and reflection.
Bourgain--Demeter \cite[Theorem 1.1, $n=2,p=6$]{BD} gives
\[
 D(\sigma)\le C_\gamma\sigma^{-\gamma}D(\sigma^{2/3})
 \le C_\gamma^{\,m}\sigma^{-3\gamma},\qquad
 m=O(1+\log(2+|\log\sigma|)).
\]
Nested dyadic rounding changes only fixed constants. Choose $3\gamma<\varepsilon$ to get
$D(\sigma)\lesssim_\varepsilon \sigma^{-\varepsilon}$. For smooth pieces use disjoint
interval projections (uniformly bounded on $L^6$) and their bounded overlap.
For the extra physical coordinate use Minkowski in $L^3$ on the sum of squares.

Subdivide outer intervals at length $r$ and use $O(1)$ central pieces of length $O(r)$.
The widths in $(\eta_1,\eta_2)$ are $O(\delta,r)$ since $|q|r\lesssim\delta$.
On outer arcs $|X'|\asymp a$ with fixed sign, so each $O(\delta)$ horizontal interval
meets $O(1)$ pieces. Choose a translated and scaled Schwartz cutoff $\rho_Q$, with
$|\rho_Q|\ge1$ on $Q$ and $\supp\widehat{\rho_Q}\subset B(0,O(\delta^2))$.
Use graph decoupling on each outer interval and the triangle inequality centrally:
\begin{equation}\label{epapp:eq:narint}
 \|E_\Phi(gm)\|_{L^6(Q)}^2
 \lesssim_\varepsilon K^\varepsilon\sum_I\|\rho_Q E_\Phi(gm_I)\|_6^2 .
\end{equation}
Here $m_I$ includes the strip, parent and $s$ cutoffs, and $O(1+\log K)$ levels cost
an arbitrarily small power. For a fixed family round $a$ dyadically, set $r=\delta/a$,
and use a direction grid of mesh $\asymp c_3a$ with both orientations. For each frame
$(e'_1,e'_2)$ use a smooth grid of $\delta\times r$ rectangles. Keep only rectangles
whose fixed dilates meet $B(0,1)$ and on those dilates intersected with $B(0,2)$ satisfy
\begin{equation}\label{epapp:eq:narretain}
 (|Ae'_2|^3/P)\,r^2\le C\delta,\qquad |(e'_2)^{\mathsf T}H(\eta)e'_2|\le Ca .
\end{equation}

Choose the nearest grid direction for each $I$. Its rotation is $O(a)$, and $ar=\delta$,
so the piece meets $O(1)$ grid rectangles. By $|Ae'_2|\le|Ae_2|+CaL$, $\kappa r^2\le\delta$
and $L^3/P\le1$,
\[
 (|Ae'_2|^3/P)r^2\lesssim \kappa r^2+a^3r^2\lesssim\delta.
\]
On the central curve $H_{22}=(\det H)q=O(a)$; rotation and transverse displacement cost $O(a+\delta)$.
Extending to the fixed dilate costs
\[
 O(\delta)+Cr\sup_\eta|D^3\Phi(\eta)[e'_2,e'_2,e'_2]|
 \lesssim\delta+r|Ae'_2|^3/P\lesssim a.
\]
Thus \eqref{epapp:eq:narretain} holds. Conversely, at any $\eta$ the form
$e^{\mathsf T}H(\eta)e$ has uniformly simple zeros on the unit circle; the admissible directions
lie in $O(1)$ arcs of length $O(a)$. This gives $O(1)$ rectangles per point per level.

Let $T$ be the matrix with columns $\delta e'_1,r e'_2$. Center the coordinates at a point of the
retained rectangle meeting the support. Make the preliminary change of variables given by $T$,
subtract the affine part and divide by $\delta r$. The three entries of the symmetric Hessian in the
grid coordinates are
\[
 (\delta/r)H_{11},\qquad H_{12},\qquad (r/\delta)H_{22}.
\]
They are uniformly bounded by \eqref{epapp:eq:narretain}, and the determinant is unchanged. Moreover,
\begin{equation}\label{epapp:eq:narthird}
 \frac{\|AT\|^3}{P\delta r}
 \lesssim \frac{L^3}{P}\frac{\delta^2}{r}
        +\frac{|Ae'_2|^3}{P}\frac{r^2}{\delta}\lesssim1 .
\end{equation}
Hence the derivatives of each fixed order greater than two are uniformly bounded in the preliminary coordinates.

In the unit coordinates of each rectangle take a smooth partition on a sufficiently fine fixed grid.
At the center $\eta_\theta$ of a small cell let $J_\theta$ denote the preliminary Hessian. Choose a
matrix $S_\theta$ of absolute determinant one such that
\[
 S_\theta^{\mathsf T}J_\theta S_\theta
 =|\det J_\theta|^{1/2}\operatorname{diag}(1,-1).
\]

Diagonalization gives $\|S_\theta^{\pm1}\|\lesssim1$. Put $B_\theta=\lambda_0 TS_\theta$.
By \eqref{epapp:eq:narthird},
\[
 \|D^j\Phi_\theta\|_\infty\lesssim_j\lambda_0^{j-2}\ (3\le j\le10),
 \qquad \|AB_\theta\|^3/P'\lesssim\lambda_0 .
\]
Choose $\lambda_0$ for the derivative bounds, Hessian oscillation $\le0.01$, and
\eqref{epapp:eq:narsize}. The fourfold child ball stays in the fourfold parent ball.
Use a fixed mesh $\ll\lambda_0$, centering each occupied cell in the support inside the parent.
The product cutoff $\psi_\theta$ has bounded overlap, giving \eqref{epapp:eq:narorth}.

For the multiplier in \eqref{epapp:eq:narint}, put $T_0=(\delta e_1,r e_2)$,
choose $\eta_c\in\supp m_I$, and subtract the tangent plane:
\[
 \Psi(z)=\frac{\Phi(\eta_c+T_0z)-\Phi(\eta_c)
                      -\nabla\Phi(\eta_c)\cdot T_0z}{\delta r},
 \qquad
 \nabla_z\Psi=\left(\frac{s-s_c}{r},\frac{t-t_c}{\delta}\right).
\]
The segment estimate and \eqref{epapp:eq:narthird} bound all derivatives of order $\ge2$ on the fixed
dilate intersected with $B(0,2)$. The cutoff scales $h,r,\delta$ with $r\le h$ therefore give uniform
derivatives of $m_I(\eta_c+T_0z)$. The parent cutoff extends by zero.
If $T=(\delta e'_1,r e'_2)$ and $\angle(e_1,e'_1)=O(a)$, then
\[
 ar=\delta\quad\Longrightarrow\quad
 \|T^{-1}T_0\|+\|T_0^{-1}T\|\lesssim1 .
\]
Localize $m_I$ to a fixed dilation of an overlapping child $\theta$; its spatial kernel $k$ satisfies
\[
 \int |k(x)|(1+|x|/K)^{20}\,dx\lesssim1,\qquad
 \|\rho_Q E_\Phi(h_\theta m_I)\|_6\lesssim\|E_\Phi h_\theta\|_{L^6(w_Q)} .
\]

Integration by parts gives the kernel bound since $\delta=K^{-1}$. Minkowski gives the
second inequality with translation cost $(1+|x|/K^2)^{90/6}$. At each level use the nearest
grid direction. The first velocity coordinate ranges over $O(r)$ on each child, so
\[
 \sup_I\#\{\theta:\theta\cap\supp m_I\ne\varnothing\}
 +\sup_\theta\#\{I:\theta\cap\supp m_I\ne\varnothing\}\lesssim1
\]
for that direction. Apply \eqref{epapp:eq:narint}. The cutoffs are independent of $g$;
bounded overlap over directions gives \eqref{epapp:eq:narorth}.

\subsection{A trilinear estimate}\label{epapp:sec:broad}

In normalized coordinates write a space-time point as $Y=(y,u)\in\R^2\times\R$. Tile $\R^3$ by the
half-open cubes $Q=K^2(k+[0,1)^3)$ and put
\[
 M_Q=\|E_\Phi g\|_{L^6(Q)},\qquad
 \mathcal S(\Phi,g,\nu)^2=\sum_Q\nu(Q)^{2/3}M_Q^2
\]
for a locally finite measure $\nu$. We may first restrict the measure to a bounded region. The
estimates allow arbitrary concentration of $\nu$ within a cube. The exponent $2/3$ arises from the
summation in \eqref{epapp:eq:cellmerge}.

Choose a smooth partition of unity on $B(0,1)$ into patches of diameter at most $c\delta$. Denote
the patches by $\omega$. In this paragraph $c$ is a sufficiently small fixed mesh constant and
$\delta=K^{-1}$. There are at most $C_c K^2$ patches, and the cutoff derivatives are uniformly
bounded at scale $\delta$. Write $g_\omega=\psi_\omega g$ and let $u_\omega=\nabla\Phi(\eta_\omega)$
be the central velocity. Discard cubes with $M_Q=0$. A patch $\omega$ is significant on $Q$ if
\[
 \|E_\Phi g_\omega\|_{L^6(w_Q)}\ge c'K^{-2} M_Q
\]
where $c'$ is sufficiently small after the grid has been fixed. A cube is narrow if its significant
velocities all lie at distance $\le\delta$ from a single line. All other cubes are broad.

On a narrow cube use Lemma~\ref{epapp:lem:narrow} with a cutoff $m$ equal to one in the $2\delta$
neighborhood of the line and zero outside its $3\delta$ neighborhood. Thus only insignificant
patches contribute to $(1-m)g$. Insert a slightly larger smooth cutoff on each patch. The localized
multiplier $1-m$ has a kernel with a uniformly bounded twentieth moment at spatial scale $K$ in
$L^1$, by rescaling $\eta$ at scale $\delta$ and integrating by parts. The translation bound at the
end of the proof of Lemma~\ref{epapp:lem:narrow} now gives
\[
 \|E_\Phi((1-m)g)\|_{L^6(Q)}
\le C_c\sum_{\omega\ \text{insignificant}}\|E_\Phi g_\omega\|_{L^6(w_Q)}
 \le M_Q/2 .
\]
Consequently, for every $\gamma>0$,
\begin{equation}\label{epapp:eq:narrowQ}
 M_Q^2\le C_\gamma K^\gamma\sum_\theta
              \|E_\Phi h_\theta\|_{L^6(w_Q)}^2 .
\end{equation}
The constants here and in \eqref{epapp:eq:narorth} are independent of $K$.

In a broad cube take the farthest significant pair (distance $D$) and a third significant
velocity at distance $>\delta$ from its line. The center determinant is twice the triangle
area. At arbitrary frequencies in the three patches,
\[
 D>\delta,\qquad
 |\det(-\nabla\Phi(\eta_\ell),1)_{\ell=1}^3|
 \ge D\delta-O(c\delta D+c^2\delta^2)\gtrsim D\delta .
\]
By significance,
\begin{equation}\label{epapp:eq:broadQ}
 M_Q^3\lesssim_K\prod_{\ell=1}^3\|E_\Phi g_{\omega_\ell}\|_{L^6(w_Q)} .
\end{equation}

Suppose that $\nu$ is supported in $|u|\le S$ with $S\ge K^2$. Group the cubes $Q$ meeting the
support according to the spatial projection of their centers onto the grid $V_i=S(i+[0,1)^2)$,
$i\in\mathbb Z^2$. Denote the disjoint groups by $\mathcal Q_i$, with index $i$. Each group lies in
$\mathcal H_i=(3V_i)\times[-3S,3S]$, where $3V_i$ is a concentric dilate. Write
$\langle x\rangle=(1+|x|^2)^{1/2}$.

\begin{lemma}\label{epapp:lem:broad}
For every $\beta>0$ there exist nonnegative numbers $b_i$ with $\sum_i b_i^2\lesssim\|g\|_2^2$ such that
\begin{equation}\label{epapp:eq:trilinear}
\sum_{\substack{Q\in\mathcal Q_i\\Q\ \text{broad}}}M_Q^3
     \lesssim_{K,\beta}S^\beta b_i^3 .
\end{equation}
If $S$ is bounded by a constant depending only on $K$, the sum may include all cubes.
\end{lemma}

\begin{proof}
Define $g_j$ by restricting the spatial inverse Fourier transform of $g$ to $V_j$ and taking the
Fourier transform. Set
\[
 b_i=\sum_j\langle i-j\rangle^{-4}\|g_j\|_2 .
\]
Plancherel's theorem and the discrete Young inequality give the square sum bound. For a transverse
triple of patches as above and arbitrary $Z_\ell\in\R^3$ we first prove
\begin{equation}\label{epapp:eq:shiftbct}
 \int_{\mathcal H_i}\prod_{\ell=1}^3
  |E_\Phi g_{\omega_\ell}(Y+Z_\ell)|\,dY
 \lesssim_{K,\beta} S^\beta b_i^3\prod_{\ell=1}^3\langle Z_\ell\rangle^4 .
\end{equation}

By Bennett--Carbery--Tao \cite[Theorem 1.16]{BCT}, with $(d,p,q)=(3,2,3)$,
\[
 \int_{B(Y,CS)}\prod_{\ell=1}^3|E_\Phi a_\ell|
 \lesssim_{K,\beta}S^\beta\prod_{\ell=1}^3\|a_\ell\|_2 .
\]
Here the three supports lie in the transverse patches or fixed sufficiently small enlargements.
The determinant bound and normalized phase bounds give uniform constants.

Fix $j$. On $\mathcal H_i$ we have $\langle y/S-j\rangle^4\asymp\langle i-j\rangle^4$. Multiply by
the polynomial $(1+|y/S-j|^2)^2$ in the expression for $E_\Phi(\psi_\omega g_j)(Y+Z)$ and integrate
by parts in $\eta$. The result is a bounded sum of terms of the form
\[
 (u/S)^m E_\Phi a(Y),\qquad
 \supp a\subseteq\supp\psi_\omega,\qquad
 \|a\|_2\lesssim_K \langle Z\rangle^4\|g_j\|_2,\quad 0\le m\le4 .
\]

The inverse transform of $g_j$ is supported in $V_j$, so
\[
 \|(i\nabla_\eta/S-j)^\gamma g_j\|_2\lesssim\|g_j\|_2\qquad(|\gamma|\le4).
\]
The other derivatives fall on the cutoff and the two phase factors. Apply the trilinear
bound to the three expanded factors, divide by $\prod_{\ell}\langle i-j_\ell\rangle^4$,
and sum. Finite sums converge uniformly on the fixed frequency patches by $L^2$ convergence.

Reproduce $F=E_\Phi g_\omega$ by a fixed Schwartz kernel. For $Y\in Q$, Minkowski and the
translated kernel norm $O_K(\langle Z\rangle^{-15})$ give
\[
 \|F\|_{L^6(w_Q)}\lesssim_K\int\langle Z\rangle^{-12}|F(Y+Z)|\,dZ.
\]
Insert this in \eqref{epapp:eq:broadQ}, average on each $Q$, and sum the disjoint cubes for
each of the $O_K(1)$ triples. By \eqref{epapp:eq:shiftbct} the translation weights remaining
are $\prod_\ell\langle Z_\ell\rangle^{-8}$, integrable in $\R^9$. This proves
\eqref{epapp:eq:trilinear}. For $S=O_K(1)$, the single-factor polynomial argument at $Z=0$
and Cauchy--Schwarz give $\sup_{\mathcal H_i}|E_\Phi g|\lesssim_K b_i$ on the full support;
there are $O_K(1)$ cubes per group.
\end{proof}

\subsection{Weighted extension estimates}\label{epapp:sec:tree}

Use the normalized coordinates of Subsection~\ref{epapp:sec:narrow}. At the root $(\xi_*,A_0)$ put
$P_0=|\det A_0|$ and $L_0=\|A_0\|$ and assume $RP_0\ge c_*>0$ for a fixed $c_*$. Use the child
coordinates of Lemma~\ref{epapp:lem:narrow} recursively, stopping the subdivision when $RP\le1$. The
branches of this tree are independent of the physical cubes. At each node let $(\xi_0,A)$ denote the
current center and cumulative matrix and let $\Phi$ denote the normalized phase. Write
\[
 \nu=(\mathcal L_A)_\#\mu,\qquad
 \mathcal F(A,g_*,\nu)
   =P^{1/3}\sum_Q \nu(Q)^{2/3}\|E_\Phi g_*\|_{L^6(Q)}^2 .
\]
The symbol $\#$ denotes pushforward. At the root we write $\Phi,\nu$ as $\Phi_*,\nu_0$. Throughout
this argument $\mu$ may be restricted to any fixed Borel set.

\begin{proposition}[Weighted estimate at the stopping cubes]\label{epapp:prop:weighted}
Let $\mu$ be supported in $|t|\le C_0 R$ and satisfy \eqref{epapp:eq:plgrowth} with $C_\mu$ normalized to
$1$. Given $\varepsilon>0$, fix a sufficiently large dyadic integer $K$. At each node set
\[
 S=K^2\max(1,C_0 RP),\qquad C_0\ge1 .
\]
Suppose that at each node there exists $G\ge0$ such that for both side lengths $s=K^2$ and $s=6S$
every cube $Q_s$ satisfies
\begin{equation}\label{epapp:eq:nodegrowth}
 \nu(Q_s)\le C_K\frac{s^2 G}{PW},\qquad
 (EG^2)^{1/3}\le \mathfrak H .
\end{equation}
The number $\mathfrak H$ may be less than one and is common to the entire tree. The constant $C_K$
is independent of the node, $R$ and the input. Then for all $g_0$ supported in the unit ball,
\begin{equation}\label{epapp:eq:induction}
 \mathcal F(A_0,g_0,\nu_0)
 \lesssim_\varepsilon R^{2/3+\varepsilon}\mathfrak H\|g_0\|_2^2 .
\end{equation}
In particular, if $f$ is supported in $\xi_*+A_0 B(0,1)$, then
\begin{equation}\label{epapp:eq:pointroot}
 \int |E_\phi f|^2\,d\mu
 \lesssim_\varepsilon R^{2/3+\varepsilon}\mathfrak H L_0^{1/3}\|f\|_2^2 .
\end{equation}
The implicit constants may also depend on the fixed annulus, on $\alpha,c_*,C_0$ and, once $K$ has
been chosen, on $C_K$.
\end{proposition}

Since $\|B_\theta\|\le c_0<1/2$ and $|\eta_\theta|\le1$ at every step, the displacement of any
descendant center in root coordinates satisfies
\begin{equation}\label{epapp:eq:rootdrift}
 |A_0^{-1}(\xi_0-\xi_*)|\le\sum_{m\ge0}c_0^m\le2 .
\end{equation}
Retaining the full matrix here gives separate control in the two directions when the root axes have
different lengths.

Put $d=|\det B_\theta|$, $A'=AB_\theta$, $P'=Pd$, and define
\[
 D_\theta(y,u)=
 (B_\theta^{\mathsf T}(y+u\nabla\Phi(\eta_\theta)),du),\qquad
 g_\theta(z)=d^{1/2} h_\theta(\eta_\theta+B_\theta z).
\]
Then $|\det D_\theta|=d^2$, $\|D_\theta\|\lesssim1$, and
\begin{align}
 \mathcal L_{A'}&=D_\theta\mathcal L_A,\qquad
 \nu'=(D_\theta)_\#\nu,\qquad \|g_\theta\|_2=\|h_\theta\|_2 ,
 \label{epapp:eq:compose}\\
 |E_\Phi h_\theta(Y)|&=d^{1/2}|E_{\Phi_\theta}g_\theta(D_\theta Y)|.
 \label{epapp:eq:phasechange}
\end{align}
In \eqref{epapp:eq:compose} the updated center is $\xi_0+A\eta_\theta$, by
\[
 P\nabla\Phi(\eta_\theta)
 =A^{\mathsf T}\{\nabla\phi(\xi_0+A\eta_\theta)-\nabla\phi(\xi_0)\}.
\]
Thus every child measure is a pushforward of the original $\mu$.

For any phase $\Psi$ write $\mathcal M_Z^\Psi a(z)=e^{iZ\cdot(z,\Psi(z))}a(z)$. This modulation
preserves the support and the $L^2$ norm and translates the output by $Z$. We claim that at each
step
\begin{equation}\label{epapp:eq:transfer}
 \sum_Q\nu(Q)^{2/3}\|E_\Phi h_\theta\|_{L^6(w_Q)}^2
 \lesssim d^{1/3}\sup_Z
    \mathcal S(\Phi_\theta,\mathcal M_Z^{\Phi_\theta}g_\theta,\nu')^2 ,
\end{equation}
with a constant independent of $K,d$. Indeed,
\[
 \|F\|_{L^6(w_Q)}^2\lesssim
 \sum_{m\in\mathbb Z^3}\langle m\rangle^{-30}
          \|F\|_{L^6(Q+K^2m)}^2 .
\]
For fixed $m$ the output translation is $D_\theta K^2m$ on every cube, and
$d^{3}/|\det D_\theta|=d$ in the sixth power integral.
Group disjoint images $D_\theta Q$ by the child cube $Q'$ containing their centers.
For the translated output $F'$, H\"older gives
\begin{equation}\label{epapp:eq:cellmerge}
 \sum_{Q\mapsto Q'}\nu(Q)^{2/3}\left(\int_{D_\theta Q}|F'|^6\right)^{1/3}
 \le \nu'(CQ')^{2/3}\left(\int_{CQ'}|F'|^6\right)^{1/3}.
\end{equation}
Cover $CQ'$ by $Q'+K^2a$ with $a$ in a fixed finite set. For mass offset $a$ and integral
offset $b$, relabel $Q''=Q'+K^2a$ and translate $F'$ by $K^2(b-a)$.
Sum the offsets and $\sum_m\langle m\rangle^{-30}$ to obtain \eqref{epapp:eq:transfer};
the factor in the squared $L^6$ norm is $d^{1/3}$.

\begin{proof}[Proof of Proposition~\ref{epapp:prop:weighted}]
Stop on all cubes for $RP\le1$, and on broad cubes otherwise. Since a child is created only
for $RP>1$ and $P'/P=d\gtrsim K^{-2}$, we have $P\gtrsim_K R^{-1}$ and $S\asymp_K RP$, with $\supp\nu\subset\{|u|\le S\}$.
For a group $\mathcal Q_i$, disjoint cubes and \eqref{epapp:eq:nodegrowth} give
\begin{equation}\label{epapp:eq:twogains}
 \sup_Q\nu(Q)\lesssim_K\frac{G}{PW},\qquad
 \sum_{Q\in\mathcal Q_i}\nu(Q)\lesssim_K\frac{S^2G}{PW}.
\end{equation}
Let $\mathcal B_i$ be its stopping cubes. By H\"older and Lemma~\ref{epapp:lem:broad}
(the bounded-$S/K^2$ assertion when $RP\le1$),
\begin{align*}
 P^{1/3}\sum_i\sum_{Q\in\mathcal B_i}\nu(Q)^{2/3}M_Q^2
 &\le P^{1/3}\sum_i
   \big(\sup_Q\nu(Q)\sum_{Q\in\mathcal Q_i}\nu(Q)\big)^{1/3}
   \big(\sum_{Q\in\mathcal B_i}M_Q^3\big)^{2/3}\\
 &\lesssim_{K,\beta} R^{2/3+2\beta/3}(E G^2)^{1/3}\|g_*\|_2^2
 \le C_{K,\beta}R^{2/3+2\beta/3}\mathfrak H\|g_*\|_2^2 ,
\end{align*}
using $S\asymp_K RP$, $P/W^2=E$ and $\sum_i b_i^2\lesssim\|g_*\|_2^2$.

By \eqref{epapp:eq:narrowQ}, \eqref{epapp:eq:transfer} and $(Pd)^{1/3}=(P')^{1/3}$, the remaining contribution
to $\mathcal F$ is at most
\[
 C_\gamma K^\gamma \sum_\theta
 \sup_Z\mathcal F(A',\mathcal M_Z^{\Phi_\theta}g_\theta,\nu') .
\]
Take $D_m$ uniformly over nodes with at most $m$ steps remaining and unit inputs. By \eqref{epapp:eq:narorth},
\[
 D_m\le C_{K,\beta}R^{2/3+2\beta/3}\mathfrak H
       +C_\gamma K^\gamma(1+\log K)D_{m-1},\qquad D_{-1}=0.
\]
Fix $2\beta/3+4\gamma<\varepsilon$, then take $K$ large so that
$C_\gamma(1+\log K)\le K^\gamma$ and $d\le CK^{-1}\le K^{-1/2}$.
Since $m\le1+2\log_K R$ (the root determinant is $\le1$), summing the geometric series gives
\begin{equation}\label{epapp:eq:itercost}
 \mathcal F(A_0,g_0,\nu_0)
 \lesssim_{K,\beta,\gamma}R^{2/3+2\beta/3+4\gamma}\mathfrak H\|g_0\|_2^2 .
\end{equation}

To recover a pointwise bound set $g_0(\eta)=P_0^{1/2}f(\xi_*+A_0\eta)$, so $\|g_0\|_2=\|f\|_2$. The
space-time frequency support at the normalized root is bounded. A Schwartz reproducing kernel and
H\"older's inequality therefore give
$\sup_Q |E_{\Phi_*}g_0|^2\lesssim_K\|E_{\Phi_*}g_0\|_{L^6(w_Q)}^2$. Covering the preimage of a cube
by balls along its long axis and using \eqref{epapp:eq:plgrowth} gives
$\sup_Q\nu_0(Q)\lesssim_K 1/(P_0W_0)$ with $W_0=P_0/L_0$. Expand the weight $w_Q$ into contributions
from commonly translated cubes and apply the translation argument of \eqref{epapp:eq:transfer} to obtain
\begin{align*}
 \int |E_\phi f|^2d\mu
 &=P_0\int|E_{\Phi_*}g_0|^2d\nu_0\\
 &\lesssim_K P_0^{2/3}\big(\sup_Q\nu_0(Q)\big)^{1/3}
       \sup_Z\mathcal F(A_0,\mathcal M_Z^{\Phi_*}g_0,\nu_0).
\end{align*}
Apply \eqref{epapp:eq:induction} and use
$P_0^{2/3}(P_0W_0)^{-1/3}=L_0^{1/3}$. Remove the spatial truncation by monotone convergence.
\end{proof}

\begin{corollary}[Local integrals at the root]\label{epapp:cor:tube}
Under the hypotheses of Proposition~\ref{epapp:prop:weighted}, assume $\supp f\subset \xi_*+A_0B(0,1)$. Let $\{\Xi_j\}$ be pairwise disjoint
half-open parallelepipeds in the original space-time variables and put $m_j=\mu(\Xi_j)$,
$V_j=\mathcal L_{A_0}\Xi_j$. Suppose the diameters of the sets $V_j$ are uniformly bounded. For each
unit cube $C$ consider those images with center in $C$ and $m_j>0$. Suppose the sum of the volumes
of these $V_j$ is at most $V$. Then for every common translation $Z$,
\begin{equation}\label{epapp:eq:tube}
 \sum_j m_j^{2/3}
   \left(\int_{\Xi_j+Z}|E_\phi f(y)|^6\,dy\right)^{1/3}
 \lesssim_\varepsilon
 R^{2/3+\varepsilon}\mathfrak H\min(1,V)^{1/3}\|f\|_2^2.
\end{equation}
The implicit constant may also depend on the diameter bound for the images.
\end{corollary}

\begin{proof}
Absorb $Z$ by modulating the input, keeping $m_j$ unchanged. The change of variables at the root
contributes a factor $P_0^{1/3}$ after taking the cube root of the sixth power integral. Group the
images by the cube of side $K^2$, denoted by $Q$, containing their centers. After discarding terms
of zero mass, the images in each group lie in a fixed dilate $Q^*$ and have total volume at most
$C_K\min(1,V)$. With $F=E_{\Phi_*}g_0$, H\"older's inequality gives
\[
 \sum_{j\mapsto Q} m_j^{2/3}
  \left(\int_{V_j}|F|^6\right)^{1/3}
 \lesssim_K \nu_0(Q^*)^{2/3}
     \min(1,V)^{1/3}\sup_{Q^*}|F|^2 .
\]
The reproducing kernel bounds the supremum squared by $C_K\|F\|_{L^6(w_Q)}^2$. Use the common
translations following \eqref{epapp:eq:cellmerge} and sum in $Q$. The remaining expression is bounded by
\eqref{epapp:eq:induction} at the root. These translations act on the output and leave the recorded
directions fixed.
\end{proof}

For $A_0=B^{-1}D_0$ with $D_0,D_0^{-1}$ bounded and $\ell(\Xi_j)=B$,
\[
 |\mathcal L_{A_0}\Xi_j|\lesssim B^{-1},\qquad
 \mathcal L_{A_0}(z_j)\in C\ \Longrightarrow\
 |x_j+t_j\nabla\phi(\xi_*)-x_0|\lesssim B,\quad |t_j-t_0|\lesssim B^2 ,
\]
where $z_j=(x_j,t_j)$ is the center and $C$ is a unit cube. If this tube meets at most $M$
positive-mass cubes, use $V\lesssim M/B$. Moreover
\[
 B^{-2}\int \langle(y-z_j)/B\rangle^{-100}|E_\phi f(y)|^2\,dy
 \lesssim\sum_{\ell\in\mathbb Z^3}\langle\ell\rangle^{-100}
      \left(\int_{\Xi_j+B\ell}|E_\phi f|^6\right)^{1/3}
\]
by H\"older. The translations are common, so \eqref{epapp:eq:tube} applies termwise.

\begin{proof}[Proof of Lemma~\ref{epapp:thm:frac}]
Replace $R$ by $\max(1,C_0)R$, normalize $C_\mu=1$, and truncate the measure in space.

Partition the fixed annulus into small frequency squares and normalize $\phi$ on each.
For bounded $R$, convolution with a unit-scale Schwartz reproducing kernel and
\eqref{epapp:eq:plgrowth} give
\[
 \int |E_\phi g|^2d\mu
 \lesssim_M \int \langle\operatorname{dist}(t,[-R,R])\rangle^{-M}
             \|E_\phi g(\cdot,t)\|_2^2\,dt
 \lesssim (1+R)\|g\|_2^2 .
\]
For large $R$, use Lemma~\ref{epapp:lem:plates}. For the square $\tau$ of side $\rho$ and center
$\xi_*$ set
\[
 f_\tau=g\one_\tau,\quad A_0=C_\alpha\rho S_0,\quad
 P_0=|\det A_0|\asymp_\alpha\rho^2,\quad g_0(\eta)=P_0^{1/2}f_\tau(\xi_*+A_0\eta),
\]
where $|\det S_0|=1$ and $S_0$ normalizes the Hessian by congruence to opposite diagonal
entries of equal modulus. The matrices $S_0^{\pm1}$ are bounded. Choose $C_\alpha$ so that
$\supp g_0\subset B(0,1)$ and then the initial squares small: the normalized derivatives of order
$j\ge3$ are $O_{\alpha,j}(\rho^{j-2})$ and $\|g_0\|_2=\|f_\tau\|_2$.

Use \eqref{epapp:eq:rootdrift}: $|\xi_0-\xi_*|\lesssim\rho$, and $RP_0\gtrsim R^{1/3}$.
By \eqref{epapp:eq:plmatrix} and \eqref{epapp:eq:plmain},
\[
 G=\min(1,(E\rho)^{-1/2}),\qquad
 (EG^2)^{1/3}\le\rho^{-1/3},\qquad L_0^{1/3}\asymp\rho^{1/3}.
\]
Hence \eqref{epapp:eq:pointroot} yields
\begin{equation}\label{epapp:eq:rootgain}
 \int |E_\phi f_\tau|^2\,d\mu_\tau
 \lesssim_{\varepsilon'} R^{2/3+\varepsilon'}\|f_\tau\|_2^2 .
\end{equation}

By the partition property, \eqref{epapp:eq:plmultiplicity} and Cauchy--Schwarz,
\[
 E_\phi g=\sum_\tau\one_{X_\tau}E_\phi f_\tau,\qquad
 \int |E_\phi g|^2\,d\mu
 \lesssim(1+\log R)^3\sum_\tau\int |E_\phi f_\tau|^2\,d\mu_\tau
 \lesssim_{\varepsilon'}(1+\log R)^4R^{2/3+\varepsilon'}\|g\|_2^2 .
\]
Use disjointness at each level in the last bound. Take $\varepsilon'<\varepsilon$ and exhaust space.
\end{proof}

\subsection{Local slice estimates}\label{epapp:sec:mass}
We prove two estimates in a unit space-time box. The first sums products of three local norms when the first two waves have frequency scale $R$ and the third has scale $D_3\ge R$. The second treats two low frequency waves and one high frequency wave,
with explicit dependence on the separation of the first two velocities.

Fix $R\ge2$, $D_1=D_2=R$ and $D_3\ge R$. Write
\[
 F_i(X,t)=\int e^{i(X\cdot\eta+t\psi_i(\eta))}b_i(\eta)\,d\eta,
 \qquad v_i(\eta)=\nabla\psi_i(\eta),\qquad i=1,2,3 .
\]
Assume that $\eta/D_i$ ranges over a fixed bounded set and that each phase is smooth on a fixed
slightly larger open neighborhood dilated by $D_i$, with
\begin{equation}\label{epapp:secmass:der}
 \|\nabla^m\psi_i\|_\infty\le C_m D_i^{1-m},\qquad 1\le m\le 20 .
\end{equation}
The constants may depend on these bounds and on the size of the neighborhood. Let $0<\lambda\le1$
and $R^{-1}\le\sigma\le1$. Assume $\diam(\supp b_i)\lesssim R\sigma$ for the first two inputs. For
each choice of $\eta_i\in\supp b_i$, write $v_i=v_i(\eta_i)$ and suppose that
\begin{equation}\label{epapp:secmass:trans}
 |v_1-v_2|\lesssim\sigma,\qquad
 |\det(v_2-v_1,v_3-v_1)|\gtrsim\sigma\lambda .
\end{equation}

Let $Q$ be a unit spatial square. Tile space-time by cubes of side $S$, written as $B=C\times I$,
where $R^{-1}\le S\le1$. Denote their centers by $(X_C,t_I)$ and set
\[
 \begin{aligned}
 h_{i,Q}&=\|\langle X-X_Q\rangle^{-6}F_i(X,0)\|_{L^2_X},\qquad
 A_i(B)=S\sup_B|F_i|,\\
 H_i(B)^2&=S^{-1}\int_I\!\int_{\R^2}
 \langle (X-X_C)/S\rangle^{-40}|F_i(X,t)|^2\,dX\,dt .
 \end{aligned}
\]
Here $\langle y\rangle=(1+|y|^2)^{1/2}$. The square sum satisfies $\sum_Q h_{i,Q}^2\lesssim\|b_i\|_2^2$.

We also use the following nonstationary kernel bound. If $\chi$ is supported in a fixed compact
set with $|\partial^\beta\chi|\lesssim_\beta q^{-|\beta|}$, $0<q\le1$, and the phase derivatives
are bounded there, then
\begin{equation}\label{epapp:eq:offkernel}
 \left|\int e^{i[(x-y)\cdot\xi+t\Phi(\xi)]}\chi(\xi)\,d\xi\right|
 \lesssim_M (q|x-y|)^{-M}\qquad (|x-y|\ge C(1+|t|)).
\end{equation}
For $\Theta=(x-y)\cdot\xi+t\Phi(\xi)$, the coefficients of
$\nabla\Theta\cdot\nabla_\xi/(i|\nabla\Theta|^2)$ and all their fixed-order derivatives are
$O(|x-y|^{-1})$. Integrate by parts $M$ times.

Let $\widehat F(\eta,t)=e^{it\psi(\eta)}\widehat g(\eta)$ (spatial transform), and let $\chi=1$
on $\supp\widehat g$. For each $(x_0,t_0)$ and $b,T>0$, Fourier inversion gives
\begin{equation}\label{epapp:mixed:poly}
 F(X,t)=
 \sum_{|\beta|+n\le2m}
 \big((X-x_0)/b\big)^\beta\big((t-t_0)/T\big)^n
 \big[e^{i(t-t_0)\psi(D)}g_{\beta n}\big](X).
\end{equation}
The inputs are supported in $\supp\chi$. If $b^{-|\gamma|}|\partial^\gamma\chi|$ and
$Tb^{-|\gamma|}|\partial^\gamma\psi|$ are bounded for $1\le|\gamma|\le2m$, then
$\|g_{\beta n}\|_2\lesssim_m\|\langle(X-x_0)/b\rangle^{-2m}F(\cdot,t_0)\|_2$.
Indeed, translate to $(0,0)$ and use
\[
 h=\langle X/b\rangle^{-2m}g,\qquad
 \widehat g=\chi(1-b^{-2}\Delta_\eta)^m\widehat h.
\]
Integrate by parts. Each coefficient multiplier is a finite sum of products of one derivative of
$\chi$ (possibly order zero) and derivatives of $\psi$ of positive order, with total derivative
order at most $2m$, and the corresponding powers of $b^{-1},T$.

\begin{proposition}[Summation of slice norms]\label{epapp:secmass:main}
In the following sums the cubes meet $Q\times[0,1]$. There is a fixed exponent $C_1$ such that for every $\eps>0$,
\begin{align}
 \sum_B H_1(B)H_2(B)H_3(B)
 &\lesssim_\eps R^\eps\lambda^{-C_1}\prod_{i=1}^3 h_{i,Q}
 &&(\sigma=1),\label{epapp:secmass:same}\\
 \sum_B A_1(B)A_2(B)H_3(B)
 &\lesssim_\eps R^\eps\lambda^{-C_1}\sigma^{-1/2}\prod_{i=1}^3 h_{i,Q}
 &&(S=(R\sigma)^{-1}).\label{epapp:secmass:mix}
\end{align}
If $D_3=R,\ \sigma=1,\ S=R^{-1}$, the estimate \eqref{epapp:secmass:mix} also holds with $H_3(B)$ replaced
by $A_3(B)$. The exponent $C_1$ is independent of $\eps$, and the constants are independent of
$D_3/R$.
\end{proposition}

\begin{proof}

\textbf{Localization and subdivision in frequency.}\enspace
Fix $M\gg1$ (to be chosen in terms of $\eps$) and then $c_*=c_*(M)>0$ small.
Use smooth patches of radii $c_*R\sigma\lambda$ for $i=1,2$ and $c_*D_3\lambda$ for $i=3$.
Each family needs $O_M(\lambda^{-2})$ patches. Recenter at support points and enlarge by a
fixed factor. By \eqref{epapp:secmass:der} the velocity errors satisfy
\[
 |v_i-v_i^*|\lesssim c_*\sigma\lambda\ (i=1,2),\qquad
 |v_3-v_3^*|\lesssim c_*\lambda .
\]
In the determinant the third error is paired with $v_1-v_2=O(\sigma)$.
The change is $O(c_*\sigma\lambda)$, preserving \eqref{epapp:secmass:trans}.

Use \eqref{epapp:mixed:poly} at $(X_Q,0)$ with $b=T=1$, $m=3$. After translation to $X_Q=0$,
the terms are
\begin{equation}\label{epapp:secmass:poly}
 X^\beta t^a E_{\psi_i}b_{i,\beta,a},
 \qquad \supp b_{i,\beta,a}\subset\supp\chi_i,\qquad
 \|b_{i,\beta,a}\|_2\lesssim_M\lambda^{-6}h_{i,Q}.
\end{equation}
Indeed $\|\partial^\gamma\chi_i\|_\infty\lesssim_M\lambda^{-|\gamma|}$ and the positive-order phase
derivatives are bounded by \eqref{epapp:secmass:der}. On the weighted integral $|t|\le2$,
$\langle X\rangle^{12}\lesssim\langle(X-X_C)/S\rangle^{12}$. Thus the weight $-40$ becomes $-28$. Each local norm is dominated by a sum of unweighted local
norms on $B$ with the translated waves $F_i(X+Sn_i,t)$ and weights $\langle n_i\rangle^{-14}$.
The translations preserve the respective supports and input norms, and the three weights are
summable independently. It suffices to treat one ball per family with $\prod_i\|b_i\|_2$ and
$H_i^0(B)=(S^{-1}\int_B|F_i|^2)^{1/2}$ in place of $H_i(B)$.

\par\noindent\textbf{Coordinates adapted to the propagation directions.}\enspace
Denote the velocity at the center of each ball by $v_i^*$ and set
\[
 (X+t v_1^*,\sigma t)=B_0 Z,\qquad
 B_0=\big[(0,1),\ ((v_1^*-v_2^*)/\sigma,1),\ (v_1^*-v_3^*,\sigma)\big].
\]
The first column is $(0,0,1)^{\mathsf T}$. By \eqref{epapp:secmass:trans},
$\|B_0\|\lesssim1$, $|\det B_0|\gtrsim\lambda$, $\|B_0^{-1}\|\lesssim\lambda^{-1}$.
Set $G_i(Z)=F_i(X,t)$ for $i\le2$ and $G_3(Z)=\sigma^{-1/2}F_3(X,t)$. The dual parametrization is
\begin{equation}\label{epapp:secmass:cov}
 \kappa=B_0^{\mathsf T}\big(\eta,(\psi_i(\eta)-v_1^*\cdot\eta)/\sigma\big).
\end{equation}
For $(\eta,z)=B_0^{-\mathsf T}\kappa$ the equations are
$z+(v_1^*\cdot\eta-\psi_i(\eta))/\sigma=0$ for $i\le2$ and
$\sigma z+v_1^*\cdot\eta-\psi_3(\eta)=0$ for $i=3$.
Cut off each tangent-plane remainder at its patch scale and restore the affine part.
Taylor's formula keeps the velocity deviations within the preceding bounds. Consequently
the gradients in $\kappa$ differ globally from $e_i$ by $O(c_*)$, and the surfaces are graphs
$\kappa_i=\Psi_i(\kappa_{\widehat i})$ ($\widehat i$ omits coordinate $i$). For small $c_*$,
\begin{equation}\label{epapp:secmass:flat}
 |\nabla\Psi_i|\le M^{-1},\qquad
 |\nabla^a\Psi_i|\lesssim_M\lambda^{-C_a} S^{a-1}\quad(2\le a\le6).
\end{equation}
Indeed the equation derivatives in $(\eta,z)$ are bounded respectively by
\[
 C_M (R\sigma)^{1-a}\lambda^{2-a},\quad C_M D_3^{1-a}\lambda^{2-a}
 \ \lesssim_M S^{a-1}\lambda^{2-a}.
\]
Passing to $\kappa$ costs $O(\lambda^{-1})$ per derivative. Implicit differentiation divides
by a factor $\asymp1$; in each product the derivative orders minus one sum to $a-1$.
Thus $C_a$ is independent of $M$.

The transverse minors in \eqref{epapp:secmass:cov} satisfy
\[
 \left|\det\frac{\partial\kappa_{\widehat i}}{\partial\eta}\right|
 =|\det B_0|\,\left|\left[B_0^{-1}\big((v_1^*-\nabla\psi_i)/\sigma,1\big)\right]_i\right|
 \asymp |\det B_0|\begin{cases}1&i\le2,\\ \sigma^{-1}&i=3.\end{cases}
\]
The projection is injective by the graph property. Plancherel, including the prefactor
$\sigma^{-1/2}$ for $G_3$, gives
\begin{equation}\label{epapp:secmass:slice}
 \sup_{z_i}\|G_i(\cdot,z_i)\|_{L^2_{Z_{\widehat i}}}\lesssim\lambda^{-1/2}\|b_i\|_2 .
\end{equation}

\par\noindent\textbf{Summation over scales.}\enspace
Take $r_0=C_M'\lambda^{-C'}S$ so that $r_0\ge C\lambda^{-1}S$ and
$M r_0^{1-a}\|\nabla^a\Psi_i\|_\infty\le1$ for $2\le a\le6$. The exponent $C'$ can be chosen
independently of $M$. For a cube of side $r\ge r_0$ and center $z$ in the new coordinates, denoted
by $D$, let
\[
 m_i(D)=\left\|\left\langle (Z_{\widehat i}-z_{\widehat i})/r\right\rangle^{-6}
 G_i(Z_{\widehat i},z_i)\right\|_2 .
\]
For $|s|\le4Mr$, the multiplier $e^{is\Psi_i}$ is bounded on the positive weighted norm
$\|\langle Z_{\widehat i}/r\rangle^6 g\|_2$, since
\[
 \|\langle Z_{\widehat i}/r\rangle^6 g\|_2
 \asymp \sum_{|\beta|\le6}r^{-|\beta|}\|\partial^\beta\widehat g\|_2,\qquad
 |s|r^{-a}\|\nabla^a\Psi_i\|_\infty\lesssim1\quad(1\le a\le6).
\]
Use \eqref{epapp:secmass:flat} and the choice of $r_0$ in the second bound.
Duality gives the negative weight estimate, uniformly in $M$.

Divide the $Mr$-cube $D'$ into $r$-cubes $D$. Move each slice to the corresponding coordinate
of the center of $D'$. The new $i$th array depends only on the two transverse indices.
Its squared weights sum to at most a constant times the parent squared weight:
use summable lattice decay near $D'$ and
$M^2(1+d/r)^{-12}\lesssim(1+d/(Mr))^{-12}$ outside, with $d$ the transverse distance to the parent center.
Discrete Loomis--Whitney, by two Cauchy--Schwarz inequalities, gives
\[
 \sum_{D\subset D',\,\ell(D)=r}\prod_i m_i(D)
 \le C\prod_i m_i(D')\qquad(C\text{ independent of }M).
\]
Iterate at most $1+\log_M R$ times to side $\ge1$; there are $O(\lambda^{-3})$ top cubes
by the $O(\lambda^{-1})$ diameter. Choose $\log_M C<\eps$ and use \eqref{epapp:secmass:slice}:
\begin{equation}\label{epapp:secmass:tree}
 \sum_{\ell(D)=r_0,\, D\text{ meets the region}}\prod_i m_i(D)
 \lesssim_\eps R^\eps\lambda^{-C''}\prod_i\|b_i\|_2 .
\end{equation}

\par\noindent\textbf{Return to the original cubes.}\enspace
Group the cubes $B$ by the cube of side $r_0$, denoted by $D$, containing the image of the center.
The images are disjoint and lie in the triple dilate of $D$. As $dZ=\sigma|\det B_0|^{-1}dXdt$, each
group contains at most $C_M\lambda^{-C}/\sigma$ cubes. For the third wave we have
\[
 \sum_{B\mapsto D} H_3^0(B)^2
 \le \frac{|\det B_0|}{S}\int_{3D}|G_3(Z)|^2\,dZ
 \lesssim_M \lambda^{-C}m_3(D)^2 .
\]
For the last inequality integrate over a length $O(r_0)$ along the third axis and use the estimate
for moving the slice. If $\sigma=1$, the same bound holds for the first two waves. Apply in each
group the inequality
$\sum_B a_B b_B c_B\le\|a\|_2\|b\|_2\|c\|_2$
and use \eqref{epapp:secmass:tree} to obtain \eqref{epapp:secmass:same}.

When $S=(R\sigma)^{-1}$, the first two dual images in \eqref{epapp:secmass:cov} have
diameter $O(R\sigma)$ since $(\nabla\psi_i-v_1^*)/\sigma=O(1)$. Remove the central modulation.
Transverse reproduction and weighted Cauchy--Schwarz give
\[
 S\sup_{3D}|G_i|\lesssim m_i(D)\quad(i=1,2),\qquad
 \sum_{B\text{ in group}} H_3^0(B)
 \lesssim_M \lambda^{-C}\sigma^{-1/2} m_3(D).
\]
For the first estimate move the slice by a bounded factor and use rapid kernel decay
against the reciprocal polynomial weight. For the second use the square bound and the
square root of the group size. Apply \eqref{epapp:secmass:tree}. If $D_3=R$ and $\sigma=1$,
the same reproduction applies to $G_3$, and the group size is $\lesssim_M\lambda^{-C}$.
Only fixed-order derivatives, changes of variables, end-level counts and the initial
frequency subdivision cost powers of $\lambda$; their exponents are independent of $M,\eps$.
\end{proof}

\begin{corollary}[Local slices and unit cubes at a common scale]\label{epapp:secmass:eq}
Take the inputs supported in a fixed compact frequency set.
Suppose that the phases $\varphi_i$ have uniform derivative bounds through order twenty in a fixed
enlarged frequency neighborhood. Let $F_i=E_{\varphi_i}f_i$. Assume that the determinant of any
triple of propagation directions $(-\nabla\varphi_i,1)$, one from each support, has absolute value
at least $\lambda$, where $0<\lambda\le1$. In a space-time box of side $L\ge2$ take a grid of cubes
of side $1\le B\le L$, denoted by $P$, and a grid of unit cubes $Q$. Write $(x_P,t_P)$ for the
center of each cube of the first grid. For $A\ge1$ we have
\begin{align}
 \sum_P\prod_i\|\ind_{\{|x-x_P|\le AB\}}F_i(x,t_P)\|_{L^2_x}
 &\lesssim_\eps A^{60} L^\eps\lambda^{-C}\prod_i\|f_i\|_2 ,
 \label{epapp:secmass:eq1}\\
 \sum_Q\prod_i\sup_Q|F_i|
 &\lesssim_\eps L^\eps\lambda^{-C}\prod_i\|f_i\|_2 .
 \label{epapp:secmass:eq2}
\end{align}
The grids may be translated. The phases may depend on $L$ provided the derivative bounds and the
size of the neighborhood are uniform.
\end{corollary}
\begin{proof}
Modulate to center the large box and put
\[
 X=x/L,\quad t=t_{\rm old}/L,\quad
 D_i=R=L,\quad \psi_i(\eta)=L\varphi_i(\eta/L),\quad \sigma=1,\quad S=B/L .
\]
Multiplying the rescaled waves by $L$ preserves their spatial $L^2$ norms.
For $w_P(x)=\langle(x-x_P)/B\rangle^{-20}$ and $|s|\le B$, the positive-weight
Leibniz estimate and duality bound $e^{is\varphi_i(D)}$ on $L^2(w_P^2)$ after a fixed frequency cutoff.
Consequently
\[
 \|\one_{\{|x-x_P|\le AB\}}F_i(\cdot,t_P)\|_2
 \lesssim A^{20}\left(B^{-1}\int_{I_P}\|w_PF_i(\cdot,t)\|_2^2\,dt\right)^{1/2},
\]
where $I_P$ is the time interval of $P$. Apply the slice estimate to the averaged norms for
\eqref{epapp:secmass:eq1}; with $S=L^{-1}$ the rescaled supremum estimate gives \eqref{epapp:secmass:eq2}.
\end{proof}

\subsection{Rescaling along null directions}\label{epapp:sc:secintro}

We work with the phase $\phi_0(\xi)=|\xi|^\alpha$ and write $u(\xi)=\nabla\phi_0(\xi)$.
In the original space-time coordinates, the measure $\mu$ satisfies
$\mu(B_r)\lesssim r^2$ for $r\ge1$ and is supported in a time interval of length $O(R)$.
The spatial variables range over the whole plane. To apply the estimates at the root,
we center the time interval at zero and translate the measure and its recorded directions accordingly.
We take all frequency neighborhoods in a fixed enlargement of the compact annulus.

Fix a center $\xi_*$ and a unit vector $v$ with $D^2\phi_0(\xi_*)[v,v]=0$.
Divide a unit vector in the other null direction by its Hessian pairing with $v$ and denote the result by $w$.
Then $D^2\phi_0(\xi_*)[v,w]=1$, $D=|\det(v,w)|\asymp1$ and $|v|+|w|\lesssim1$.
The vectors may depend on the frequency box. We keep both fixed through the two changes of scale for a given box.
Write $u_*=u(\xi_*)$. For sufficiently small $h>0$, put
\begin{equation}\label{epapp:sc:model}
\begin{aligned}
 A_h&=(hv,h^2w),\qquad
 L_h(x,t)=\big(A_h^{\mathsf T}(x+t u_*),h^3t\big),\\
 \psi_h(p)&=h^{-3}\big(\phi_0(\xi_*+A_hp)-\phi_0(\xi_*)-u_*\cdot A_hp\big),
 \qquad p=(p_1,p_2).
\end{aligned}
\end{equation}
On each fixed bounded set of $p$, Taylor's formula gives, for every fixed $k$,
\[
 \psi_h(p)=p_1p_2+c_*p_1^3+O_{C^k}(h),\qquad
 c_*=\tfrac16D^3\phi_0(\xi_*)[v,v,v].
\]
Indeed, $D^3\phi_0(\xi_*)[v,v,v]=-2\alpha(1-\alpha)|\xi_*|^{\alpha-3}
(v\cdot\xi_*/|\xi_*|)$, so $|c_*|\asymp1$.
The velocity map of the leading term is $(p_2+3c_*p_1^2,p_1)$.
It is uniformly bi-Lipschitz on bounded sets.
The $C^2$ remainder estimate on a slightly larger convex set gives the same property for
$\nabla\psi_h$ when $h$ is small.

For $g$ supported in the box, put $f(p)=(Dh^3)^{1/2}g(\xi_*+A_hp)$.
Then $\|f\|_2=\|g\|_2$ and
\[
 |E_{\phi_0}g(z)|=(Dh^3)^{1/2}|E_{\psi_h}f(L_hz)|.
\]
Taking $h=m$, we obtain
\begin{equation}\label{epapp:sc:push}
 S=Rm^3,\qquad \mu'_m=m^5(L_m)_\#\mu,\qquad
 \int |E_{\phi_0}g|^2\,d\mu
 =D m^{-2}\int |E_{\psi_m}f|^2\,d\mu'_m .
\end{equation}
The same identity holds for products of the absolute values of two extensions.
The time support of $\mu'_m$ has length $O(S)$.
In fixed sheared coordinates, the preimage of a ball of radius $r\ge1$
has side lengths at most $Cr/m,Cr/m^2,Cr/m^3$.
A cover by $O(1/m)$ balls of radius $O(r/m^2)$ gives $\mu'_m(B_r)\lesssim r^2$.
If $S\ge R^{\sigma_1}$ for a fixed $\sigma_1>0$, Lemma~\ref{epapp:thm:frac} and \eqref{epapp:sc:push} give
\begin{equation}\label{epapp:sc:rough}
 \int |E_{\psi_m}f|^2 d\mu'_m\lesssim_{\eps,\sigma_1}
 S^{2/3+\eps}\|f\|_2^2.
\end{equation}
We used the original estimate with loss exponent $\sigma_1\eps$ and the inequality $R^{\sigma_1\eps}\le S^\eps$.

For a time interval much shorter than $S$, the loss in \eqref{epapp:sc:rough} still depends on $S$.
A second rescaling makes this loss depend only on the length of the interval.

\begin{lemma}[Auxiliary scale]\label{epapp:sc:aux}
Let $K$ be sufficiently large and $0<m\le\ell=K^{-1}$.
Restrict $\mu'_m$ to a measurable subset of any time interval of length $O(K)$,
and restrict $\mu$ to the corresponding preimage. Retain the same notation and set
\[
 a=\ell/m,\qquad
 \mu_*=a^{-5}(L_\ell^{-1}L_m)_\#\mu,\qquad R_*=K/\ell^3=K^4 .
\]
Then $\mu_*$ has time support of length $O(R_*)$ and
\[
 \mu_*(B_r)\lesssim r^2\quad(r\ge1),\qquad
 \ell^5(L_\ell)_\#\mu_*=\mu'_m.
\]
Suppose that the original phase satisfies the following estimate for all $g_i$
supported in $\xi_*+A_\ell F_i$, $i=1,2$,
\[
 \int |E_{\phi_0}g_1 E_{\phi_0}g_2|\,d\mu_*
 \le B_*\|g_1\|_2\|g_2\|_2 ,
\]
where $F_i$ are measurable subsets of the fixed bounded model frequency domain.
Then for $f_i$ supported in $F_i$,
\begin{equation}\label{epapp:sc:auxbinary}
 \int |E_{\psi_m}f_1 E_{\psi_m}f_2|\,d\mu'_m
 \lesssim \ell^2 B_*\|f_1\|_2\|f_2\|_2.
\end{equation}
\end{lemma}

\begin{proof}
In the coordinates $((x+tu_*)\cdot v,(x+tu_*)\cdot w,t)$,
\[
 L_\ell^{-1}L_m=\operatorname{diag}(a^{-1},a^{-2},a^{-3}),\qquad
 \mu_*(B_r)\lesssim a^{-5}a(a^2r)^2\lesssim r^2 .
\]
The preimage is covered by $O(a)$ balls of radius $O(a^2r)$, and
$\ell^5(L_\ell)_\#\mu_*=\mu'_m$ by composition.
Apply \eqref{epapp:sc:push} at scale $\ell$ in product form. For $\Delta=\psi_m-\psi_\ell$ and
the time midpoint $\tau_0$,
\begin{align*}
 E_{\psi_m}f(y,\tau)
 &=\sum_{n\ge0}\frac{(i(\tau-\tau_0))^n}{n!}
       E_{\psi_\ell}(e^{i\tau_0\Delta}\Delta^n f)(y,\tau),\\
 \sum_{n\ge0}\frac{(CK)^n}{n!}\|\Delta^n f\|_2
 &\le e^{CK\|\Delta\|_\infty}\|f\|_2
 \lesssim \|f\|_2,\qquad \|\Delta\|_\infty\lesssim m+\ell .
\end{align*}
The supports are unchanged. Apply the product estimate termwise to both series;
the time translation is unimodular on the inputs.
\end{proof}

\begin{corollary}[Local square estimate on unit cubes of mass at least $\theta$]\label{epapp:sc:local}
Let $S=Rm^3$ with $m\le R^{-\sigma_0}$, $\sigma_0>0$.
Let $\mathcal X$ be a collection of disjoint unit cubes with $\mu'_m(Q)\ge \theta>0$.
For $1\le K\le S^\delta$, $0<\delta<\sigma_0$, every space-time cube $C$ of side $K$
and every $f$ supported in a fixed enlargement of the model frequency domain satisfy
\begin{equation}\label{epapp:sc:localsup}
 \sum_{\substack{Q\in\mathcal X\\Q\subset C}}\sup_Q |E_{\psi_m}f|^2
 \lesssim_\eps \theta^{-1} K^{2/3+\eps}\|f\|_2^2.
\end{equation}
\end{corollary}
\begin{proof}
Since $Km\le1$, apply Lemmas~\ref{epapp:thm:frac} and \ref{epapp:sc:aux} on $C$:
\[
 \|E_{\psi_m}f\|_{L^2(C,\mu'_m)}^2
 \lesssim_\eps \ell^2 R_*^{2/3+\eps/4}\|f\|_2^2
 =K^{2/3+\eps}\|f\|_2^2 .
\]
For bounded $K$ use the growth bound and compact support. For $F=E_{\psi_m}f$, reproduction gives
\[
 \theta\sum_{Q\subset C}\sup_Q|F|^2
 \lesssim \int\langle b\rangle^{-10}\int_C|F(y+b)|^2\,d\mu'_m(y)\,db
 \lesssim_\eps K^{2/3+\eps}\|f\|_2^2 .
\]
The sum is over $\mathcal X$, and $b$ modulates every input by the same phase.
Taking $\eps\downarrow0$ gives the $S^{o(1)}$ loss for $\theta\ge S^{-o(1)}$.

\end{proof}

\begin{lemma}[Anisotropic root and tube count]\label{epapp:sc:tube}
Suppose that $S\ge R^{\sigma_1}$ with $\sigma_1>0$.
At each point we can record $O((1+\log R)^2)$ real numbers independently of
$B,r$ and the frequency square below.
Let $1\ll B\le S^{1/5}$ and let $\Theta$ be a square in the fixed bounded model frequency domain of side $B^{-1}$
centered at $p^0$. Suppose that on a measurable set $X$, the coordinate $p^0_1$
is at distance at least $r$ from every recorded number, where $C/B\le r\le1$
and $C$ is sufficiently large.
For space-time cubes $H$ in one half-open grid of side $B$, write $m_H=\mu'_m(X\cap H)$ and put
\[
 \mathcal S_\Theta(H)=B^{-3}\int
 \langle (y-y_H)/B\rangle^{-100}|E_{\psi_m}f_\Theta(y)|^2\,dy ,
 \qquad \supp f_\Theta\subset\Theta .
\]
Here $y$ denotes the full space-time variable. Suppose that every tube of the form
\[
 |x'+\tau\nabla\psi_m(p^0)-x'_0|\le C'B,\qquad
 |\tau-\tau_0|\le C'B^2
\]
meets at most $M$ cubes with $m_H>0$, where $C'$ is a sufficiently large fixed constant.
Then
\begin{equation}\label{epapp:sc:tubebound}
 \sum_H m_H^{2/3} B\mathcal S_\Theta(H)
 \lesssim_{\eps,\sigma_1}
 S^{2/3+\eps}r^{-1/3}
 \min(1,M/B)^{1/3}\|f_\Theta\|_2^2 .
\end{equation}
\end{lemma}

\begin{proof}
Use the normals recorded by Lemma~\ref{epapp:lem:plgreedy} at dyadic scales in the original coordinates.
For each normal, take a nearest point on the image of each of the two normal maps.
Recover the corresponding frequency $\xi$ on that branch, record the first coordinate of
$A_m^{-1}(\xi-\xi_*)$ and transport the record by $L_m$.
Take the minimum on a slightly larger compact frequency patch.
There are only countably many normals produced by the plate selection, so we may fix each choice once.
Both normal maps have uniformly Lipschitz inverses on the patch, and the Lipschitz constant of
$p_1$ as a function of the original frequency is at most $C/m$.
If the model first coordinate of a center is within $O(B^{-1})$ of $p^0_1$,
both its normals are therefore at distance at least $c mr$ from the original records on $L_m^{-1}X$.
Indeed, the distance from the nearest point to the center normal is at most twice
the distance from the recorded normal to the center normal.

At $\xi_0=\xi_*+A_m p^0$, start with the root matrix for the original phase given by
\[
 A_0=B^{-1} A_m D_0,\qquad
 P_0=|\det A_0|\asymp m^3 B^{-2}.
\]
Normalize the absolute Hessian determinant by a fixed time rescaling. Since
$A_m^{\mathsf T}D^2\phi_0(\xi_0)A_m=m^3D^2\psi_m(p^0)$, congruence and a fixed scalar
give bounded $D_0^{\pm1}$ and unit root support. The root bounds are
\[
 \|A_0\|^3/P_0\lesssim B^{-1},\qquad RP_0\asymp S/B^2\gg1,\qquad
 |p-p^0|\lesssim B^{-1}\quad\text{at descendant centers}.
\]
At aspect ratio $E$, the thin normal is $O(E^{-1})$ from a lifted null direction.
If $Emr\gg1$, its record distance is $\gtrsim mr$; if $Emr\lesssim1$, use a ball cover.
The fixed time rescaling preserves unoriented distances up to constants, so
\[
 G\lesssim\min(1,(Emr)^{-1/2}),\qquad (EG^2)^{1/3}\lesssim(mr)^{-1/3}
\]
by \eqref{epapp:eq:plgreedy}, for both cube sizes.

Since $m^3\nabla\psi_m(p^0)=A_m^{\mathsf T}(u(\xi_0)-u_*)$, the map after $L_m$
in the original time variable is
\[
 (x',\tau)\mapsto
 \big(B^{-1}D_0^{\mathsf T}(x'+\tau\nabla\psi_m(p^0)),\,c_0 B^{-2}\tau\big),
 \qquad c_0\asymp1 .
\]
The images of $H$ have bounded diameter and volume $O(B^{-1})$; centers in one unit cube
lie in a single tube. The total positive-mass image volume is $O(M/B)$.
By H\"older, split $B\mathcal S_\Theta$ into cube roots of sixth-power integrals over
common translates $H+Bk$ with summable coefficients. Apply \eqref{epapp:eq:tube}
to $L_m^{-1}H$ with $V\lesssim M/B$. The rescaling factor is
\[
 m^{10/3}(Dm^3)^{-1}(Dm^6)^{1/3}=D^{-2/3}m^{7/3},\qquad
 m^{7/3}R^{2/3}(mr)^{-1/3}=S^{2/3}r^{-1/3}.
\]
Here the factors are from mass, squared amplitude, and the cube root of volume, respectively.
Use $R^{\sigma_1\eps}\le S^\eps$ for the loss.
\end{proof}

If $I$ has length $T$ and $\sup_{\supp\wh a}|\phi-\lambda|\le D$, put
$u(x,t)=e^{-it\lambda}U_ta(x)$. The fundamental theorem of calculus and Plancherel give
\begin{equation}\label{time}
 \left\|\sup_{t\in I}|U_ta|\right\|_2^2
 \le \|a\|_2^2+2\int_I\|u(\cdot,t)\|_2\|\partial_tu(\cdot,t)\|_2\dd t
 \le(1+2TD)\|a\|_2^2.
\end{equation}

\section[Proof of Theorem 1.1]{Proof of Theorem~\ref{main}}\label{epapp:endpoint:annular}
\subsection{Transverse interactions}\label{epapp:sec:entropy}
Write $E=E_\Phi$ on a fixed compact frequency domain, with uniform phase-derivative bounds
and finitely many uniformly bi-Lipschitz velocity charts. We adapt the conditional-information and projection argument\footnote{See Section~3 of
OpenAI, \href{https://github.com/openai/math/tree/main/preprints/Endpoint-convergence-for-the-planar-Schrodinger-equation-September-24-2026}{\emph{Endpoint convergence for the planar Schr\"odinger equation}}
(preprint, September 24, 2026), for the quadratic phase.} with three distinct local energies;
see also \cite{ZZ}. Along subsequences $S\to\infty$, write $S^{o(1)}=O_\eta(S^\eta)$ for every
$\eta>0$ (also for the reciprocal in two-sided bounds). Fix each finite list of tests before
diagonalizing; use nested half-open dyadic cubes.

\begin{proposition}[Exclusion of transverse concentration]\label{epapp:prop:tr}
Let $\mathcal X$ be a collection of unit cubes from a single translated grid in a box of side $O(S)$, with at most $S^{o(1)}
r^2$ cubes in each ball of radius $r\ge1$. Assume that for some fixed $\delta>0$, for every cube
$C$ of side $B$ with $1\le B\le S^\delta$, and for all inputs supported in a fixed slightly
larger compact frequency domain,
\begin{equation}\label{epapp:en:local}
 \sum_{Q\in\mathcal X,\ Q\subset C}\sup_Q|Ef|^2
 \le S^{o(1)} B^{2/3}\|f\|_2^2.
\end{equation}
Let $f_i$ be three inputs of unit norm. Suppose the absolute determinant of their propagation
directions $(-\nabla\Phi(\xi_i),1)$ is at least $S^{-o(1)}$ for all choices of $\xi_i$ in the
respective supports. Then the following two bounds cannot hold simultaneously.
\[
 \#\mathcal X\ge S^{2-o(1)},\qquad
 \min_i\sup_Q|Ef_i|\ge S^{-2/3-o(1)}\quad(Q\in\mathcal X).
\]
\end{proposition}

For a cube $C$ of side $B$ and center $(x_C,t_C)$ set
$H_{i,C}=\|\one_{B(x_C,AB)}Ef_i(\cdot,t_C)\|_2$ with $A$ fixed large.
By Corollary~\ref{epapp:secmass:eq}, for $1\le B\le S$,
\[
 \sum_{\ell(C)=B}\prod_i H_{i,C}
 +\sum_{Q\in\mathcal X}\prod_i\sup_Q|Ef_i|
 \lesssim S^{o(1)}\prod_i\|f_i\|_2 .
\]
Fixed-power small support enlargements preserve transversality. Enlarging $A$ by $S^{o(1)}$
costs only $S^{o(1)}$.

\par\noindent\textbf{Recovery on child cubes.}\quad
Let $B=S^r$, $r>0$, $F=Ef$, and set
\[
 F_C=(2\pi)^{-2}E\!\left(e^{-it_C\Phi}\chi\widehat{\one_{B(x_C,AB)}F(\cdot,t_C)}\right),
 \quad
 \chi|_{\supp f}=1,\quad
 \supp\chi\subset(\supp f)_{O(B^{-1/2})},\quad
 |\partial^\beta\chi|\lesssim_\beta B^{|\beta|/2}.
\]
Obtain $\chi$ by smoothing the indicator of an enlarged support. Plancherel bounds the input norm by $CH_{i,C}$.
For $|x-x_C|+|t-t_C|\le3B$ and $|y-x_C|>AB$, apply
\eqref{epapp:eq:offkernel} with $q=B^{-1/2}$ and $|x-y|\asymp|y-x_C|$. Cauchy--Schwarz in $y$ gives
$|F-F_C|\lesssim_M B^{1-M/2}\|f\|_2$; an entire child slice costs at most a further $O(B)$.
Thus at each fixed finite list of scales the error is $O_N(S^{-N})$ for arbitrary $N$.

For frequency width $q$ and side $B=q^{-1}$, use cutoff width $O(q)$ and spatial radius
$AS^\eta/q$. The exterior uses \eqref{epapp:eq:offkernel}; inside, frequency Cauchy--Schwarz
costs $O(q)$, the square root of the area.
Velocity localization uses $O(1)$ inverse charts. All families use the same enlarged radius
and frequency margin $O(q)$ in the local square estimate.

\par\noindent\textbf{Pigeonholing.}\quad
On nested rational scales $\ell(C)\asymp S^r$, pigeonhole from fine to coarse in the number of
children and the three slice norms. At each step keep the class with most unit descendants
and prune to a common number of children. By recovery, a cutoff with margin $S^{-r/2}$,
and Cauchy--Schwarz, the occupied slice norms lie between $S^{-2/3-o(1)}$ and $O(1)$.
There are only polylogarithmically many classes. Retain the first $n(S)$ scales, with
\[
 n(S)\to\infty,\quad n(S)\log\log S=o(\log S),\qquad
 (C\log S)^{O(n(S))}=S^{o(1)}.
\]
Choose the scales distinct for each $S$ and pass to a subsequence on the same nested trees:
\[
 \#\{Q\subset C:\ Q\text{ retained}\}=S^{a(r)+o(1)},\qquad
 H_{i,C}=S^{c_i(r)-2/3+o(1)}.
\]
On a cube $C$ of side $S^r$ recover the three waves on its unit descendants by the preceding
truncation. By \eqref{epapp:secmass:eq2},
\[
 S^{a(r)-2-o(1)}\ \le\ \sum_{Q\subset C}\prod_i\sup_Q|Ef_i|
 \ \le\ S^{\sum_i c_i(r)-2+o(1)} .
\]
On the other hand, there are $S^{2-a(r)+o(1)}$ retained cubes of side $S^r$, so
\eqref{epapp:secmass:eq1} gives
\[
 S^{2-a(r)+\sum_i c_i(r)-2+o(1)}\le S^{o(1)}.
\]
Consequently,
\[
 \sum_i c_i(r)=a(r),\qquad
 0\le c_i(u)\le c_i(r),\qquad 0\le a(r)-a(u)\le3(r-u)\ (u\le r),\qquad a(r)\le2r .
\]
Use recovery and Plancherel for monotonicity, child counting for the Lipschitz bound,
and the ball count for the last inequality. Hence the functions extend continuously.
Since there are $O(S^{3(1-r)})$ cubes at level $r$, $a(1)=2$; also $c_i\le2/3$ by the slice norm bound.
Thus
\[
 a(0)=c_i(0)=0,\qquad a(1)=2,\qquad c_i(1)=2/3,\qquad
 2c_i(r)\ge a(r)-2r/3\quad(r<\delta).
\]
The last inequality is \eqref{epapp:en:local} for the recovered wave.

Fix rational $0<s<t<1$, $t<2s$. Normalize the inputs by their slice norms on a parent of side
$S^t$. Partition frequencies at side $S^{-s}$ with $\sum_\theta\chi_\theta^2=1$.
Fourier series on fixed enlargements synthesize packets with coefficients $c_{i,T}$ and weights
$w_i(T)=|c_{i,T}|^2$. Parseval and bounded overlap give
\[
 \sum_Tw_i(T)\lesssim1,\qquad
 \|f_{i,\mathcal T}\|_2^2\lesssim\sum_{T\in\mathcal T} w_i(T).
\]

For a unit packet centered at $x_T$ with velocity $u$,
\[
  |F_T(x,\tau)|\le 
 C_M S^{-s}(1+S^{-s}|x+\tau u-x_T|)^{-M}
 \quad (|\tau|\lesssim S^t),
\]
where the pointwise bound follows by subtracting the tangent plane ($S^{t-2s}<1$).
For each square the $S^s$-spaced centers give the squared tail
$O_M(S^{-2s-(2M-2)\eta})$ beyond relative distance $S^\eta$. Thus the discarded wave is
\[
 O_M\big((S^{2s}S^{-2s-(2M-2)\eta})^{1/2}\big)=O_M(S^{-(M-1)\eta}).
\]
Take $\eta\downarrow0$ diagonally with $M$ large. The retained tubes meet the dilated parent
and have width $S^{s+o(1)}$. Absorb the time shift in the localized input; the support enlargement
$O(S^{-t/2}+S^{-s})$ preserves transversality.

For $s\le r<t$ let $E_i(C)$ denote the total weight of tubes meeting a fixed dilate of the cube
$C$ of side $S^r$. The dilate contains the slice, and the dilate of an intermediate cube
contains the dilates of its terminal descendants. Recovering the slice and using the norm bound
for subfamilies gives
\[ E_i(C)\ge S^{-2(c_i(t)-c_i(r))-o(1)} .\]
At $r=t$ use the total weight. For $r<t$ thicken each incident tube to width $S^{r+o(1)}$,
so it covers each incident cube. On the dilated parent $\mathcal B$ of side $O(S^t)$,
Bennett--Carbery--Tao \cite[Theorem 1.15]{BCT} gives
\[
 \sum_C\prod_i E_i(C)^{1/2}
 \lesssim S^{-3r}\int_{\mathcal B}
       \prod_i\Big(\sum_Tw_i(T)\one_{\widetilde T}\Big)^{1/2}
 \le S^{o(1)} .
\]
Indeed, split into $S^{o(1)}$ angular classes and send each triple of central directions
to the coordinate axes with distortion $S^{o(1)}$. After rescaling $\mathcal B$ to unit size,
put $\delta_*=S^{r-t+o(1)}$. The weighted estimate (by repetition and rational approximation) yields
\[
 S^{-3r} S^{3t+o(1)}\delta_*^{3-\varepsilon}
       \prod_i\Big(\sum_T w_i(T)\Big)^{1/2}\le S^{\varepsilon+o(1)} .
\]
Take $\varepsilon\downarrow0$; the lossless multilinear Kakeya estimate of Guth \cite{GuthK}
also suffices. There are $S^{a(t)-a(r)+o(1)}$ cubes, and each product is $\ge S^{a(r)-a(t)-o(1)}$.
Cubes on which a weight exceeds its lower bound by $S^\eta$ thus form a proportion
$O(S^{-\eta/2+o(1)})$. Since descendant counts are uniform, a uniform terminal cube has
\[
 E_i(C)=S^{-2(c_i(t)-c_i(r))+o(1)}
\]
at its ancestors with probability tending to one, simultaneously at any fixed finite list of scales.

\par\noindent\textbf{Sampling typical terminal cubes.}\quad
Sample uniformly among the terminal cubes satisfying the weight bounds at all tested ancestors.
The retained proportion is $1-o(1)$; keep every unit descendant of each sampled cube $P$.
Use the original incident weights $E_i(C)$. Normalizing the incident inputs at $P$ divides
the parent-normalized waves by $E_i(P)^{1/2}$, with
\[
 H_{i,\mathrm{parent}} E_i(P)^{1/2}=S^{c_i(s)-2/3+o(1)},\qquad
 \frac{S^{a(s)+o(1)}S^{-2-o(1)}}{\prod_i(H_{i,\mathrm{parent}} E_i(P)^{1/2})}
 \ge S^{-o(1)} .
\]
The second bound is the sum of unit-cube triple products after normalization.
For a direction cell of width $q=S^{-v}$, $0<v<\min(s,\delta)$, restrict one input to that
cell. On a slice $C$ of side $q^{-1}$, localization and the square estimates for the other
two inputs give
\[
 \sum_{Q\subset C}\prod_i\sup_Q|Ef_i|
 \lesssim S^{o(1)}q(q^{-1})^{2/3}\prod_i H_{i,C}.
\]
The restricted wave costs $O(q)$ by frequency Cauchy--Schwarz. Use margin $O(q)$ and
spatial enlargement $S^\eta$: $M$ integrations by parts cost $S^{-M\eta}$ on the tail
and the larger slices cost $S^{O(\eta)}$; first take $M$ large, then $\eta\downarrow0$
diagonally. The other wave bounds apply on slightly enlarged supports.
Summation in $C$ costs $S^{o(1)}$, so each cell contributes at most $S^{o(1)}q^{1/3}$.
In the nested angular grids remove maximal cells with weight $>q^{1/6}$, successively in
the three families. At each tested scale the loss is
\[
 O(q^{-1/6}) S^{o(1)} q^{1/3}=S^{o(1)}q^{1/6}.
\]
The remaining triple sum is $\ge S^{-o(1)}$. The triple product bound and the subfamily
norm bound force the surviving weight fraction in each family to be $\ge S^{-o(1)}$.

Write $W_i(P)$ for the remaining \emph{original} weight. We have
\[
 W_i(P)\ge S^{-2(c_i(t)-c_i(s))-o(1)},\qquad
 \Pr(T_i=T\mid X=P)=\frac{w_i(T)\mathbf1_{\{T\ {\rm retained\ at}\ P\}}}{W_i(P)}
.\]

Given $X=P$, draw $T_1,T_2,T_3,T_1'$ independently ($T_1'$ from family $1$). For each tested $v$,
\[
 \sup_{\mathcal B:\,\operatorname{rad}\mathcal B=S^{-v}}
 \Pr\{\operatorname{dir}T_i\in\mathcal B\mid X=P\}\le S^{-v/6+o(1)}.
\]
A ball meets $O(1)$ cells of that width; the normalization is $W_i(P)$, not $E_i(P)$.

\subsubsection{Saturation of conditional information bounds}\label{epapp:en:info}
Put $L=S^{t-s}$ and rescale the parent to a unit cube. Let $X$ be uniform on the retained
typical terminal cubes, and let $X_u$ denote its ancestor at scale $L^{-u}$. Thus $X_0$ is
trivial and $X_1=X$. Set
\[
 r=t-u(t-s),\qquad F(u)=\frac{a(t)-a(r)}{t-s},\quad
 g_i=a-2c_i,\qquad G_i(u)=\frac{g_i(t)-g_i(r)}{t-s}.\]
Evaluate the information $I(A\mid B)=-\log_L\Pr(A\mid B)$ at the sampled labels and let the
entropy $H$ be its expectation. By the uniformity of the tree, each ancestor has probability at
most $L^{-F(u)+o(1)}$, and there are at most $L^{F(u)+o(1)}$ possible ancestors. Thus
$I(X_u)=F(u)+o_{\Pr}(1)$. Here and below, we work first with any fixed finite list of
scales.

Given $C=X_u$, $\sum_{T\ {\rm possible}} w_i(T)\le E_i(C)$. Hence the sampled $T=T_i$
satisfies $\Pr(T_i=T\mid C)\ge L^{-\lambda}w_i(T)/E_i(C)$ except with probability
$\le L^{-\lambda}$ (sum over the failing labels).
Write $R_i(P,T)$ for retention at $P$. Bayes and the typical bound
$\Pr(X=P\mid C)\le S^{a(s)-a(r)+o(1)}$ from the two cube probabilities give
\[
 \Pr(X=P\mid C,T)=
 \frac{\Pr(X=P\mid C)w_i(T)R_i(P,T)}{W_i(P)\Pr(T_i=T\mid C)}
 \le S^{a(s)-a(r)+o(1)}\,\frac{E_i(C)}{W_i(P)}
 \le L^{-G_i(1)+G_i(u)+o(1)}
\]
with probability $1-o(1)$, taking $\lambda\downarrow0$ slowly. The sum of the three
remaining-level information lower bounds is $F(1)-F(u)$.

\par\noindent\textbf{Simultaneous equality in the three bounds.}\quad
Since $\sum_i c_i=a$, also $\sum_i g_i=a$. Use the following implication for $I_{i,L}\ge0$:
\[
 I_{i,L}\ge b_i-o_{\Pr}(1),\quad
 \limsup_L\sum_i\mathbb E I_{i,L}\le\sum_i b_i
 \quad\Longrightarrow\quad I_{i,L}=b_i+o_{\Pr}(1).
\]
Indeed, $0\le(b_i-I_{i,L})_+\le (b_i)_+$ and its expectation tends to zero. Hence
$\sum_i\mathbb E(I_{i,L}-b_i)_+\to0$ by the upper bound, and Markov applies.

Partition $[u,1]$ into blocks of length at most $b$, with parent and child labels $C,U$.
Use the same direction label $D$ at resolution $L^{-b}$ in every block. Quantize the child
coordinates in the three representative directions to get $Z=(Z_1,Z_2,Z_3)$. Given $(C,D)$,
$U$ and $Z$ determine one another up to $L^{o(1)}$ choices; given $(C,D,T_i)$,
$Z_{\ne i}$ has $L^{o(1)}$ choices (angular displacement at most the child side, up to subpower factors).
Thus
\[
 \sum_i H(U\mid C,D,T_i)
 \le \sum_i H(Z_i\mid C,D,Z_{\ne i})+o(1)
 \le H(U\mid C,D)+o(1).
\]
The entropy cost of dropping $D$ telescopes over the nested labels $C_j$:
\[
 \sum_j\{H(C_{j+1}\mid C_j,T_i)-H(C_{j+1}\mid C_j,T_i,D)\}
 =H(D\mid C_0,T_i)-H(D\mid C_{\rm last},T_i)
 \le H(D)=O(b)+o(1).
\]
Since $H(X_u)=F(u)+o(1)$ by the count and maximal probability, sum the block bounds to get
\[
 \limsup_{L\to\infty}\sum_i H(X\mid X_u,T_i)\le F(1)-F(u)+O(b).
\]

Let $b\downarrow0$. The expectation bound and the lower bounds in probability give
\[
 I(X\mid X_u,T_i)=G_i(1)-G_i(u)+o_{\Pr}(1),\qquad
 I(X_u\mid T_i)=I(X\mid T_i)-I(X\mid X_u,T_i)=G_i(u)+o_{\Pr}(1).
\]
This holds for $T_1'$ as well. For $u\le v$, a given tube meets at most
$L^{v-u+o(1)}$ descendant labels inside a fixed $X_u$. Hence
\[
 0\le I(X_v\mid X_u,T_i)\le v-u+o_{\Pr}(1),\qquad
 0\le G_i(v)-G_i(u)\le v-u .
\]
Only the number of cube labels, not the number of tube labels, enters the tail bound.

\par\noindent\textbf{Labels of subpower multiplicity.}\quad
If, given $W$, $B$ has at most $L^{o(1)}$ values, then
\[
 \Pr(I(B\mid W)>\eta)\le L^{-\eta+o(1)},\qquad I(B\mid W)=o_{\Pr}(1).
\]
If $(W,A)$ determines $B$ up to $L^{o(1)}$ choices, the chain rule gives
$I(B\mid W)\le I(A\mid W)+o_{\Pr}(1)$. Equality up to $o_{\Pr}(1)$ holds for two such encodings.
We use nested dyadic grids with a common origin; the terminal label determines every prefix,
and the original cube labels and dyadic labels differ by at most subpower multiplicity.

Take a common differentiation point $r_0$ of $a,g_i$ with $a'(r_0)>0$ and shrink rational
intervals $[s,t]$ comparably about it. For the $n$th interval take $S$ so large that the
first $n$ rational tests have errors $\le(t-s)/n$ in base-$S$ exponents, with vanishing
exceptional probabilities and $L=S^{t-s}\to\infty$. In the angular bound use $v=(t-s)u$:
a ball of radius $L^{-u}$ has conditional mass $\le L^{-u/6+o(1)}$. Along the diagonal,
\[
 I(X_u)=Au+o_{\Pr}(1),\quad I(X_u\mid T_i)=\rho_i u+o_{\Pr}(1),\quad
 A=a'(r_0)=\sum_i \rho_i,\quad \rho_i=g_i'(r_0)\in[0,1].
\]
Relabel so $h=\rho_1\ge\rho_2\ge\rho_3$; $A>0$ gives $h>0$. Take the repeated draw
from the newly labeled first family.

For a block of length $b\le b_*$ let $C,U$ be the parent and relative $u$-prefix labels,
$u\le b$. At resolution $L^{-b_*}$ record directions $D_0$ of the reference tubes and
$D_1=(D_0,B)$ with the repeated direction cell $B$. Both coordinate systems use $D_0$.
For a reference tube, the repeated tube or a trivial label $T$, put
\[
 \ell_{T,k}=[I(U\mid C,T)-I(U\mid C,T,D_k)]_+,\qquad k=0,1 .
\]
The probability ratio has mean at most one, so
\[
 \Pr\{I(U\mid W,V)-I(U\mid W)>\eta\}\le L^{-\eta},\qquad
 \mathbb E\ell_{T,k}\le H(U\mid C,T)-H(U\mid C,T,D_k)+1/\log L.
\]
Sum over disjoint blocks and telescope for each prefix (inserting gaps when needed):
$m$ prescribed prefixes per block cost $O(mb_*)+o(1)$. Fix $m$ before $b_*$.
For child coordinates $Z=(Z_1,Z_2,Z_3)$, the omitted coordinates $Z_{\ne i}$ have
$L^{o(1)}$ choices given $C,D_k,T_i$. Thus
\[
 I(Z_i\mid C,D_k,Z_{\ne i},T_i)=I(U\mid C,D_k,T_i)+o_{\Pr}(1).
\]
Remove $T_i$ and then any subset of $Z_{\ne i}$ using the ratio bound. For each term
of a coordinate chain the lower bound is $\rho_i u-\ell_{T_i,k}-o(1)$, and the total
is $\le Au+o(1)$. Order the coordinates of $J$ first and apply the lower bounds on
$J$ and on $J^c$ to obtain
\[
 \left| I(Z_J\mid C,D_k)-u\sum_{i\in J}\rho_i\right|
 \le \sum_i\ell_{T_i,k}+o(1).
 \tag{E1}\label{epapp:special:E1}
\]
All comparisons hold on a common event of probability $1-o(1)$.

Express the repeated direction in the exact basis of the three reference directions and
normalize its first coordinate to one. Write $a_2,a_3$ for the remaining coordinates. This map
and its inverse have subpower distortion since the three directions remain transverse when the
first is replaced by the repeated direction.
Indeed, take the exact reference directions $\mathbf d_i$ and the repeated direction $\mathbf d'$ with last coordinate one. The first coefficient $\beta$ and the inverse map are
\[
 \beta=\frac{\det(\mathbf d',\mathbf d_2,\mathbf d_3)}{\det(\mathbf d_1,\mathbf d_2,\mathbf d_3)},\qquad
 \mathbf d'=\frac{\mathbf d_1+a_2\mathbf d_2+a_3\mathbf d_3}{1+a_2+a_3},
 \qquad |\beta|+|\beta|^{-1}\le L^{o(1)} .
\]

Suppose both $d_j=h+\rho_j<2$, $j=2,3$. Since $h\ge\rho_j$ and $h>0$,
$0<d_j<2$ and $\rho_j\le d_j/2$. We use a common point set fixed by $D_0$ before
conditioning on $B$; fixing $B$ first could select only an exceptional direction.

Write $N_\Delta(A)$ for the minimum number of balls of radius $\Delta$ covering $A$. We use the
planar case of He \cite[Theorem~1, arXiv version]{He}. Given $0<d<2$ and $\kappa>0$, there exists $\epsilon>0$
with the following property. Let $A$ lie in the unit ball and let $\lambda$ be a probability
measure on the space of unoriented lines through the origin. Assume, for all centers and
$\Delta\le r\le 1$, that
\[
 N_\Delta(A)\ge\Delta^{-d+\epsilon},\quad
 N_\Delta(A\cap B(x,r))\le\Delta^{-\epsilon}r^\kappa N_\Delta(A),\quad
 \lambda(B_{\rm ang}(V,r))\le\Delta^{-\epsilon}r^\kappa .
\]
Then for all sufficiently small $\Delta$, outside a set of directions of $\lambda$-measure at
most $\Delta^\epsilon$, projection onto each remaining direction $V$ satisfies, simultaneously
for all $A'\subset A$ with $N_\Delta(A')\ge\Delta^\epsilon N_\Delta(A)$,
$N_\Delta(\pi_V A')\ge\Delta^{-d/2-\epsilon}$. Angular distance is measured by the sine of the
angle. This planar theorem is due to Bourgain \cite{BourgainProj}. We use the formulation of
He's general result.

For each $j$ and angular exponent $\gamma>0$, apply He \cite[Theorem~1, arXiv version]{He} with
$n=2,m=1,\alpha_{\rm He}=d_j,\kappa_{\rm He}=\frac12\min(h,\gamma)$. This gives a tolerance
$\epsilon_{\rm He}(j,\gamma)$. Choose a positive rational $\zeta(j,\gamma)$ so small that each
absolute constant times $O(\zeta)$ used below is less than one tenth of this
tolerance.

Given the exact labels $W=(X,T_1,T_2,T_3)$, put
\[
 h_j(u)=-\log_L \Pr\bigl(|a_j^{\rm new}-a_j|\le L^{-u}\mid W,a_j\bigr),\]
where $a_j$ comes from $T'_1$ and $a_j^{\rm new}$ from a fresh conditionally independent draw.
On any prescribed finite rational grid, with probability tending to one,
\[
 h_2(u)+h_3(u)\ge\kappa u-o(1),\qquad \kappa=1/12 .
 \tag{E2}\label{epapp:special:E2}\]
Condition on $W$. At scale $L^{-u}$ let $J$ be the sampled joint cell and $J_j$ its marginal cells. The
direction dispersion bound gives $p(J)\le L^{-u/6+o(1)}$. For each fixed $\eta>0$,
\[
 \Pr\{p(J)<L^{-\eta}p(J_2)p(J_3)\}\le L^{-\eta},\qquad
 \Pr\{p(J_j^*)>L^\eta p(J_j)\}\lesssim L^{-\eta},
\]
where $J_j^*$ includes the boundedly many neighbors of $J_j$. Sum over cells for the first
bound and use bounded overlap for the second. Taking $\eta\downarrow0$ gives \eqref{epapp:special:E2}.

Fix the parameters and grids in this order:
\[
 \gamma_3=\kappa/4,\quad \zeta_3=\zeta(3,\gamma_3),\quad
 0<c<\tfrac1{100}\min(\kappa,\zeta_3),\quad
 \gamma_2=c/2,\quad \zeta_2=\zeta(2,\gamma_2).
\]
For a small rational $b_*>0$, let $\mathcal V$ be a rational grid on
$[\zeta_2 b_*/10,b_*]$ of mesh at most $\zeta_2 b_*/10$. For each $v\in\mathcal V$ test the
full prefix grid $\mathcal U_v$ on $[0,v]$, of mesh at most $\min(\zeta_2,\zeta_3)v/20$;
all endpoints are included. Test \eqref{epapp:special:E2} on
$\mathcal V\cup\bigcup_v\mathcal U_v$, whose cardinality is bounded independently of $b_*$.
If $h_2(v)\ge cv$ on $\mathcal V$, monotonicity, rounding down and $h_2\ge0$ give
\[
 (j,b)=(2,b_*),\qquad h_2(u)\ge\gamma_2u-\zeta_2 b\quad(u\in\mathcal U_b).
\]
Otherwise choose a failed $v$ and use \eqref{epapp:special:E2}:
\[
 (j,b)=(3,v),\qquad h_3(u)\ge \kappa u-cv-o(1)\ge\gamma_3u-\zeta_3 b
 \quad(u\in\mathcal U_b).
\]

Let $N_0$ be the number of candidate choices, bounded independently of $b_*$. Put $p_0=1/(2N_0)$.
For every choice $(j,b)$, the average expected total cost over the disjoint $b$-blocks
(all tested prefixes and conditions) is $O_{\zeta_2,\zeta_3}(bb_*)+o(1)$.
Choose $b_*$ so that this is $<p_0\zeta_j b/4$ for all choices for large $L$.
On a subsequence some $(j,b)$ succeeds with probability $\ge p_0$. Select a block with
expected cost $<p_0\zeta_j b/4$. By Markov,
\[
 \Pr\{\text{total cost}>\zeta_j b\}\le p_0/4,\qquad
 \Pr(\mathcal G)\ge 3p_0/4-o(1).
\]
Here $\mathcal G$ also imposes the finite list of probability-$1-o(1)$ comparisons.
Write $(\zeta,\gamma)=(\zeta_j,\gamma_j)$. The coordinates of $D_0$ are fixed at every resolution.

On the chosen block set $K=L^b$, $\Delta=K^{-1}$, $Y_u=(Z_1,Z_j)$, using nested grids as the
resolution varies. For each fixed $C,D_0$ represent the final labels by cell centers
$y=(y_1,y_j)$ in normalized parent coordinates. The direction representatives give a slope
$\tilde a_j(B)$ with error at most $K^{-1}L^{o(1)}$. Let $\Pi$ be the cell label of $y_j-\tilde
a_j(B)y_1$ at resolution $\Delta$. Given $C,D_1,T'_1$, there are only a subpower number of
possibilities for $\Pi$, since the variation along the repeated tube cancels up to the angular
and thickness errors. Given also the first coordinate, the whole fine cube is determined up to
subpower multiplicity, since the reciprocal of the first component of the repeated direction is
bounded by a subpower.
With $W'=(C,D_1,T'_1)$ the chain rule gives
\[
 \begin{aligned}
 I(Y_b\mid\Pi,W')&= I(Y_b\mid W')-I(\Pi\mid W')\\
 &\ge I(U\mid W')-o_{\Pr}(1)
 \ge hb-\ell_{T'_1,1}-o_{\Pr}(1).
 \end{aligned}
\]
Here $I(U\mid W',Y_b)$ and $I(\Pi\mid W')$ tend to zero in probability by the two multiplicity bounds. Removing $T'_1$ by the probability ratio estimate gives
\[
 I(Y_b\mid\Pi,C,D_1)
 \ge I(Y_b\mid\Pi,C,D_1,T'_1)-o(1)
 \ge hb-O(\zeta b)-o(1).\]
Using \eqref{epapp:special:E1} and the fact that $\Pi$ is a function of $Y_b,D_1,C$, we obtain
\[
 I(\Pi\mid C,D_1)\le (d_j-h)b+O(\zeta b)+o(1)=\rho_j b+O(\zeta b)+o(1).\]
We keep these comparisons on the success event, discarding an additional set of probability
tending to zero.

Fix $C,D_0$ so that the conditional probability $p$ of success is bounded below by a positive
constant. Write $\mu$ for the law conditioned on this pair, before conditioning on success. Put
$\tau=C_1\zeta$ with a sufficiently large absolute constant $C_1$. By \eqref{epapp:special:E1} and the last bound,
every successful sample satisfies
\[
\begin{aligned}
 K^{-d_j-\tau}\le&\ \mu(Y_b=y)\le K^{-d_j+\tau},&
 \mu(Y_b=y\mid B)&\le K^{-d_j+\tau},\\
 &\mu(Y_u=y_u)\le K^\tau L^{-hu},&
 \mu(\Pi=\pi\mid B)&\ge K^{-\rho_j-\tau}.
\end{aligned}\]
Let $\mathcal A$ be the set of planar cell centers arising from successful samples and $\mathcal
A_B$ its subset arising from samples with direction cell $B$. Then
\[
 pK^{d_j-\tau}\le\#\mathcal A\le K^{d_j+\tau}.\]

Use $O(1)$ coarser prefix cells with scale $L^{-u}$, where
$u\le\log_L(1/r)\le u+\zeta b/20$. The preceding probability bounds give
\[
 \frac{\#(\mathcal A\cap B(y,r))}{\#\mathcal A}
 \lesssim \frac{K^\tau L^{-hu}\,K^{d_j+\tau}}{pK^{d_j-\tau}}
 \lesssim p^{-1}K^{O(\tau)}r^h.
\]
Keep $B$ with $\mu(\mathcal G\mid B)\ge p/2$; their successful mass is $\ge p/2$.
For each such $B$,
\[
 \#\mathcal A_B\ge (p/2)K^{d_j-\tau},\qquad
 N_\Delta(\pi_{\tilde a_j(B)}\mathcal A_B)
 \lesssim K^{\rho_j+\tau}\le K^{d_j/2+\tau}.
\]
Indeed each successful $\Pi$ has conditional probability at least $K^{-\rho_j-\tau}$.
Here $\pi_a$ is orthogonal projection onto $\operatorname{span}(-a,1)$; dividing the
scalar projection by $\sqrt{1+a^2}$ does not increase the cell diameter.

Normalize the retained successful mass and push it forward to these lines. To test an angular
ball of radius $r\ge\Delta$ first condition on the exact $W$, which already determines $C,D_0$.
If a successful sample falls in the ball, center a slope interval at its exact slope. All exact
slopes from successful samples in the ball lie within radius $(r+\Delta)L^{o(1)}$ of this
center, even across the cut in an angular coordinate for unoriented lines. Indeed,
\[
 |\sin\angle((-a,1),(-a',1))|
 =\frac{|a-a'|}{\sqrt{(1+a^2)(1+(a')^2)}},\qquad |a|+|a'|\le L^{o(1)}.\]
By the marginal dispersion bound at this successful center and rounding to a coarser test point,
the original conditional probability of retained successful samples in the ball is at most
$K^{O(\tau)}r^\gamma$. Integration over $W$ and normalization cost at most $2/p$, independently
of the probabilities of individual direction cells.

Contract the set into the unit ball by a factor $K^{-o(1)}$. Each $\Delta$-ball then
contains at most $K^{o(1)}$ centers. The cardinality, ball, and direction bounds thus give
the three hypotheses of He with tolerance $\epsilon_{\rm He}$. Also
\[
 N_\Delta(\mathcal A_B)\ge\Delta^{\epsilon_{\rm He}}N_\Delta(\mathcal A),\qquad
 N_\Delta(\pi_{\tilde a_j(B)}\mathcal A_B)\le K^{d_j/2+\tau+o(1)}.
\]
He gives $\ge K^{d_j/2+\epsilon_{\rm He}}$ for every large subset on a set of directions
of measure $\ge1-\Delta^{\epsilon_{\rm He}}$. This is incompatible with the last display:
$\mathcal A$ is fixed by $C,D_0$, and each retained direction has such a subset
(even when several labels give the same line). Therefore one $d_j=2$, and
\[
 h=\rho_j=1,\qquad a'(r)\in\{0\}\cup[2,3]\quad\text{a.e.}
\]

Fix rational $s<v<t<2s$ with $t-s<\delta/2$, $a(t)>a(v)$. For some $i$,
$G_i(u)>0$ at $u=(t-v)/(t-s)$. Given $T_i$, independently resample $X'$ and write
$p_C=\Pr(X_u=C\mid T_i)$. Neighbor counting and $2pq\le p^2+q^2$ give
\[
 \Pr(\operatorname{dist}(X,X')\le S^v)
 \lesssim\mathbb E\sum_C p_C^2=\mathbb E p_{X_u}\to0
\]
by the information limit, in the unscaled coordinates. Given $X$, each far candidate
restricts the tube direction to a ball of radius $S^{s-v+o(1)}$. There are
$S^{a(t)-a(s)+o(1)}$ candidates, so dispersion before observing $X'$ gives
\[
 1-o(1)\lesssim S^{a(t)-a(s)-(v-s)/12+o(1)},\qquad
 a(t)-a(s)\ge(v-s)/12 .
\]
The inequality extends to real triples. On a nonterminal plateau ending at $v$, fix $s<v$
in the plateau and let $t\downarrow v$ for a contradiction. Before a terminal plateau the
inequality with $v\uparrow t$ gives $a'\ge1/12$, hence $a'\ge2$ a.e. by the projection step.
Since $a(r)\le2r$ and $a(1)=2$, there is no nontrivial terminal plateau and $a(r)=2r$.
For small $r$, $2c_i(r)\ge a(r)-2r/3$ and $\sum_i c_i(r)=2r$ give $c_i(r)=2r/3$.
Thus all $g'_i=2/3$ there, contradicting $\max_i g'_i=1$.

This proves Proposition~\ref{epapp:prop:tr}.\hfill$\square$

Use either $(\phi_0,\omega)$ with $\omega(B_r)\lesssim r^2$ for $r\ge1$ on a time slab of
length $O(S)$, or $(\psi_m,\omega)=(\psi_m,\mu'_m)$ with
\[
 S=Rm^3\ge R^{\sigma_1},\qquad m\le R^{-\sigma_0},\qquad \sigma_0,\sigma_1>0.
\]
\begin{corollary}\label{epapp:en:gain}
There are $\delta_1,\delta_2>0$ such that on any box of side $O(S)$, for three inputs of unit
norm whose propagation directions have absolute determinant at least $S^{-\delta_1}$ for every
choice of one frequency in each support, we have
\[
\int_{\text{box}}\min_{1\le i\le3}|Ef_i|^2\,d\omega\lesssim S^{2/3-\delta_2}.
\]
\end{corollary}
\begin{proof}
Otherwise let both exponents tend to zero and choose a sequence $S\to\infty$ on which the
left-hand side is at least $S^{2/3-o(1)}$.
Write $m_Q=\omega(Q\cap\text{box})$ and let $V_Q$ be the minimum of the three suprema on the
unit cube. For the light cubes with $m_Q\le S^{-\eta}$,
\[
 \sum_{\rm light}m_Q V_Q^2
 \le\Big(\sum_{\rm light}m_Q^3\Big)^{1/3}
        \Big(\sum_Q V_Q^3\Big)^{2/3}
 \lesssim S^{2/3-2\eta/3+o(1)}.
\]
Here the total mass is $O(S^2)$ and the transverse product estimate bounds the second factor.
The total mass bound also allows us to discard cubes with $V_Q$ below $S^{-2/3-\eta}$. Let
$\eta$ tend slowly to zero and denote the remaining family by $\mathcal X$. By $m_Q\lesssim1$
and H\"older's inequality,
\[
 S^{2/3-o(1)}\le\sum_{Q\in\mathcal X}m_QV_Q^2
 \lesssim(\#\mathcal X)^{1/3}\Big(\sum_Q V_Q^3\Big)^{2/3}
 \lesssim(\#\mathcal X)^{1/3}S^{o(1)} .
\]
Thus at least $S^{2-o(1)}$ cubes remain. They inherit the ball count bound with a subpower
loss.
Each remaining cube has mass at least $S^{-o(1)}$, so \eqref{epapp:sc:localsup} gives
\eqref{epapp:en:local}. For the original phase the same reproducing kernel argument applies with
Lemma~\ref{epapp:thm:frac} at scale $B$. This contradicts Proposition~\ref{epapp:prop:tr}.
\end{proof}

\subsection{Lifted velocity lines}\label{epapp:sec:curve}

We use the two classes of phases $\Phi$ and measures $\omega$ from Corollary~\ref{epapp:en:gain}.
Write $u=\nabla\Phi$ for the velocity and $w=(-u,1)$ for the propagation direction. For a line
$\Lambda$ in the velocity plane, lift its preimage under $\nabla\Phi$ to the graph
$(\xi,\Phi(\xi))$, obtaining a curve $\Gamma_\Lambda$. Two quantities will be important, the
determinant of three tangents and the inner product of a tangent with the propagation direction
at another point.

For the original phase rotate the velocity line to the form $(s,b)$. With $m_0=(2-\alpha)/(1-\alpha)>2$
the lifted curve is
\[
 \Gamma(s)=\big(\xi(s),\phi_0(\xi(s))\big),\qquad
 \xi(s)=\alpha^{1/(1-\alpha)}(s^2+b^2)^{-m_0/2}(s,b).
\]
On the fixed compact velocity annulus, division of $\Gamma'(s)$ by a positive scalar bounded
above and below gives
\[
 V_b(s)=(b^2+(1-m_0)s^2,\,-m_0bs,\,(1-m_0)s(s^2+b^2)).
\]
For four parameters $s_i$ with $|s_i-s_j|\ge a$ and $|b|\ge a$, let $\mathcal V$ be their
Vandermonde matrix. The coefficient matrix of $V_b$ has a $3$-minor of size $\gtrsim |b|^3$.
Cauchy--Binet and $\|\mathcal V^{-1}\|\lesssim a^{-C}$ give
\[
 \max_{1\le i<j<k\le4}|\det(V_b(s_i),V_b(s_j),V_b(s_k))|\gtrsim a^C .
\]
\textbf{Transversality of a direction and a plane.}\quad The propagation direction
$w(s)=(-s,-b,1)$ satisfies
\[
 V_b(s')\cdot w(s)=(s'-s)\big(b^2+(1-m_0)s'^2\big). \tag{C1}\label{epapp:special:C1}
\]
Excluding parameters close to the two roots of the quadratic factor ensures that the propagation
directions of each family are transverse to the constant-phase planes of the other two. Among
seven parameters separated by $C a$ at most two lie within distance $a$ of a root when the
separation constant is large. There remain enough parameters for the first transversality bound.
The root neighborhoods meet only a bounded number of cells of side $a$.

\par\noindent\textbf{The cubic model.}\quad
For $\psi(p,q)=pq+cp^3$ and velocity line $(A+Bp,p)$,
\[
 \Gamma(p)=(p,A+Bp-3cp^2,Ap+Bp^2-2cp^3),\qquad
 |\det(\Gamma'(p_i))_{i=1}^3|=36c^2\prod_{i<j}|p_i-p_j|,
\]
\[
 \Gamma'(p')\cdot(-A-Bp,-p,1)=(p'-p)(2B-6cp').
\]
Exclude the single root. For $\psi_m$ use the second velocity component $p=p_1+O(m)$.
The inverse velocity maps differ by $O_{C^k}(m)$ on the enlarged compact sets. Substitution
of the line with $|A|+|B|\lesssim a^{-1}$ costs $O_k(ma^{-C_k})$ in $C^k$.
Thus the tests persist for polynomially small $m$ against subpower separation and slope
losses. Arc-length reparametrization costs only fixed powers of $a$.

Let $1\ll B\le S^{1/5}$, let $\theta$ be a frequency square of side $B^{-1}$, and let $P$ be a
space-time cube in one half-open grid of side $B$. For a measurable set $X$ put
\[
 S_\theta(P)=B^{-3}\int\langle(z-z_P)/B\rangle^{-100}|Ef_\theta(z)|^2\,dz,\qquad
m_P=\omega(X\cap P).
\]
For the original phase use the records of Lemma~\ref{epapp:lem:plates} and compare the two normal
directions at the frequency center with all recorded normals in the unoriented metric. For the
model use Lemma~\ref{epapp:sc:tube} and compare the first coordinate with all recorded numbers.
Suppose that on $X$ these distances are at least $r$, where $C/B\le r\le1$ with a sufficiently
large constant. If each tube
\[
 |x+tu(\xi_\theta)-x_0|\le C'B,\qquad |t-t_0|\le C'B^2
\]
meets at most $M$ cubes with $m_P>0$, then
\begin{equation}\label{epapp:cur:tube}
 \sum_P m_P^{2/3} B S_\theta(P)
 \lesssim_\eps S^{2/3+\eps}r^{-1/3}\min(1,M/B)^{1/3}\|f_\theta\|_2^2 .
\end{equation}

For the model use \eqref{epapp:sc:tubebound}. For the original phase take root singular values
$\asymp B^{-1}$. By \eqref{epapp:eq:rootdrift} and Remark~\ref{epapp:rem:fixedsep},
\[
 |\xi-\xi_\theta|\lesssim B^{-1},\qquad
 \mathfrak H\lesssim r^{-1/3},\qquad V\lesssim M/B .
\]
The volume bound follows from $|\mathcal L_{A_0}P|\lesssim B^{-1}$ and the single-tube condition
for centers in a unit cube. Apply the weighted version of \eqref{epapp:eq:tube} to
$B S_\theta(P)$, retaining the original records on $X$.

\begin{lemma}[Three families along a common velocity line]\label{epapp:cur:exclude}
Work in a box of side $O(S)$ and write $E=E_\Phi$. Suppose each input has norm at most one. Take
the frequency regions from a common nested grid, each a union of cells of side $S^{-o(1)}$,
intersected as needed with the actual input support. The following conditions cannot hold
simultaneously.
\begin{enumerate}

\item There are three small frequency regions $A_i$ and a set of points of total mass $N$ on
which
$|Ef_{A_i}|\ge\lambda$ for all three families, with $N\lambda^2\ge S^{2/3-o(1)}$.
\item A velocity line is chosen measurably at each point. For a fixed $0<c_0<1/20$ take fine
squares of side comparable to $S^{-3c_0}$. The sum of the moduli of the outputs from all fine
squares in the three regions whose central velocities have distance greater than $C S^{-c_0}$
from the chosen line is at most $\lambda/100$.
\item The pairwise velocity separations, the absolute determinant of the lifted tangents and all
the absolute cross-family inner products above are bounded below by $S^{-o(1)}$. At each
retained point every frequency in the three actual supports is at distance at least $S^{-o(1)}$
from the corresponding records in the sense specified above. On the three short arcs obtained by
projection to the chosen line and lifting, the sum of the three lifted points has inverse
Lipschitz bound $S^{o(1)}$ as a function of the three parameters. These properties persist under
the rounding at precision $O(B^{-1})$ used below. Derivatives of each fixed order on the arcs
have at most subpower losses.
\end{enumerate}
\end{lemma}
\begin{proof}

Fix $0<t_0<c_0/8$ and use nested scales $S^{t_0/2^j}$, $0\le j\le4$, and the unit grid.
Round the smallest nonunit side dyadically and square upwards. Pigeonhole unit masses and then
child counts from fine to coarse, keeping maximal mass. For counts in $[2^k,2^{k+1})$
retain the $2^k$ heaviest children (mass loss at most $2$). Since $\lambda\lesssim1$ and
there are $O(S^3)$ unit cubes, a polynomial range of masses suffices. Total loss is $S^{o(1)}$.

The light-cube estimate below permits unit masses $\ge S^{-o(1)}$. At successive scales
$L,L^2$ the common child count is $L^{D+o(1)}$. At least one pair has $D\le9/4$, since otherwise
\[
 \#\{\text{smallest cubes in a largest cube}\}
 \ge S^{(9/4)(15/16)t_0-o(1)}
 \quad\text{but}\quad \#\lesssim S^{2t_0+o(1)}
\]
by quadratic growth.

\par\noindent\textbf{Trilinear orthogonality and pointwise choice of the
line.}\quad
In a cube $H$ of side $B=L$ or $L^2$ write $S_i(H)=\sum_{\theta\subset A_i}S_\theta(H)$, where
the squares $\theta$ have side comparable to $B^{-1}$. Use dyadic descendants of the common grid, of side in $((2B)^{-1},B^{-1}]$. Take these labels before intersecting with the actual supports. The long tubes may use concentric frequency squares of side $B^{-1}$. Round
the direction and offset of each selected line to a grid of mesh $B^{-1}$. Include all complete
squares $\theta$ whose central velocities lie within $O(B^{-1})$ of the rounded line $\Lambda$,
and denote the corresponding wave and sum of energies by $G_{i,\Lambda}$ and $S_{i,\Lambda}$.
Choose the implicit constant large enough that every omitted fine square contributes to the
error in the second hypothesis.

For fixed $\Lambda$, the support from $\theta$ is within $B^{-1}S^{o(1)}$ of $\Gamma(s_\theta)$.
The inverse Lipschitz bound confines the parameters of any sum-frequency fiber at resolution
$B^{-1}$ to intervals of length $B^{-1}S^{o(1)}$; the inverse velocity maps give $S^{o(1)}$
choices of squares. Take a Schwartz cutoff $\chi_H$ with $|\chi_H|\ge1$ on $H$ and Fourier
radius $O(B^{-1})$. Demodulation and reproduction give
$|Ef_\theta(z)|^2\lesssim\langle(z-z_H)/B\rangle^{100}S_\theta(H)$.
Writing $F_\Lambda=\chi_H\prod_iG_{i,\Lambda}$, Plancherel with the preceding multiplicity
and cutoff decay gives $\|F_\Lambda\|_2^2\lesssim S^{o(1)}B^3\prod_i S_{i,\Lambda}(H)$.
For $\omega_*$ restricted to any subset and $m_*=\sup_{\ell(Q)=1}\omega_*(Q)$,
\[
 \int_H\prod_i|G_{i,\Lambda}|^2\,d\omega_*
 \le \int|F_\Lambda|^2d\omega_*
 \lesssim m_* S^{o(1)}B^3\prod_i S_{i,\Lambda}(H).
 \tag{C2}\label{epapp:special:C2}
\]
Indeed $|F_\Lambda|^2\lesssim |F_\Lambda|^2*(1+|\cdot|)^{-10}$ by reproduction, and the
convolution of $\omega_*$ with this kernel is $\lesssim m_*$. By velocity separation,
two squares in different families determine $\Lambda$ up to $S^{o(1)}$ choices:
$\sum_\Lambda S_{i,\Lambda}S_{j,\Lambda}\le S^{o(1)}S_i S_j$ for $i\ne j$.
All selected waves are $\ge99\lambda/100$ in modulus on their assigned sets.
Sum \eqref{epapp:special:C2} on those sets and bound the third energy by $S_3$:
\[
 m_H\lambda^6\lesssim S^{o(1)} B^3\prod_i S_i(H).
 \tag{C3}\label{epapp:special:C3}
\]

On the restriction with mass per unit cube $\le S^{-\delta}$, reproduction inserts
$S^{-\delta}$ on the right of \eqref{epapp:special:C3}. At any tested scale, H\"older and
\eqref{epapp:cur:tube} on the disjoint frequency squares give
\[
 N_{\rm light}\lambda^2
 \lesssim S^{-\delta/3+o(1)}
 \prod_i\left(\sum_H m_H^{2/3} B\, S_i(H)\right)^{1/3}
 \lesssim S^{2/3-\delta/3+o(1)} .
\]
Light cubes cannot carry a subpower fraction of the required mass. Regularize using the actual
restricted masses.

\par\noindent\textbf{One line per large cube.}\quad
Put $K=L^2$. Applying \eqref{epapp:cur:tube} over all large cubes $H$ gives
\[
 \sum_H m_H^{2/3} K\big(\prod_i S_i(H)\big)^{1/3}
 \le S^{2/3+o(1)}.
\]
Compare with $N\lambda^2$ and discard large ratios to $m_H\lambda^2$. The retained $H$
have total mass $\gtrsim S^{-o(1)}N$ and $m_H\lambda^6=S^{o(1)}K^3\prod_i S_i(H)$.
By \eqref{epapp:special:C2} and the two-family count,
\[
 \sum_{\Lambda:\ \exists i,\,S_{i,\Lambda}<S^{-\delta}S_i}m_{H,\Lambda}
 \lesssim S^{-\delta+o(1)}m_H,\qquad
 \#\{\Lambda:\ \forall i,\ S_{i,\Lambda}\ge S^{-\delta}S_i\}
 \lesssim S^{2\delta+o(1)} .
\]
Here $m_{H,\Lambda}$ is the selected mass for $\Lambda$. Let $\delta\downarrow0$ slowly and
retain one line of mass $\ge S^{-o(1)}m_H$. For the $L$-children, the original mass bound
$m_P\le m_H L^{-D+o(1)}$ and pigeonholing leave $L^{D+o(1)}$ children with
$m_P=m_H L^{-D+o(1)}$.

\par\noindent\textbf{Plates from short frequency arcs.}\quad
Group the selected squares of side $K^{-1}$ for $H$ into squares $\tau$ of side $L^{-1}$,
writing $F_\tau$ for the complex sum in each group. By Taylor's formula the corresponding
frequency box has length $O(L^{-1})$ along the lifted tangent and both transverse widths
$O(L^{-2})$, up to subpower factors. The dual plates have thickness $L$, both long sides $K$ and
normal equal to the curve tangent. In each family we can assign nonnegative weights to the
plates, of total weight at most $L^{o(1)}$, so that
\[
 \sup_z\langle(z-z_P)/L\rangle^{-200}|F_\tau(z)|^2
 \lesssim L^{1+o(1)} S_i(H)\,w_i(\tau,P). \tag{C4}\label{epapp:special:C4}
\]

For each $(H,\tau)$ take $n_\tau$ to be the unit tangent of the lift at one projected center.
The projected centers vary by $O(L^{-1+o(1)})$; the transverse error is
$L^{o(1)}O(K^{-1}+L^{-2})$. For the child center $z_P$ use
\[
 a(P)=\left\lfloor L^{-1}(z_P-z_H)\cdot n_\tau\right\rfloor,\qquad
 w_i(\tau,P)=w_i(\tau,a(P)).
\]
Sum weights once per plate. Here $m_P$ is the actual selected mass and $m_H$ the parent mass
before line selection.

\textbf{Proof of \eqref{epapp:special:C4}.} After demodulation, anisotropic reproduction and Cauchy--Schwarz give
\[
 \max_{P:a(P)=a}\sup_z\langle(z-z_P)/L\rangle^{-200}|F_\tau(z)|^2
 \lesssim \frac{L^{o(1)}}{LK^2}\int |F_\tau(y)|^2
 \langle(y-z_H)/K\rangle^{-150}
 \langle(y-z_H)\cdot n_\tau/L-a\rangle^{-10}\,dy .
\]

The weights follow from $P\subset H$ and $a(P)=a$ (their exponents sum to less than $200$).
Sum first over $a$, using $\sum_a\langle v-a\rangle^{-10}\lesssim1$.
Cover the remaining weight by translates of squared cutoffs of bandwidth $O(K^{-1})$
with summable coefficients, dominated by the defining weight of exponent $100$.
Local Plancherel and bounded overlap of the enlarged squares yield
\[
 \sum_a\max_{P:a(P)=a}\sup_z\langle(z-z_P)/L\rangle^{-200}|F_\tau(z)|^2
 \lesssim L^{o(1)}\frac{K^3}{LK^2}\sum_{\theta\subset\tau} S_\theta(H).
\]
Divide each local maximum by $L S_i$ to obtain \eqref{epapp:special:C4} with
$\sum_{\tau,a} w_i(\tau,a)\le L^{o(1)}$.

Let $e_i(P)$ be the sum of the plate weights assigned to $P$. Applying the triple orthogonality
argument again on $P$ to the sums $F_\tau$, with the rapidly decreasing cutoff absorbing the
powers in \eqref{epapp:special:C4}, gives
\[
 m_P\lambda^6\lesssim L^{3+o(1)}\prod_i (L S_i e_i(P)).
\]
The reverse of \eqref{epapp:special:C3} on the large cube and $K=L^2$ now give $\prod_i e_i(P)\ge L^{-D-o(1)}$. Each
factor lies in $[L^{-D-o(1)},L^{o(1)}]$. Pigeonhole the three weights by dyadic size and order
\emph{simultaneously over all parents}, keeping a class of maximal total actual
mass.

\par\noindent\textbf{Three tube counts and a power saving.}\quad
Relabel the families and write $e_i(P)=L^{-d_i+o(1)}$ with $0\le d_1\le d_2\le d_3$ and $\sum
d_i\le D+o(1)$. Negative exponents tending to zero can be replaced by zero. Keep the plate
weights fixed in the remaining argument.

For a tube $T$ of family $i$ whose frequency square is used in a given parent, \eqref{epapp:special:C1} and its
model counterpart show that every plate $\Pi$ of family $j\ne i$ intersects the tube in length
at most $L^{1+o(1)}$. Enlarge the plate and tube by fixed factors to account for assignment by
cube centers. Interchanging sums within each such $H$ gives
\[
 \sum_{P\subset H,\ P\cap T\ne\varnothing} e_j(P)
=\sum_{\Pi} w_j(\Pi)\,\#\{P\text{ meets }T\text{ and is assigned to }\Pi\}
 \le L^{o(1)} .
\]
Each tube meets only a bounded number of parents $H$. Using for each family the smaller exponent
among the other two gives the three counts $L^{d_2+o(1)},L^{d_1+o(1)},L^{d_1+o(1)}$,
respectively.

\textbf{Restoring the complete inputs.} For each $\tau$ let $X_\tau$ consist of the finally
retained points in all parents in which this square contains a selected narrow arc piece. On
this union use the complete input $f_\tau$ again. Every fine square still omitted lies outside
the velocity strip. For each fixed $\tau$ combine the sets into $X_\tau$ before applying
\eqref{epapp:cur:tube} once. Thus $\sum_\tau\|f_\tau\|_2^2$ is counted only once. Let $\mathcal
T_i(H)$ be the set of squares $\tau$ in this family containing a selected piece in the parent.
Apply \eqref{epapp:special:C2} on the small cube $P$ to these complete squares. Their velocities are all within
$O(1/L)$ of the same line, and the $O(1/L)$ perturbation of each central propagation direction
is negligible compared to the cross-family inner product bounds. Thus
\[
 m_P\lambda^6\lesssim L^{3+o(1)}
 \prod_i\sum_{\tau\in\mathcal T_i(H(P))}S_\tau(P).
\]

Set $X_\tau^*=\bigcup\{P:P\text{ is a child corresponding to }X_\tau\}$ and
$(d'_1,d'_2,d'_3)=(d_2,d_1,d_1)$. By \eqref{epapp:cur:tube},
\[
 \sum_\tau\sum_{P\subset X_\tau^*} m_P^{2/3}L S_\tau(P)
 \lesssim S^{2/3+o(1)}L^{-(1-d'_i)_+/3}\sum_{\tau\text{ of family }i}\|f_\tau\|_2^2 .
\]
Take cube roots of the product bound, multiply by $m_P^{2/3}$, and apply H\"older in $P$:
\[
 \lambda^2\sum_P m_P\lesssim S^{2/3+o(1)}L^{-\gamma},\qquad
 \gamma=\frac{(1-d_2)_++2(1-d_1)_+}{9}\ge\frac{3-D}{9}-o(1).
\]
Here $d_2+2d_1\le\sum_i d_i$. With $D\le9/4$ and $L\gtrsim S^{t_0/16}$ this contradicts
$\lambda^2\sum_P m_P\ge S^{2/3-o(1)}$. All sums use the retained children and the original weights.
\end{proof}

\subsection{Selection of frequency pieces}\label{epapp:sec:selection}
We first select the principal terms on a box of side $O(S)$. We then recover these terms from
one global family of frequency labels. Each label denotes the full restriction $f_P=f\ind_P$.
The output point determines only whether that term is included.

\begin{proposition}[Pointwise selection of complete frequency pieces]\label{epapp:prop:select}
In the two settings of Corollary~\ref{epapp:en:gain} there exist a fixed exponent $\sigma>0$, which
may be taken below any prescribed positive upper bound, and $c>0$ with the following property.
For $a\asymp S^{-\sigma}$ the pieces described below can be selected so that on the full time
slab
\begin{equation}\label{epapp:sel:res}
 \int\left|Ef(z)-\sum_{P\in\mathcal A(z)}Ef_P(z)\right|^2d\omega(z)
 \lesssim S^{2/3-c}\|f\|_2^2 .
\end{equation}
The frequency partitions can be fixed in advance, with constants uniform over translates of the
grids.
\begin{enumerate}[label=(\roman*)]
\item For the model phase, $\mathcal A(z)$ consists of at most $C(1+\log S)^2$ complete strips
defined by intervals of length $a$ in the $p_1$ coordinate.
\item For the original phase we may take at most $C(1+\log S)^2$ grid squares of side $a$ and a
bounded number of complete angular groups. Assign each square by its center to a prescribed
sector of angular width $\asymp a$, then subdivide each group by the fixed finite coloring
below. Each square belongs to exactly one group. The squares and groups selected at any point
are disjoint.
\end{enumerate}
The parameters are uniform for fixed compact frequency domains and fixed scale
exponents.
\end{proposition}

Work first on a box of side $O(S)$ with $\|f\|_2=1$ and uncolored groups. Bisect the coarse
cells to a fine grid of width $\delta_f\asymp S^{-3c_0}$ (also in $p_2$ in the model).
Take
\[
 0<c_0<\min(1/20,\delta_1/4,\delta_2/100),\qquad c_0<\sigma_0/10\ \text{in the model}.
\]

Let $\mathcal T$ consist of occupied triples with central velocity triangle of doubled area
$>S^{-2c_0}$. The velocity error $O(S^{-3c_0})$ gives
\[
 \big|\det\big((- \nabla\Phi(\eta_i),1)_{i=1}^3\big)\big|\ge S^{-\delta_1}
 \quad((\theta_i)_{i=1}^3\in\mathcal T,\ \eta_i\in\theta_i).
\]
Set $V(z)=\max_{(\theta_i)\in\mathcal T}\min_i|Ef_{\theta_i}(z)|$, with empty maximum zero.

Let $\Lambda(z)$ pass through the farthest pair of central velocities with $|Ef_\theta(z)|>V(z)$.
If their diameter is $<S^{-c_0}$, take any line through one of them (any line for the empty set).
The triangle area formula gives
\[
 |Ef_\theta(z)|>V(z)\ \Longrightarrow\
 \operatorname{dist}(u_\theta,\Lambda(z))\lesssim S^{-c_0}.
\]
Sum the moduli over the exterior squares to define $B(z)$. There are $O(S^{6c_0})$ squares
and $O(S^{18c_0})$ triples. By Corollary~\ref{epapp:en:gain},
\begin{equation}\label{epapp:sel:bad}
 \int_{\mathrm{box}} B^2d\omega
 \lesssim S^{12c_0}\int_{\mathrm{box}}V^2d\omega
 \lesssim S^{2/3-\delta_2+30c_0}.
\end{equation}
Break ties in a fixed order.

Keep coarse cells within $C_*a$ of a record; inverse Lipschitzness gives $O(1)$ per record
(either normal branch, or $p_1$ for the model).
For the original phase with $\operatorname{dist}(0,\Lambda)<a$, keep the $O(1)$ angular groups
meeting the strip: $|\nabla\phi_0|\gtrsim1$ and $S^{-c_0}\ll a$ imply angular width $O(a)$.
The error is $\le B(z)$.

Otherwise choose $h\asymp a^{C_1}$, $C_1\sigma<c_0/10$. Use $h$-squares in the original phase
and $h$-intervals in $p_1$ in the model, each a union of whole fine squares.
In each unselected region meeting the strip in central velocity choose one such center and project
it onto $\Lambda$. The parameter is distance along $\Lambda$ for the original phase, and the
second velocity component for the model. In the model, two representatives $Ca$ apart in
$p_1$ give a corresponding gap $\gtrsim a$ in the second projected velocity component, hence
\[
 |n_1|\gtrsim a,\qquad \Lambda=\{(A+Bp,p):p\in\R\},\qquad
 |A|+|B|\lesssim a^{-1}.
\]
Without such a pair only $O(1)$ coarse model cells are needed. In either case, among seven
parameters $Ca$-separated, the geometric estimates give three with velocity gaps, absolute
tangent determinant and absolute cross-family inner products all $\ge2a^{C_2}$.
Choose $C_1$ large and $\sigma$ small so the $h,S^{-c_0},m$ errors preserve these tests
at threshold $a^{C_2}$ in the fixed enlarged domain.

Let $\mathcal T_{\mathrm{adm}}$ be the admissible triples (all three tests $\ge a^{C_2}$), and let $F_\omega(z)$
denote the output of a complete candidate region. Put
\[
 Z(z)=\max_{\{\omega_i\}\in\mathcal T_{\mathrm{adm}}}\min_{1\le i\le3}|F_{\omega_i}(z)|,\qquad
 \max\varnothing=0 .
\]

Keep cells containing candidates with $|F_\omega|>Z$. Their parameters cannot contain
seven $Ca$-separated points, by the definition of $Z$. Thus they fit in six $O(a)$ intervals,
each meeting $O(1)$ coarse cells by inverse velocity bounds (or $p_1$ spacing). With $Z=0$
in the direct cases, the omitted modulus is $\le B+Ch^{-2}Z$.

\par\noindent\textbf{Power saving.}\quad
We need
\[
 \sup_{\substack{\text{phase class, grid translates}\\
 c_{\rm grid}S^{-\sigma}\le a\le C_{\rm grid}S^{-\sigma}}}
 S^{-2/3+c}\int_{\mathrm{box}}h^{-4}Z^2\,d\omega\lesssim1 ,
\]
with the width factors including the fourfold enlargement below.
If this fails for all small fixed $\sigma,c>0$, choose a diagonal sequence in one phase class:
\[
 \sigma,c\downarrow0,\qquad a\to0,\qquad a^{-1},h^{-1}=S^{o(1)},\qquad
 \int Z^2\,d\omega\ge S^{2/3-o(1)} .
\]
Fix the exponents before taking $S$ large at each step. By \eqref{epapp:sel:bad} discard
$B>Z/1000$; by the ball bound discard $Z<S^{-3}$. Since $Z\lesssim1$, pigeonholing the
attaining triple, the dyadic height and the line direction and offset at mesh $h$
uses $S^{o(1)}$ classes. One class of mass $N$ satisfies
\[
 N\lambda^2\ge S^{2/3-o(1)},\qquad 2\lambda\le Z<4\lambda,\qquad
 \min_i |F_{\omega_i}|\ge2\lambda .
\]

For the model restrict the $p_2$ range of each $p_1$ region to a common short interval for all
points of this class. A fine square whose central velocity belongs to the strip
satisfies
\[
 \left|n_1(p_2+3c_*p_1^2)+n_2p_1-b\right|\lesssim S^{-c_0}+m
\]
where $n$ is the chosen unit normal and $b$ the offset. In a fixed class at scale $h$ the
parameters $n,b$ vary by $O(h)$. Since $|n_1|\gtrsim a$, for a fixed $p_1$ region all admissible
$p_2$ lie in one interval of length $O(h/a)$. Round this interval outwards to a union of cells
of side $h$. The discarded fine squares have total output modulus at most $B$. Thus each of the
restricted outputs still has modulus at least $\lambda$.

For the triple sum map $\mathcal G$ on the product of the three arcs, let $A$ be its derivative
at the reference parameters. The determinant bound gives $s_{\min}(A)\gtrsim a^{C_2}$, while
the arc lengths and reference displacements are $O(ha^{-C_3})$. On the enlarged product,
$\sup\|D\mathcal G-A\|\lesssim ha^{-C_4}$. Thus for $C_1>C_2+C_4+10$ and $h\asymp a^{C_1}$,
\[
 |\mathcal G(u)-\mathcal G(v)|\ge
 (s_{\min}(A)-O(ha^{-C_4}))|u-v|\gtrsim a^{C_2}|u-v|.
\]
Here $C_3,C_4$ depend on fixed-order derivatives, not on $C_1$. The resolutions $B^{-1}\ll h$
absorb rounding, and the coarse cells have record separation $r\asymp a$.
Lemma~\ref{epapp:cur:exclude} gives the contradiction and proves the local form of \eqref{epapp:sel:res}.

\label{epapp:sel:global}
Color the $a$-cells modulo four (only in the first coordinate for the model). For one color use
concentric $4a$-cells and cutoffs $\chi_P=1$ on $P$, supported in concentric $2a$-cells, with
$|\partial^\beta\chi_P|\lesssim_\beta a^{-|\beta|}$.
The enlarged supports in a color are disjoint and stay in a fixed enlarged domain.
The model uses a fixed cutoff in the second coordinate. Centers are unchanged, so the angular groups
are unchanged and the ratio of angular width to cell width changes by only a fixed factor.

Tile space by cubes $Q$ of side $S$, keep the original time interval of length $O(S)$ and
translate its center to zero, absorbing the shift into the inputs. Write $g_P=\mathcal
F^{-1}f_P$. On each $Q$ use
\[
f^Q_P=\chi_P\widehat{(\ind_{A Q}g_P)},\qquad F^Q=\sum_{P\text{ of this color}}f^Q_P
\]
as the local inputs, with $A$ a fixed dilation sufficiently large in terms of the speed bound.
Frequency disjointness and bounded spatial overlap give
\begin{equation}\label{epapp:sel:orth}
 \sum_Q\|F^Q\|_2^2\lesssim\sum_P\|f_P\|_2^2.
\end{equation}
Each new cell carries exactly the complete input $f_P^Q$ (possibly zero); the local selection
uses the same parameters for the comparable grid widths. With
\[
 K_{t,P}=(e^{it\Phi}\chi_P)^\vee,\qquad
 E_{Q,P}=E(f_P-f_P^Q)=K_{t,P}*(\one_{(AQ)^c}g_P),
\]
When $y\in Q+Sn$ and $y\notin AQ$ we have $|x-y+t\nabla\Phi|\gtrsim S\langle
n\rangle$. Use \eqref{epapp:eq:offkernel} with $q=a$ and Cauchy--Schwarz in space:
\[
 |E_{Q,P}(x,t)|\le C_M S (Sa)^{-M}
       \sum_{n\in\mathbb Z^2}\langle n\rangle^{-M}\|g_P\|_{L^2(Q+Sn)} .
\]
The mass bound $O(S^2)$ on an output box and discrete Young's inequality in the cube indices
give
\[
\sum_Q\int_{Q\times\text{time interval}}\!
\Big(\sum_{P\text{ of this color}}|E_{Q,P}|\Big)^2d\omega
 \lesssim_M a^{-2} S^4(Sa)^{-2M}\sum_P\|f_P\|_2^2 .
\]
Here $\#\{P\}\lesssim a^{-2}$. Choose $M$ large so the right side is rapidly decreasing in $S$.
This error bounds the difference of omitted sums for \emph{every} chosen union:
$\sup_{\mathcal J}|\sum_{P\in\mathcal J}E_{Q,P}|\le\sum_P|E_{Q,P}|$.
Sum the local bounds by \eqref{epapp:sel:orth}, then combine the finitely many colors.
The recovered inputs are the complete $f_P$, with the child grids fixed independently of selection.
\hfill$\square$

\subsection{Refinement along null directions}\label{epapp:sc:axes}
Apply Proposition~\ref{epapp:prop:select} in the model coordinates. Select the wider strips first:
a direct cover by null boxes of dimensions $m\times m^2$ would cost $m^{-1}$ in the square estimate.

Choose a continuous polar angle $\vartheta$ on a fixed small sector and set
\[
 b_\pm(\xi)=\log |\xi|\mp\vartheta/\sqrt{1-\alpha},
 \qquad v_\pm(\xi)=\frac{e_r\pm\sqrt{1-\alpha}\,e_\vartheta}{\sqrt{2-\alpha}} .
\]
These functions give smooth local coordinates. The coordinate map and its inverse
have uniformly bounded derivatives of each order.
Since $\nabla b_\pm\cdot v_\pm=0$, each level curve is tangent to the corresponding null direction.
In this section $\Omega$ denotes a square of side $m$ in the $(b_+,b_-)$ coordinates.
Frequency centers may range over a fixed dilate of $\Omega$.

\begin{lemma}[Labels for long plates]\label{epapp:sc:long}
Given $1\le H\le D_1\le T\lesssim R^{C_1}$, write $h=H/D_1$ and $L=D_1/T$.
Fix a branch $v=v_\pm(\xi)$. Let a long plate $\Pi$ be any translate of the set
\[
 |v\cdot(x+tu(\xi))|\le H,\qquad
 |v^\perp\cdot(x+tu(\xi))|\le D_1,\qquad |t|\le T .
\]
There is a measurable label $b_*(x,t)$ at each point such that for every admissible $\Pi$
and every $C_2m^2\le\delta\le m$,
\begin{equation}\label{epapp:sc:longest}
 \mu\{z\in\Pi:|b_*(z)-b_\pm(\xi)|\ge\delta\}
 \lesssim D_1T\min\!\left(1,\sqrt{h(L+m)/\delta}\right).
\end{equation}
Here $C_2$ is sufficiently large. The estimate also holds for fixed enlargements of the thickness.
\end{lemma}

\begin{proof}
On a given branch, $D^2\phi_0(\xi')v_\pm(\xi')$ and $\nabla b_\pm(\xi')$
are both perpendicular to $v_\pm(\xi')$ and have lengths comparable to one.
If two center labels differ by at least $\delta$, Taylor expansion therefore gives
\[
 |v_\pm(\xi')\cdot(u(\xi')-u(\xi))|\gtrsim\delta .
\]
The restriction $\delta\ge C_2m^2$ absorbs the Taylor error, so
\eqref{epapp:eq:plate-intersection} applies.
Tile in $(x+tu_0,t)$, with $u_0$ a center velocity, by cells of sides
$(D_1+mT,D_1+mT,T)$. Since $|u-u_0|\lesssim m$, a plate meets $O(1)$ cells, and a ball
cover gives mass $\lesssim(D_1+mT)T$ per cell. Apply the selection argument of
Subsection~\ref{epapp:sec:plates} with
\[
 A\asymp1+m/L,\qquad AH/(T\delta)\asymp h(L+m)/\delta .
\]
This proves \eqref{epapp:sc:longest}.
\end{proof}

\begin{lemma}[Selection on both axes]\label{epapp:sc:axeslemma}
Let $d=R^{-1/3}$. Fix $\sigma_0>0$, $0<\eta<\sigma_0$ and $d\le m\le R^{-\sigma_0}$.
Round $m^2R^\eta$ to a comparable dyadic subdivision length $w_0$ of $m$.
For $g$ supported in $\Omega$, at each point we can select at most $C(1+\log R)^3$
full strips of width $w_0$ along each axis. Their union $U(z)$ in $\Omega$ satisfies
\begin{equation}\label{epapp:sc:axeserror}
 \int|E_{\phi_0}g(z)-E_{\phi_0}(g\mathbf1_{U(z)})(z)|^2\,d\mu(z)
 \lesssim_{\eps,\eta,\sigma_0} R^{2/3+\eps-\eta/3}\|g\|_2^2 .
\end{equation}
The family of candidate strips is fixed. The preimage of each strip lies in a rectangle
of dimensions $O(m)\times O(w_0)$ oriented along a null direction.
\end{lemma}

\begin{proof}
Take $R$ large so $m^2\ll w_0\ll m$. Use the long-plate labels of Lemma~\ref{epapp:sc:long}
at dyadic $1\le H\le D_1\le T\lesssim_K R$ (the terminal determinant is $\gtrsim_K R^{-1}$).
There are $O_K((1+\log R)^3)$ labels per branch. Bisect each axis, stopping at the first interval
$I$ with $\operatorname{dist}(I,\{\text{labels on its branch}\})\ge C_4\ell(I)$.
Retain the full strips of the nonseparated intervals of length $w_0$. Each stopping interval
has a parent near a label, so there are polylogarithmically many per level.

On the complement let $\Theta=I_+\times I_-$ with separated intervals of lengths $a_\pm$.
Write $L_0=\max(a_+,a_-)$, $W_0=\min(a_+,a_-)$; let $Y_\Theta$ be the point set of this selection.
For $\xi_0$ the physical center and $J_0$ the derivative of the inverse coordinate map there,
\[
 w_0\le W_0\le L_0\le m,\qquad L_0^2/W_0\lesssim R^{-\eta},\qquad
 A_0=J_0\operatorname{diag}(a_+,a_-).
\]
The columns of $J_0$ are null, so the normalized Hessian at $\xi_0$ has zero diagonal and
off-diagonal entries $\asymp1$ in modulus. The nonlinear error $O(L_0^2)=o(W_0)$ gives bounded
root support.

If $RL_0W_0\ge1$, use a bounded right change of $A_0$ (and a fixed time rescaling)
for Proposition~\ref{epapp:prop:weighted}. Here
\[
 |\det A_0|\asymp L_0W_0,\qquad
 \nabla^j\Phi=O_j(L_0^2/W_0)\quad(j\ge3),\qquad
 |\Delta b_\pm|\lesssim a_\pm+L_0^2\lesssim a_\pm
\]
for descendant centers, by \eqref{epapp:eq:rootdrift}. Choose $C_4$ large; on $Y_\Theta$ the
record distances on both branches stay $\ge W_0$ in the fixed enlarged chart.
For descendant singular values $L',W'$ put $P'=L'W'$, $E=L'/W'$.
The long direction is $O(E^{-1})$ from a null direction, so after the velocity shear a fixed
plate enlargement suffices for cubes of side $s$:
\[
 H\asymp s/L',\quad D_1\asymp s/W',\quad T\asymp s/P',\quad
 D_1/T\lesssim m .
\]
By \eqref{epapp:sc:longest} at $\delta=W_0$,
\[
 G\lesssim\min(1,\sqrt{m/(EW_0)}),\qquad
 L_0^{1/3}(EG^2)^{1/3}\lesssim(L_0m/W_0)^{1/3}\lesssim R^{-\eta/3}.
\]
Now \eqref{epapp:eq:pointroot} bounds the integral on $Y_\Theta$ by
$C_\eps R^{2/3+\eps-\eta/3}\|g\one_\Theta\|_2^2$.

If $RL_0W_0<1$, shear by $u(\xi_0)$ and use spatial cells of sides $L_0^{-1},W_0^{-1}$ on
the entire time interval. Ball covering along time gives mass $O(R/W_0)$ per cell, since
$W_0\gtrsim d^2$. After demodulation and scaling by $(L_0,W_0,R^{-1})$ in physical space-time,
the bandwidth is bounded:
\[
 R L_0 W_0<1,\qquad RL_0^3\lesssim1 .
\]
Reproduction with a summable spatial weight and an integrable time weight, followed by
spatial Plancherel, gives
\[
 \sum_{\text{cells}}\sup|E_{\phi_0}(g\one_\Theta)|^2
 \lesssim L_0W_0\|g\one_\Theta\|_2^2,\qquad
 (R/W_0)L_0W_0=RL_0\le W_0^{-1}\lesssim R^{2/3-\eta}.
\]
At each output there are polylogarithmically many rectangles. By Cauchy--Schwarz,
disjointness at fixed side lengths and summation in the two lengths, absorb the log losses
in $\eps$ to get \eqref{epapp:sc:axeserror}. Finally $O(m^2)\ll w_0$ gives the strip containment.
\end{proof}

\begin{proposition}[Finite refinement]\label{epapp:sc:finite}
Fix $\sigma_0>0$ and $0<\epsilon<1/6$.
If $\diam\supp g\lesssim R^{-\sigma_0}$, there is a fixed indexed family of restrictions
$g_\theta$ of $g$ to sets of diameter $O(d)$, allowing repetitions with distinct indices,
such that $\sum_\theta\|g_\theta\|_2^2\lesssim\|g\|_2^2$.
There are measurable coefficients $\delta_\theta(z)\in\{-1,0,1\}$,
at most $C R^{3\epsilon}$ of them nonzero at each point, and some $c>0$ such that
\begin{equation}\label{epapp:sc:finiteerror}
 \int\left|E_{\phi_0}g(z)-\sum_\theta\delta_\theta(z)E_{\phi_0}g_\theta(z)\right|^2
 \,d\mu(z)\lesssim R^{2/3-c}\|g\|_2^2 .
\end{equation}
\end{proposition}

\begin{proof}
Reduce to $\sigma_0<1/8$. Choose the model exponents $\sigma,c_1>0$ from
Proposition~\ref{epapp:prop:select}, with $\sigma<\min(\sigma_0/10,1/6)$, then set
\[
 m_0=R^{-\sigma_0},\quad S_j=Rm_j^3,\quad m_{j+1}=m_jS_j^{-\sigma},\qquad
 n=\min\{j:m_j\le dR^\epsilon\}.
\]
For $j<n$, $S_j>R^{3\epsilon}$, and
\[
 \log_R(m_j/d)=(1-3\sigma)^j\log_R(m_0/d),\qquad
 n=O_{\sigma,\epsilon,\sigma_0}(1).
\]
Choose $\eta_j=\lambda100^j$ after the model exponents, with
$\sum_{j<n}\eta_j<\min(\epsilon/2,\sigma_0/4,\epsilon c_1)$.

Partition the input into $O(1)$ coordinate squares of side $m_j$.
Lemma~\ref{epapp:sc:axeslemma} gives the signed sum
$\one_{U_+}+\one_{U_-}-\one_{U_+\cap U_-}$, disjoint inside each family.
The short span $O(m_j^2R^{\eta_j})$ gives $O(R^{\eta_j})$ null boxes of width $O(m_j^2)$.
Recenter on the support: rotation $O(m_j)$ costs $O(m_j^2)$ in width.
By \eqref{epapp:sc:push} and the model selection, each box contributes
\[
 \begin{gathered}
 \#\{\text{selected intervals}\}\lesssim(1+\log R)^C,\qquad
 \diam(\text{preimage})\lesssim m_j S_j^{-\sigma}+m_j^2\lesssim m_{j+1},
 \\
 \text{squared error}\lesssim R^{2/3}S_j^{-c_1}\cdot\text{input energy},
 \qquad S_j^{-c_1}\le R^{-3\epsilon c_1}.
 \end{gathered}
\]
Iterate on full input restrictions to the preimages, using disjoint boundary conventions.
Inclusion--exclusion costs at most three in total candidate energy per stage; all other
partitions preserve it. Estimate full inputs before restricting the output point.

At the start of stage $j$ the number of active parents at each point is at most
$R^{\sum_{k<j}\eta_k+o(1)}$. The term $o(1)$ absorbs only fixed constants
and a bounded number of logarithmic factors.
Use \eqref{epapp:sc:axeserror} with $\eps=\eta_j/12$.
By pointwise Cauchy--Schwarz the two squared errors, divided by $R^{2/3}\|g\|_2^2$,
are bounded respectively by
\[
 R^{-\eta_j/4+\sum_{k<j}\eta_k+o(1)},\qquad
 R^{-3\epsilon c_1+\sum_{k\le j}\eta_k+o(1)}.
\]
Both exponents are bounded above by fixed negative constants.
There are only a bounded number of errors to sum.
Each final piece has diameter $O(dR^\epsilon)$ and can be partitioned into at most
$C R^{2\epsilon}$ disjoint pieces of diameter $O(d)$.
Since $\sum\eta_j<\epsilon/2$, the resulting number of active indices satisfies the stated bound.
\end{proof}

\subsection{Terminal plate estimates}\label{epapp:sc:dense}
Use normalized space-time coordinates $(X,t)$ and write
$\nu=R^{-2}(z\mapsto z/R)_\#\mu$.
Then $\nu(B_r)\lesssim r^2$ for $r\ge1/R$, and
$\int|\EE_Rg|^2\,d\nu=\int|E_{\phi_0}g|^2\,d\mu$.
A time translation only modulates the input, so we assume $|t|\le C$.
For this section and the next, fix
\[
 p=167/100,\qquad \beta=2/p-1=33/167,\qquad \gamma=19/100<\beta .
\]
Here $p$ is a Lebesgue exponent.

Let the columns of $A$ have lengths comparable to $l,w$, with $0<w\le l\lesssim1$.
Assume that the sine of the angle between them is bounded below by a positive constant.
Set $P=lw$, $K=RP$ and
\[
 \Psi(z)=P^{-1}\big(\phi_0(\xi_*+Az)-\phi_0(\xi_*)-u_*\cdot Az\big),
 \qquad Y=P^{-1}A^{\mathsf T}(X+t u_*).
\]
Assume that the model frequency domain lies in a fixed bounded convex set
and that $\Psi$ has uniformly bounded derivatives through order ten on a slightly larger neighborhood.

\begin{lemma}[Normalized bilinear estimate]\label{epapp:sc:bil}
Let $K\ge1$. Suppose that $D^2\Psi$ is uniformly sufficiently close to a constant
invertible symmetric matrix $H$ with $\|H\|+\|H^{-1}\|\lesssim1$.
For two inputs $g_i$, assume that for every pair $z,z'$ in their respective normalized frequency supports,
\begin{equation}\label{epapp:sc:sep}
 |z-z'|\asymp1,\qquad |(z-z')^{\mathsf T}H(z-z')|\gtrsim1 .
\end{equation}
Let $\nu'$ be the pushforward of $\nu$ under $(X,t)\mapsto(Y,t)$.
Let $M$ bound the $\nu'$-mass of every unit space-time cube. Then
\begin{equation}\label{epapp:sc:bilbound}
 \int|\EE_Rg_1\,\EE_Rg_2|\,d\nu
 \lesssim Rl K^{-\beta}(M/l)^{1-1/p}\|g_1\|_2\|g_2\|_2 .
\end{equation}
The constant may depend on the fixed lower bounds in \eqref{epapp:sc:sep}.
\end{lemma}

\begin{proof}
We verify the hypotheses of Candy's bilinear theorem \cite[Assumption 1.1 and Theorem 1.2, arXiv version]{Candy}.
Partition each support into a bounded number of small patches so that
\eqref{epapp:sc:sep} holds on slightly larger convex open neighborhoods.
Put $V=\nabla\Psi(z)-\nabla\Psi(z')$ and let $J$ rotate by $\pi/2$. By \eqref{epapp:sc:sep},
\[
 |V|\asymp1,\qquad
 (JV)^{\mathsf T}H(JV)=(\det H)V^{\mathsf T}H^{-1}V,\qquad
 |(D^2\Psi(z)JV)\wedge V|\gtrsim1 .
\]
For the last bound use $V=H(z-z')$ in the quadratic case, then perturb.
If $\Psi(z)+\Psi(b-z)=\Psi(\tilde z)+\Psi(b-\tilde z)$, then
\[
 (z-\tilde z)\cdot\int_0^1\bigl(\nabla\Psi(\zeta_u)-\nabla\Psi(b-\zeta_u)\bigr)\,du=0,
 \qquad \zeta_u=\tilde z+u(z-\tilde z).
\]
The averaged velocity differs from $V$ by $O(\text{patch diameter})$.
The wedge bound, also for the averaged Hessian on the segment, therefore gives
\[
 |(\nabla\Psi(z)-\nabla\Psi(\tilde z))\wedge V|\gtrsim|z-\tilde z|.
\]
Use convex neighborhoods, interchange the two families for the other condition, and use
the Hessian upper bound for the Lipschitz estimate. These give (A1)--(A2) with uniform constants.
Use cutoffs of diameter $\le d_0$ whose $d_0$-neighborhoods stay in these patches, and order
the families by Hessian norm. Candy then gives, since $5/(2p)<3/2$,
\[
 \|E_\Psi f_1\,E_\Psi f_2\|_{L^p(\R^3)}\lesssim\|f_1\|_2\|f_2\|_2 .
\]

For $f_i(z)=|\det A|^{1/2}g_i(\xi_*+Az)$ put
$F_i(Y,t)=K(E_\Psi f_i)(KY,Kt)$.
Then
\[
 |\EE_Rg_i|\asymp P^{-1/2}|F_i|,\qquad
 \|F_1F_2\|_p\lesssim K^{2-3/p}\|f_1\|_2\|f_2\|_2 .
\]
For $r\ge K^{-1}$ the preimage of $B_r$ has dimensions $O(wr)\times O(lr)\times O(r)$.
Use $O(l^{-1})$ balls of radius $O(lr)$, where $lr\ge1/(Rw)$, to get $\nu'(B_r)\lesssim lr^2$.
For the product of bandwidth $O(K)$ use reproduction and Jensen:
\[
 \sup_{Z_0}\int K^3(1+K|Z-Z_0|)^{-8}\,d\nu'(Z)
 \lesssim \sum_{m\ge0}K^3 2^{-8m} l(2^m/K)^2\lesssim lK .
\]
Thus $\|F_1F_2\|_{L^p(d\nu')}\lesssim(lK)^{1/p}\|F_1F_2\|_p$.
On a unit spatial square times the time interval, H\"older gives
\[
 P^{-1}K^{2-3/p}(lK)^{1/p}M^{1-1/p}=Rl K^{-\beta}(M/l)^{1-1/p}.
\]

For a spatial unit square $Q$ centered at $Y_Q$, apply \eqref{epapp:mixed:poly}
with $(x_0,t_0,b,T,m)=(Y_Q,0,1,1,2)$, phase $K\Psi(\cdot/K)$ and cutoffs at scale $K$ in
the chosen enlarged patches. The derivative hypotheses follow from $K^{1-a}\lesssim1$ for
$a\ge1$. Apply the local product bound to the finitely many terms, whose input norms are
bounded by $C h_{i,Q}$, where
\[
 h_{i,Q}=\|\langle\cdot-Y_Q\rangle^{-4}F_i(\cdot,0)\|_2,\qquad
 \sum_Q h_{1,Q}h_{2,Q}
 \le \prod_i\Big(\sum_Q h_{i,Q}^2\Big)^{1/2}\lesssim\|f_1\|_2\|f_2\|_2 .
\]
This proves the global bound on the time slab.
\end{proof}

Let $d=R^{-1/3}$. For a frequency set $F$ define
\[
 \mathfrak D(F,\nu)=d^{-1}\sup_{\Pi}\nu(\Pi),
\]
where $\Pi$ ranges over all translates of the following plates, with
$\dist(\xi,F)\le C_5 d$, $v=v_\pm(\xi)$ and $C_5$ a large fixed constant,
\[
 |t|\le C_5,\quad |v\cdot(X+t u(\xi))|\le C_5 d^2,\quad
 |v^\perp\cdot(X+t u(\xi))|\le C_5 d .
\]
Covering each plate by $O(d^{-1})$ balls of radius $O(d)$ gives $\mathfrak D(F,\nu)\lesssim1$.

\begin{lemma}[Density estimate at the terminal scale]\label{epapp:sc:density}
Suppose that $\supp g\subset F$ and $\diam F\le C d$.
For $C_5$ sufficiently large,
\begin{equation}\label{epapp:sc:densityest}
 \int |\EE_Rg|^2\,d\nu
 \lesssim R^{2/3}\mathfrak D(F,\nu)^\gamma\|g\|_2^2 .
\end{equation}
\end{lemma}

\begin{proof}
In the plate definition take $\xi$ in a fixed enlarged annulus. Fix $R_0$ so large that all the indicated neighborhoods avoid zero for $R>R_0$. For $2\le R\le R_0$ and $F\ne\varnothing$, use a frequency in $F$. Boundedly many translates of its plate cover each unit cube $Q$. Reproduction with a Schwartz kernel whose Fourier transform equals one on the Fourier support, followed by spatial Plancherel on the bounded time strip with rapidly decreasing tails, gives
\[
 \sup_Q\nu(Q)\lesssim_{R_0} d\,\mathfrak D(F,\nu),\qquad
 \sum_{Q:\, Q\cap\{|t|\le C\}\ne\varnothing}\sup_Q|\EE_R g|^2
 \lesssim_{R_0}\|g\|_2^2.
\]
This proves the claim since $\mathfrak D\lesssim1$. Henceforth $R>R_0$.
Fix both unit null directions at a support point. In each coordinate bisect the interval of
length $O(d)$ until the pair of children is nonadjacent, or until length $\asymp d^2$ (take all terminal pairs).
This partitions the ordered pairs; each interval at each scale has $O(1)$ partners.
For the product rectangles write
\[
 d^2\lesssim w\le l\lesssim d,\qquad K=Rlw,\qquad a=l/d,\qquad D_0=\mathfrak D(F,\nu).
\]
For each pair of rectangles at a fixed level, choose the center $\xi_*$
in the support of the first input. Take the two fixed directions scaled by $l,w$
as the columns of $A$. Both normalized inputs have support in a fixed bounded set.
We estimate the integral of the absolute product for one pair.

If $K\ge K_0\gg1$, both coordinates are separated: a terminal adjacent or identical pair would
give $Rlw\lesssim Rd^3=1$. The center moves by $O(d)$; hence, after division by $lw$, the Hessian
error and derivatives of order $3$ through $10$ are $O(dl/w)=O(K^{-1})$, since
$Kdl/w=Rdl^2\lesssim1$. Both normalized coordinate differences are $\asymp1$, giving \eqref{epapp:sc:sep}.

After the center-velocity shear, the preimage of a normalized unit cube has dimensions
$O(w)\times O(l)\times O(1)$. By a ball cover $M\lesssim l$. The thin direction rotates by $O(d)$,
adding thickness $O(dl)\lesssim w$; a cover by $O(w/d^2)$ plates then gives $M\lesssim D_0w/d$.
Substitute these two bounds into \eqref{epapp:sc:bilbound} and divide by $R^{2/3}$ and the input norms:
\begin{equation}\label{epapp:sc:cost1}
 C a K^{-\beta}\min(1,D_0 K/a^2)^{1-1/p}.
\end{equation}

When $K<K_0$ use $Y=R A^{\mathsf T}(X+t u_*)$ as spatial variable.
After subtracting the tangent plane the new phase is $K\Psi$.
Its required derivatives on a fixed bounded set are uniformly bounded because
$R(lw+dl^2+l^3)\lesssim_{K_0}1$.
The widths of the preimage of a unit cell are now $O(1/(Rl)),O(1/(Rw))$.
The larger width is $O(d)$, and the smaller is at least a constant times $d^2$.
The error from fixing directions adds only $O(d^2)$ to the thickness.
Thus the mass of a unit cell is at most
\[
 C\min\{(Rw)^{-1},D_0 d/(Rl d^2)\}.
\]
Here no separation is needed. On each cell use Cauchy--Schwarz on the compact frequency support and only the spatial localization
by \eqref{epapp:mixed:poly}, now with phase $K\Psi$ on the fixed bounded support.
Sum the products of the localized norms as in Lemma~\ref{epapp:sc:bil}.
The resulting bound is the unit mass bound times $C R^2 lw$ and the two input norms.
Dividing by $R^{2/3}$ and those norms gives at most
\begin{equation}\label{epapp:sc:cost2}
 C a\min(1,D_0 K/a^2).
\end{equation}

Bounded partner counts and Cauchy--Schwarz give $\sum_{\rm pairs}\|g_1\|_2\|g_2\|_2\lesssim
\|g\|_2^2$ at each level. Since $\gamma<\beta<1-1/p$, both \eqref{epapp:sc:cost1} and
\eqref{epapp:sc:cost2} are bounded by $C D_0^\gamma a^{1-2\gamma}K^\gamma\min(1,K^{-\beta})$.
Sum first in $K$ for fixed $l$ and then in $a$:
\[
 \sum_{a\lesssim1\ {\rm dyadic}}a^{1-2\gamma}
 \left(\sum_{K\le1\ {\rm dyadic}}K^\gamma+
       \sum_{K>1\ {\rm dyadic}}K^{\gamma-\beta}\right)\lesssim1 .
\]
This proves \eqref{epapp:sc:densityest}.
\end{proof}

Write
\[
 n_\pm(\xi)=\frac{(v_\pm(\xi),u(\xi)\cdot v_\pm(\xi))}
 {|(v_\pm(\xi),u(\xi)\cdot v_\pm(\xi))|},
 \qquad
 \mathcal N(F)=\{n_\pm(\xi):\xi\in F\}.
\]
We measure the distance between normals by the unoriented distance $\dist_\pm$.

\begin{lemma}[Common normal]\label{epapp:sc:record}
There is a measurable unit normal $n(z)$ depending only on $\nu,R$ and the fixed annulus
such that for every $C_6d\le r\le 1$, every $F$ and every measurable set
$Z\subset\{z:\dist_\pm(n(z),\mathcal N(F))\ge r\}$,
\[
 \mathfrak D(F,\nu|_Z)\lesssim(d/r)^{1/2},
\]
where $C_6$ depends on the fixed constants in the plate definition.
\end{lemma}

\begin{proof}

In each $d$-cube use the field of normals from Lemma~\ref{epapp:lem:plgreedy} at thickness $C_5d^2$;
each point receives the normal of the first selected slab containing it, or a fixed default. Rescaling by $R$ is allowed
since $Rd^2\ge1$. Candidate plate normals are within $O(C_5d)$ of $\mathcal N(F)$, hence
at distance $\ge r/2$ from the recorded normals on $Z$. The mass bound in each cube is
$Cd^2(d/r)^{1/2}$; a plate meets $O(d^{-1})$ cubes. Thus
\[
 \mathfrak D(F,\nu|_Z)\lesssim d^{-1}\,d^{-1}\,d^2(d/r)^{1/2}=(d/r)^{1/2}.
\]
\end{proof}

\begin{proposition}[Separation from the recorded normal and between patches]\label{epapp:sc:far}
Fix $\sigma_0>0$ and $0<\epsilon_0<1/3$.
Let $F$ have diameter at most $C R^{-\sigma_0}$.
If $\supp g\subset F$ and
$\dist_\pm(n(z),\mathcal N(F))\ge c_0 dR^{\epsilon_0}$ on $Z$,
then for some $\omega_1>0$,
\begin{equation}\label{epapp:sc:oneside}
 \int_Z |\EE_Rg|^2d\nu\lesssim R^{2/3-\omega_1}\|g\|_2^2.
\end{equation}
Let $F_1,F_2$ satisfy the same diameter bound in a common sufficiently small fixed sector.
If $\dist(F_1,F_2)\ge c_0 dR^{\epsilon_0}$ and $g_i$ are supported in the respective sets,
then for some $\omega>0$,
\begin{equation}\label{epapp:sc:pair}
 \int|\EE_Rg_1\,\EE_Rg_2|\,d\nu
 \lesssim R^{2/3-\omega}\|g_1\|_2\|g_2\|_2 .
\end{equation}
The constants may depend on $\sigma_0,\epsilon_0,c_0>0$.
\end{proposition}
\begin{proof}
Apply Proposition~\ref{epapp:sc:finite} with $\epsilon<\epsilon_0/200$ in normalized
coordinates. Each terminal essential support $F_\theta\subset\overline F$ has diameter
$O(d)$ and retains the separation by continuity. With $r=c_0dR^{\epsilon_0}$,
Lemmas~\ref{epapp:sc:record} and~\ref{epapp:sc:density} give
\[
 \mathfrak D(F_\theta,\nu|_Z)\lesssim R^{-\epsilon_0/2},\qquad
 \int_Z|\EE_Rg_\theta|^2\,d\nu\lesssim R^{2/3-19\epsilon_0/200}\|g_\theta\|_2^2.
\]
Combine the total energy, pointwise factor $O(R^{3\epsilon})$ and
\eqref{epapp:sc:finiteerror}. Bounded $R$ uses Lemma~\ref{epapp:thm:frac}.
For \eqref{epapp:sc:pair}, the normal images of the two branches stay a fixed distance
apart on a small sector, and each branch has a Lipschitz inverse. Hence
$\operatorname{dist}_{\pm}(\mathcal N(F_1),\mathcal N(F_2))\ge c'dR^{\epsilon_0}$.
Partition into two sets where the respective distances from the recorded normal are
$\ge(c'/3)dR^{\epsilon_0}$. On each use \eqref{epapp:sc:oneside} for that input and
Lemma~\ref{epapp:thm:frac} with loss $R^{\omega_1/2}$ for the other; Cauchy--Schwarz gives
$\omega=\omega_1/4$.
\end{proof}

\subsection{Estimates on small patches}\label{epapp:sc:smallsec}

\begin{lemma}[Nearby pairs along a null direction]\label{epapp:sc:short}
Use a common center and the two branches in \eqref{epapp:sc:model}.
Let $K=Rm^3\gg1$ and $Km\le1$.
Suppose that both inputs $g_1,g_2$ are supported in the region $\xi_*+A_m p$
with $p$ in a fixed bounded set. Suppose that the projections of their model supports
onto the $p_1$ axis are separated by at least $c K^{-1/5}$ for a fixed $c>0$.
Then for some $\omega>0$,
\begin{equation}\label{epapp:sc:shortest}
 \int|\EE_Rg_1\,\EE_Rg_2|\,d\nu
 \lesssim R^{2/3} K^{-4\omega}\|g_1\|_2\|g_2\|_2 .
\end{equation}
\end{lemma}
\begin{proof}
By the relation between normalized and original coordinates and \eqref{epapp:sc:push},
the left side equals $D m^{-2}$ times the integral of the absolute model product against $\mu'_m$.
Apply Lemma~\ref{epapp:sc:aux} with $\ell=K^{-1}$ and $R_*=K^4$.
The images of the same model supports under $p\mapsto\xi_*+A_\ell p$
each have diameter $O(K^{-1})\lesssim R_*^{-1/5}$.
Since $v,w$ form a uniformly well-conditioned basis, the distance between the two images is at least
\[
 c'\ell K^{-1/5}=c'K^{-6/5}\gg K^{-19/15}=R_*^{-1/3+1/60}.
\]
Thus Proposition~\ref{epapp:sc:far} applies to the auxiliary measure with $\sigma_0=1/5$ and $\epsilon_0=1/60$.
Writing \eqref{epapp:sc:pair} in the original coordinates gives $B_*\lesssim R_*^{2/3-\omega}$
in \eqref{epapp:sc:auxbinary}. Combining the two changes of variables, we obtain the factor
$m^{-2}\ell^2R_*^{2/3-\omega}=m^{-2}K^{2/3-4\omega}=R^{2/3}K^{-4\omega}$
as claimed. This use of the auxiliary scale relies only on the separation estimate \eqref{epapp:sc:pair}.
\end{proof}

\begin{lemma}[Lossless estimate on small patches]\label{epapp:sc:small}
Fix $\sigma_0>0$. If $\diam\supp g\lesssim R^{-\sigma_0}$, then
\begin{equation}\label{epapp:sc:smallest}
 \int|\EE_Rg|^2\,d\nu
 =\int|E_{\phi_0}g|^2\,d\mu
 \lesssim_{\sigma_0} R^{2/3}\|g\|_2^2.
\end{equation}
The only assumptions on the measure are the preceding two-dimensional growth and time support bounds.
\end{lemma}
\begin{proof}

Use the first disjoint-closure pair of simultaneous dyadic descendants, stopping at side
$O(d)$. At scale $jd$ ($j$ dyadic), each separated pair has
\[
 \ell(Q_1)\asymp\ell(Q_2)\asymp\operatorname{dist}(Q_1,Q_2)\asymp jd,\qquad
 \sup_{Q_i}\#\{Q_{3-i}: Q_1\sim Q_2\}\lesssim1.
\]
The remaining pairs are adjacent or identical. For each scale,
$\sum_{Q_1\sim Q_2}\|g_{Q_1}\|_2\|g_{Q_2}\|_2\lesssim\|g\|_2^2$.
For large $R$ the support lies in one small sector.

\par\noindent\textbf{Distances at least $d R^{1/30}$.}\quad
For $j\ge R^{1/30}$ take $\epsilon_0=1/40$ in \eqref{epapp:sc:pair}.
The gain $R^{-\omega}$ absorbs the sum over these $O(\log R)$ levels.

\par\noindent\textbf{Intermediate distances.}\quad
Suppose $j_0<j<R^{1/30}$, where $j_0$ is a sufficiently large fixed constant.
Set
\[
 l_0=jd,\qquad W=d^2j^{9/2},\qquad m=\sqrt W,\qquad K=Rm^3=j^{27/4}.
\]

Fix the null basis at a support point for each parent pair and subdivide into subsquares
of sufficiently small fixed relative size. Since the basis is uniformly well conditioned,
one axis can be ordered first so that all pairs in the two subsquares satisfy
\[
 |\Delta\xi_{\rm long}|\asymp l_0,\qquad W/l_0=dj^{7/2}\ll1.
\]
Apply one-dimensional Whitney decomposition in the other coordinate down to width $W$.

For separated short coordinates of distance $w'\gtrsim W$, scale by $l_0,w'$ in the fixed
directions about a support point. If $w'>l_0$, they are comparable and may be interchanged.
The basis changes by $O(l_0)$ between the two centers. The normalized phase satisfies
\[
 \|D^2\Psi-H\|_\infty+\sum_{a=3}^{10}\|D^a\Psi\|_\infty
 \lesssim l_0^2/w'\lesssim j^{-5/2},
\]
where $H$ is the Hessian of the mixed quadratic form. For $j_0$ large apply
Lemma~\ref{epapp:sc:bil} with $M\lesssim l_0$. Bounded partner counts at each short-axis level
and the geometric sum give the coefficient relative to $R^{2/3}$:
\[
 \sum_{w'\gtrsim W\ {\rm dyadic}} C j(Rl_0w')^{-\beta}
 \lesssim j(Rl_0W)^{-\beta}=j^{1-(11/2)\beta}=j^{-29/334}.
\]
For adjacent or identical short intervals the common box has sizes $O(l_0),O(W)$.
Use the same null branch at a support point and normalize as in \eqref{epapp:sc:model}.
The transverse change is $O(l_0^2)=O(j^{-5/2}W)$, while the long separation stays $\gtrsim l_0$.
Both supports fit an $O(m)\times O(m^2)$ box, with
\[
 Km=dj^9\lesssim R^{-1/30},\qquad l_0/m=j^{-5/4}\ge K^{-1/5}=j^{-27/20}.
\]

Lemma~\ref{epapp:sc:short} gives the relative bound $C K^{-4\omega}=C j^{-27\omega}$.
We first sum over short-axis partners within each pair of parent squares and then over parent pairs.
Thus the basis can vary with the parent pair.
Both powers of $j$ are summable over dyadic scales.

\par\noindent\textbf{Terminal pairs.}\quad
For $j\le j_0$ and for the remaining adjacent pairs, each input support has diameter at most $C d$.
Lemma~\ref{epapp:sc:density} and $\mathfrak D\lesssim1$ give the desired estimate directly.

For these pairs apply Cauchy--Schwarz to the two square estimates and sum the
boundedly many partners. The other scales give
\[
 O(R^{-\omega}\log R)+
 \sum_{j_0<j<R^{1/30}\ {\rm dyadic}}O(j^{-29/334}+j^{-27\omega})=O(1)
\]
after division by $R^{2/3}$ and the summed input energies.
\end{proof}

\subsection{Narrow sectors}\label{epapp:sec:radial}
In this section $E=E_{\phi_0}$, $u=\nabla\phi_0$ and $\mathfrak J=R^{2/3}$.

Let $\mathcal Y$ be the time slab supporting $\mu$. With $\pi_x(x,t)=x$, assume
\[
 \mathcal Y\subset\{|t|\le CR\},\qquad (\pi_x)_\#\mu\lesssim dx .
\]
This includes graph measures of measurable time choices. All masses and selections refer
to $\mu$. Use finitely many selections per bounded box and countably many boxes.
For finite spatial truncations select a pointwise error minimizer with fixed tie order;
it does not depend on the truncation, so passage to the full slab is by monotone convergence.

\begin{proposition}[Radial selection in a narrow sector]\label{epapp:rb:result}
Fix a compact annulus $0<r_-\le|\xi|\le r_+<\infty$, an exponent $s>0$ and a unit vector $e$.
Let $g$ be supported in that annulus at angles at most $C R^{-s}$ from $e$.
There exist $0<\sigma<\min(s,1/10)$ and $c>0$ with the following property.
Partition the radii into regular intervals $A$ of length $b\asymp R^{-\sigma}$
and denote the restrictions by $g_A$.
At each $z\in\mathcal Y$ one can select a collection $\mathcal A(z)$
of at most $C(1+\log R)^3$ intervals such that
\begin{equation}\label{epapp:rb:goal}
 \int_{\mathcal Y}
 \left|Eg(z)-\sum_{A\in\mathcal A(z)}Eg_A(z)\right|^2\,d\mu(z)
 \lesssim \mathfrak J R^{-c}\|g\|_2^2 .
\end{equation}
The intervals may be assigned using a measurable frequency label
that differs from the actual radius by at most $C R^{-s}$.
For example, assigning each fine frequency square the radius of its center
keeps the whole square intact.
The bound is uniform in a common translation of the grid.
One can take $\sigma$ smaller than any prescribed positive constant.
\end{proposition}

Fix finitely many $q$ satisfying $R^{-s}\le q\le b$ and $q\ge R^{-1/5}$.
Let $\xi$ range over a slightly larger compact annulus at angles at most $C_1 q$ from $e$.
Let $v$ be a unit null direction at $\xi$ on either branch.
Take $1\lesssim H\le D\le T\lesssim R^{C_2}$,
$h=H/D$ and $D/T\lesssim q$.
A long plate is a translate of the set
\[
 |v\cdot(x+t u(\xi))|\le H,\qquad
 |v^\perp\cdot(x+t u(\xi))|\le D,\qquad |t|\le T .
\]
We allow fixed changes in the thickness. Fix $r\ge C_3 q$.
For each triple of lengths, each $q$ and each branch, one may record a single radius at each point
such that, on every such plate $P$, the mass of points where the record differs from
the center radius by at least $r$ is at most
\begin{equation}\label{epapp:rb:plate}
 C DT\,\min\left(1,\sqrt{h q/r}\right) .
\end{equation}
Here $C_3$ is sufficiently large. We only use $r$ equal to a fixed multiple of $b$.
We may choose $C_3$ and this multiple sufficiently large.

Indeed, write $x=x_1 e+x_2 e^\perp$.
Tile the $(x_1,x_2,t)$ coordinates by cells of side lengths $(T,D+qT,T)$.
Every test plate meets a bounded number of cells.
The projection bound gives mass $\lesssim T(D+qT)$ per cell.
Only the $e^\perp$ components of the velocities need to be $O(q)$.
The radial components may vary by a fixed amount.

For center radii separated by $\ge r$, the radial derivative of $|u|=\alpha|\xi|^{\alpha-1}$
and $|v'\cdot e|$ are bounded below. Since the angular error is $O(q)$,
\[
 |v'\cdot(u-u')|\gtrsim r .
\]
Apply \eqref{epapp:eq:plate-intersection} with separation $r$ and use the selection argument of Subsection~\ref{epapp:sec:plates} with
$A\asymp1+qT/D$ and $\delta=r$. Since $D/T\lesssim q$,
\[
 AH/(Tr)\lesssim h q/r ,
\]
giving \eqref{epapp:rb:plate}. Round the lengths up dyadically with fixed enlargements.
There are $O((1+\log R)^3)$ records for the fixed finite list of $q$.

Fix an interval $A$ of length $b$. Let $Y_A$ consist of the points at which all recorded radii
lie at distance at least $C_4 b$ from $A$, with $C_4$ sufficiently large.
Use the default label at all points left over by the plate selection.
Let $\theta$ be a frequency patch of diameter $O(q)$ in the support of $g_A$
and $f$ any input supported there.
Take any measurable subset $\mathcal X$ of $Y_A$.
Proposition~\ref{epapp:prop:weighted} and Corollary~\ref{epapp:cor:tube} give
\begin{equation}\label{epapp:rb:cap}
 \int_{\mathcal X}|Ef(z)|^2\,d\mu(z)
 \lesssim_\epsilon \mathfrak J R^\epsilon
            q^{1/3}(q/b)^{1/3}\|f\|_2^2.
\end{equation}
A second estimate retains local averages.
Let $P=q^{-1}$ be dyadic and let $B$ range over regular space-time cubes of side $P$.
Write $m_B=\mu(\mathcal X\cap B)$ and
$w_B(z)=(1+|z-z_B|/P)^{-100}$, where $z_B$ is the center. Then
\begin{equation}\label{epapp:rb:transfer}
 \sum_B m_B^{2/3}\|Ef\|_{L^6(w_B)}^2
 \lesssim_\epsilon \mathfrak J R^\epsilon(q/b)^{1/3}
           \min(1,M/P)^{1/3}\|f\|_2^2 .
\end{equation}
Here $M$ bounds the number of positive-mass cubes $B$ meeting any rectangular box
parallel to the $x_1,x_2,t$ axes with side lengths $C_5P^2,C_5P,C_5P^2$,
where $C_5$ is a sufficiently large constant.

For counting, extend each side of the box by $CP$ to include every cube touching its boundary.
The enlarged side lengths have the same orders of magnitude.
Multiplying the phase by $c$ and replacing time by $t/c$ preserves the spatial projection
and the shear $x+tu$. The time length changes by a fixed factor.

Use root singular values $\asymp q$ (fixed subdivision and normalization allowed).
Descendant centers stay $O(q)$ from the patch and $C_1q$ from the sector axis; choose
$C_4$ so the radius separation is $\ge C_3 b$ on $\mathcal X$. At a descendant with
singular values $L,W$ the pullback sides are
\[
 (H,D,T)\asymp(a/L,a/W,a/(LW)),\quad D/T\asymp L\lesssim q .
\]
Rotate by $O(W/L)$ to the null direction, increasing thickness by $O(H)$.
By \eqref{epapp:rb:plate}, $(L/W)^{1/3}G^{2/3}\lesssim(q/b)^{1/3}$.
The iteration gives $C_\epsilon\mathfrak J R^\epsilon(q/b)^{1/3}$, and the
pointwise root factor is $P_0^{2/3}(Cq^{-3})^{1/3}\lesssim q^{1/3}$.
This proves \eqref{epapp:rb:cap}.

For \eqref{epapp:rb:transfer}, group cubes by the unit cube containing the image center.
The pullback satisfies
\[
 |x+t u(\xi_\theta)-x_*|\lesssim P,\qquad |t-t_*|\lesssim P^2,\qquad
 |u(\xi_\theta)\cdot e^\perp|\lesssim P^{-1}.
\]
Hence its $x_2$ width is $O(P)$. There are at most $M$ positive-mass images, disjoint and
each of volume $O(P^{-1})$. Thus their union has volume $O(\min(1,M/P))$.
As in \eqref{epapp:eq:tube}, H\"older and reproduction give
$P_0^{1/3}\min(1,M/P)^{1/3}$ including the Jacobian. Common translations leave $M$ unchanged.

Let $A_1,A_2$ be nonadjacent intervals of length $b$.
The actual radii in the two frequency supports are separated by at least $b/2$.
Set $f_i=g_{A_i}$ and take $\mathcal X\subset Y_{A_1}\cap Y_{A_2}$.
Use cubes $B$ of side $P$ in the $(x_1,x_2,t)$ coordinates.
Here $q=P^{-1}\ll b$. Subdivide each group $A_i$ into radial slices $\theta$
by intersecting with a fixed grid of half-open intervals of length $q$.
Assign all boundary points by the same rule.
Write $f_{i,\theta}$ for the restrictions and define
\[
 S_i(B)=P^{-3}\sum_{\theta}\int w_B |Ef_{i,\theta}|^2,\qquad
 D_B=\sup_{u,v\in\R}
 \mu\{(x,t)\in\mathcal X\cap B:|x_1-u|\le1,\ |t-v|\le1\}.
\]
We have $D_B\lesssim\min(m_B,P)$ since the spatial projection has length $O(P)$ along $x_2$.
By H\"older and \eqref{epapp:rb:transfer}, summing over the disjoint input supports gives
\begin{equation}\label{epapp:rb:sumi}
 \sum_B m_B^{2/3}P S_i(B)
 \lesssim_\epsilon \mathfrak J R^\epsilon (P b)^{-1/3}
             \min(1,M/P)^{1/3}\|f_i\|_2^2 .
\end{equation}
For each positive-mass cube we also have
\begin{equation}\label{epapp:rb:prod}
 \int_{\mathcal X\cap B}|Ef_1(z)Ef_2(z)|\,d\mu(z)
 \lesssim b^{-C} P\sqrt{m_B D_B}\sqrt{S_1(B)S_2(B)} .
\end{equation}

To prove this, choose a translated and dilated Schwartz cutoff $\chi_B$
of modulus at least one on $B$, with Fourier support in a ball of radius $O(P^{-1})$.
The product times this cutoff has bandwidth $O(P^{-1})$ along $x_2$
and $O(1)$ along the other two axes.
A reproducing kernel and Cauchy--Schwarz give
\[
 \int_{\mathcal X\cap B}|Ef_1(z)Ef_2(z)|^2\,d\mu(z)
 \lesssim (D_B/P)\int|\chi_B Ef_1 Ef_2|^2.
\]
Indeed, we may dominate the reproducing kernel by
$C P^{-1}(1+|x_1|+|t|+|x_2|/P)^{-20}$.
Each unit square in $(x_1,t)$ contributes at most $C D_B$ of the selected mass,
and summation gives the bound.

The projection of the thickened supports to $(\xi_1,\xi_t)$ lies within $O(P^{-1})$ of
\[
 (r_1+r_2,\ r_1^\alpha+r_2^\alpha),\qquad |r_1-r_2|\gtrsim b .
\]
Fix the first coordinate to accuracy $O(P^{-1})$, with center $s'$. On the prescribed ordering,
$|\partial_r(r^\alpha+(s'-r)^\alpha)|\gtrsim_\alpha b$. Thus there are $O(b^{-1})$
first slices and $O(1)$ second slices for each. Plancherel with this multiplicity and
reproduction at scale $P$ for the demodulated slices give
\[
 \int|\chi_B Ef_1 Ef_2|^2\lesssim b^{-C}P^3 S_1(B)S_2(B).
\]
The decay of $\chi_B$ absorbs the weights. Combine with the $D_B/P$ kernel bound
and Cauchy--Schwarz in $d\mu$ to get \eqref{epapp:rb:prod}.

To combine \eqref{epapp:rb:prod} and \eqref{epapp:rb:sumi}, define on positive-mass cubes
\[
 \Gamma_B=P^{-1/3}m_B^{-1/6}D_B^{1/2}\lesssim1 .
\]

By \eqref{epapp:rb:prod} and Cauchy--Schwarz,
\[
 \int_\mathcal X|Ef_1 Ef_2|\,d\mu
 \lesssim b^{-C}P^{1/3}\sup_{m_B>0}\Gamma_B
     \prod_{i=1}^2\Big(\sum_B m_B^{2/3}P S_i(B)\Big)^{1/2}.
\]
Substitute \eqref{epapp:rb:sumi} to obtain
\begin{equation}\label{epapp:rb:balanced}
 \int_{\mathcal X}|Ef_1 Ef_2|\,d\mu
 \lesssim_\epsilon \mathfrak J R^\epsilon b^{-C}
       \min(1,M/P)^{1/3}\sup_{m_B>0}\Gamma_B\,\|f_1\|_2\|f_2\|_2 .
\end{equation}
In particular,
\[
 D_B\le P^{1-\eta},\ D_B\le m_B\ \Longrightarrow\ \Gamma_B\le P^{-\eta/3},
 \qquad
 m_B>P^{1+\eta},\ D_B\lesssim P\ \Longrightarrow\ \Gamma_B\lesssim P^{-\eta/6}.
\]

Fix $0<t_0<\min(s/4,1/20)$, take $P\asymp R^{t_0}$ dyadic and write $K=P^2$.
Here $K$ is the coarse cube size, independent of the fixed subdivision parameter
in the weighted estimate.
We need the preceding records only at the three scales $q=b,P^{-1},K^{-1}$.
First take $0<\sigma<t_0/2$. We will decrease it below.
Then $R^{-s}\ll K^{-1}<P^{-1}\ll b$ and all three scales are admissible.

On $\mathcal X=Y_{A_1}\cap Y_{A_2}$ let $\eta=1/16$. In each $K$-cube use three classes:
(i) the entire cube if $m_C>K^{1+\eta}$;
(ii) the remainder after successive removals of sets
$\{|x_1-u|\le1,\ |t-v|\le1\}$ of residual mass $\ge K^{1-\eta}$ in the other cubes;
(iii) the removed sets, at most $K^{2\eta}$ per cube.
Recompute the masses on each restriction. With scale $K$ in \eqref{epapp:rb:balanced},
(i) and (ii) give gains $K^{-\eta/6}$ and $K^{-\eta/3}$, respectively.
For (iii) use scale $P$. An enlarged transfer box has sides $O(P^2),O(P),O(P^2)$ in
$(x_1,x_2,t)$, meets $O(1)$ $K$-cubes and intersects each removed line neighborhood in
$O(1)$ $P$-cubes. Thus $M\lesssim K^{2\eta}=P^{4\eta}$ and the gain is $P^{-(1-4\eta)/3}$.
Adding gives

\begin{equation}\label{epapp:rb:two}
 \int_{Y_{A_1}\cap Y_{A_2}}|Eg_{A_1}(z)Eg_{A_2}(z)|\,d\mu(z)
 \lesssim_\epsilon \mathfrak J R^\epsilon b^{-C}
                      P^{-1/48}\|g_{A_1}\|_2\|g_{A_2}\|_2 .
\end{equation}
Here $C$ is a fixed geometric exponent independent of $\epsilon,\sigma$.

\begin{proof}[Proof of Proposition~\ref{epapp:rb:result}]
Take $\mathcal A(z)=\{A:z\notin Y_A\}$; each record adds $O(1)$ labels.
Expand the squared omitted sum. Adjacent and equal pairs use \eqref{epapp:rb:cap} with
$q=b$ and bounded partner counts. The remaining pairs use \eqref{epapp:rb:two} and
$(\sum_A\|g_A\|_2)^2\lesssim b^{-1}\|g\|_2^2$. Hence the error is bounded by
\[
 C_\epsilon\mathfrak J R^\epsilon
 \big(b^{1/3}+b^{-C-1}P^{-1/48}\big)\|g\|_2^2 .
\]
Choose $(C+1)\sigma<t_0/96$ and then $\epsilon<\min(\sigma/6,t_0/192)$.
For approximate radii the support width is $b+O(R^{-s})$ and nonadjacent separation is
$\ge b/2$. Subdivide within each group using actual radii, since $R^{-s}=o(q)$ at
$q=P^{-1},K^{-1}$.
\end{proof}

\begin{lemma}[Single-annulus estimate and reconstruction]\label{epapp:thm:annulus}
Let $R\ge2$ and let the input be supported in a fixed compact annulus.
For the graph measure $\nu$ of any measurable choice of time in $[0,1]$,
\[
 \int|\EE_R f|^2d\nu\lesssim R^{2/3}\|f\|_2^2 .
\]
There are also constants $b,c>0$ and two fixed frequency partitions,
each consisting of disjoint patches $P$ of diameter $O(R^{-b})$.
At each point one can select a collection $\mathcal S(z)$ of at most
$C(1+\log R)^C$ full patches in total from these two partitions such that
\begin{equation}\label{epapp:ann:recon}
 \int\left|\EE_R f(z)-\sum_{P\in\mathcal S(z)}\EE_R(f\ind_P)(z)\right|^2d\nu(z)
 \lesssim R^{2/3-c}\|f\|_2^2 .
\end{equation}
\end{lemma}
\begin{proof}
Apply the original-phase case of Proposition~\ref{epapp:prop:select}.
Write $a\asymp R^{-s}$ for its square size, with $0<s<1/20$.
Apply Proposition~\ref{epapp:rb:result} to the entire input of each prescribed angular group.
Only a bounded number of angular groups are selected at each point.
Apply Cauchy--Schwarz there and bound the squared error by a constant times the sum
of the squared errors over all groups. Each input piece is counted once.
The original squares form the first partition. The second consists of groups
indexed simultaneously by the center angle interval, the original color and
the center radius interval of a square. The label error is $O(a)$.
Since $\sigma<s$, take $b=\sigma$. Returning to normalized coordinates gives \eqref{epapp:ann:recon}.

The original measure $\mu=R^2(z\mapsto Rz)_\#\nu$ is supported in $0\le t\le R$
and projects onto Lebesgue measure in space.
Use the common normal of Lemma~\ref{epapp:sc:record} for $\nu$.
Set $d=R^{-1/3}$ and $r=R^{-1/6}$.
At a given point call a patch near if the $O(d)$-neighborhood of its actual support
contains a frequency whose normal on either branch lies within $r$ of the recorded normal.
By the inverse Lipschitz bounds for the two branches in \eqref{epapp:eq:zeronormals},
the qualifying frequencies on each branch lie in a ball of radius $Cr$ on a fixed small sector.
Since $r\ll a\ll R^{-b}$, each ball meets only a bounded number of squares.
The angular and radial label errors are at most $C a$, so only a bounded number
of groups from the second partition can qualify.
We may split at the boundaries of the fixed small sectors a bounded number of times.

Write $f_P=f\one_P$ and denote the near and far subsets of $\mathcal S(z)$ by
$\mathcal S_{\rm n}(z),\mathcal S_{\rm f}(z)$. We have
$\#\mathcal S_{\rm n}(z)\lesssim1$, $\#\mathcal S_{\rm f}(z)\lesssim(1+\log R)^C$ and
$\sum_P\|f_P\|_2^2\le2\|f\|_2^2$. Thus by Cauchy--Schwarz,
\begin{align*}
 \int\left|\sum_{P\in\mathcal S_{\rm n}(z)}\EE_R f_P\right|^2d\nu
 &\lesssim\sum_P\|\EE_R f_P\|_{L^2(d\nu)}^2
 \lesssim R^{2/3}\|f\|_2^2,\\
 \int\left|\sum_{P\in\mathcal S_{\rm f}(z)}\EE_R f_P\right|^2d\nu
 &\lesssim (1+\log R)^C\sum_P\int_{\{P\ {\rm far}\}}|\EE_R f_P|^2d\nu\\
 &\lesssim (1+\log R)^C R^{2/3-c'}\|f\|_2^2 .
\end{align*}
Use Lemma~\ref{epapp:sc:small} in the first line and Proposition~\ref{epapp:sc:far}
in the second ($r/d=R^{1/6}$). Add the error in \eqref{epapp:ann:recon}.
\end{proof}

\subsection{Separated annuli}\label{epapp:sec:mixed}

For $\supp\wh g_j\subset A_j$ and a common measurable $\tau:\R^2\to[0,1]$, use
\[
 R_j=N_j^\alpha,\quad a_j=R_j/N_j,\quad e_j=\|g_j\|_2,\qquad
 u_j(x,t)=R_j^{-1/3}U_tg_j(x),\quad u_j(x)=u_j(x,\tau(x)).
\]
The subscript $j,P$ restricts $\wh g_j$ to $\xi/N_j\in P$.

For every interval $I$ of length $T$ with $TR_j\ge1$, Lemma~\ref{epapp:thm:annulus} gives
\begin{equation}\label{epapp:mixed:window}
 \left\|R_j^{-1/3}\sup_{t\in I}|U_t g_j|\right\|_2
 \lesssim T^{1/3}\|g_j\|_2 .
\end{equation}
The same bound holds on a fixed enlarged annulus. For $I$ with left endpoint $t_I$ put
$R'=TR_j$ and $h(\zeta)=N_j\widehat{U_{t_I}g_j}(N_j\zeta)$. Then
\[
 (R'/N_j)U_{t_I+Ts}g_j\big((R'/N_j)X\big)
 =(2\pi)^{-2}\EE_{R'}h(X,s),\qquad \|h\|_2=2\pi\|g_j\|_2 .
\]
The dilation is isometric on spatial $L^2$. For $R'\ge2$ maximize on finite time grids and
apply \ref{epapp:thm:annulus}; pass to a dense grid by continuity.
For $1\le R'<2$, \eqref{time} with $D\lesssim R_j$ gives the same bound.

Fix $k>j$. In the variables $X=x/a_j$, $R=R_j$, set, for $l=j,k$,
\[
 \begin{aligned}
 D_l&=a_jN_l,\qquad F_l(X,t)=a_j(U_tg_l)(a_jX),\\
 \psi_l(\eta)&=R_l|\eta/D_l|^\alpha,\qquad
 \nabla\psi_l(\eta)=(a_l/a_j)\nabla\phi_0(\eta/D_l),\\
 V_l(X)&=R_l^{-1/3}F_l(X,\tau(a_jX)).
 \end{aligned}
\]
We have $D_k\ge D_j=R$, the bounds \eqref{epapp:secmass:der} are uniform in $k$, and $\int|V_j V_k|\,dX=\int|u_j u_k|\,dx$. The high wave may first be restricted to a frequency patch. With $H_k(B),h_{k,Q}$ as in Proposition~\ref{epapp:secmass:main}, for $R^{-1}\le S\le1$ we claim
\begin{equation}\label{epapp:mixed:high}
 \int_{C\cap\{\tau(a_jX)\in I\}} |V_k(X)|\,dX
 \lesssim S^{4/3}H_k(B),\qquad
 \int_Q|V_k(X)|\,dX\lesssim h_{k,Q}.
\end{equation}
Here $B=C\times I$ has side $S$ and $Q$ is a unit spatial square. Take $t_0\in I$ for which the weighted section norm is at most its root mean square. Use \eqref{epapp:mixed:poly} with $x_0=X_C$, $b=T=S$, $m=10$, and a cutoff to a fixed enlarged annulus dilated by $D_k$. The derivative bounds follow from $D_kS\ge1$ and the uniform velocity bound. On $B$ the polynomial factors are bounded and the new input norms are at most $C H_k(B)$. Since $SR_k\ge1$, \eqref{epapp:mixed:window} in $X$ coordinates gives $C S^{1/3}H_k(B)$ for the selected local $L^2$ norm. Multiply by $|C|^{1/2}=S$. For the second estimate take $b=T=1,t_0=0,m=3$.

Fix $|p|\le c_\alpha$, with $c_\alpha$ sufficiently small. Use the local coordinates
\begin{equation}\label{epapp:mixed:polar}
 \arg(\nabla\phi_0(\zeta)-p),\qquad |\zeta|
\end{equation}
on the fixed annulus. The angular derivative with respect to the original polar angle is $1+O_\alpha(|p|)$, giving uniform bi-Lipschitz bounds on small patches. In a low-frequency parent of relative diameter $\le C\sigma$, group points into angular intervals of width $q$ and then into radial intervals of width $q$, where $R^{-2/5}\le q\le\sigma\ll1$. Write $\theta$ for the resulting pieces.

\begin{lemma}[Unmarked radii]\label{epapp:mixed:rad}
Within each angular group of each parent, one can mark at most $C_\eps(1+\log R)^3$ radial intervals at each point so that every whole piece satisfies
\[
 \left\|\ind_{\{\theta\text{ unmarked}\}} V_{j,\theta}\right\|_2^2
 \lesssim_\eps R^\eps\sigma^{1/3}\|g_{j,\theta}\|_2^2 .
\]
\end{lemma}
\begin{proof}
Pass to $y=RX$, $s=R\tau(a_jX)$ and push $dy$ forward to this graph. Write $u=\nabla\phi_0(\zeta)$ and let $n$ be either unit null direction of the Hessian at $\zeta$. Centers may vary in the $O(q)$ neighborhood of the corresponding patch. For $1\lesssim H\le D\le T\lesssim_K R$ and $D/T\lesssim q$, consider translates of
\[
 |n\cdot(y+s u)|\le H,\qquad |n^\perp\cdot(y+s u)|\le D,\qquad |s|\le T .
\]
Use boxes of dimensions $T,D+\sigma T,T$ along the central velocity of the parent, its perpendicular and the time axis. The second component of every admissible velocity is $O(\sigma)$. Each plate meets boundedly many boxes, each of mass at most $C\sigma T^2$ by spatial projection.

For radii $r,r'$ with $|r-r'|\ge C_2q$, the speeds differ by $\gtrsim_\alpha C_2 q$.
The velocities are within $O(q)$ of a ray from $p$; its radial angle error is
$O_\alpha(|p|+q)$. Since $|n'\cdot(\zeta'/|\zeta'|)|=(2-\alpha)^{-1/2}$, we get
\[
 |n'\cdot(u-u')|\gtrsim_\alpha q
 \quad (|p|\le c_\alpha,\ C_2\gg1).
\]
Use \eqref{epapp:eq:plate-intersection} with separation comparable to $q$, then apply the selection argument of Subsection~\ref{epapp:sec:plates} with
$A\asymp\sigma T/D\gtrsim1$ (enlarge the constant if necessary) and $\delta=C_2q$.
Then $AH/(T\delta)\lesssim\sigma H/(qD)$. Mark intervals within $C_3q$ of the recorded
radius, with $C_3$ covering the allowed center displacements and $C_2q$. The mass where
a test interval is unmarked is $\lesssim DT\min(1,\sqrt{\sigma H/(qD)})$.
Dyadic rounding with fixed enlargements gives $O((1+\log R)^3)$ records and marks.

For a piece of diameter $O(q)$ take a normalized root matrix with $P_0\asymp q^2$, $L_0\asymp q$. Since $Rq^2\ge R^{1/5}$, Proposition~\ref{epapp:prop:weighted} applies. If we use $\phi=c\phi_0$ to normalize the Hessian determinant, we simultaneously replace $s$ by $s/c$. The spatial constraints are unchanged since $(s/c)\nabla\phi=s u$. The time length changes by a fixed factor.

At a descendant the singular values $L,W$ give $P=LW$, $E=L/W$, $L\lesssim q$.
A box of side $r$ pulls back to
\[
 (H,D,T)\asymp(r/L,r/W,r/P),\qquad
 \angle(\text{long singular vector},\text{null direction})=O(E^{-1}).
\]
The center stays $O(q)$ from the piece. Rotate after the center-velocity shear; the added
thickness is $O(D/E)=O(H)$. For the cubes and their groups the preceding mass bound gives
\[
 G\lesssim\min(1,\sqrt{\sigma/(qE)}),\qquad
 L_0^{1/3}(EG^2)^{1/3}\lesssim q^{1/3}(\sigma/q)^{1/3}=\sigma^{1/3}.
\]
Apply \eqref{epapp:eq:pointroot} and cancel $R^{2/3}$ upon returning to $V_{j,\theta}$.
\end{proof}

\begin{proposition}[Separated annuli]\label{epapp:mixed:cross}
Fix $0<b_0<1/10$. Let $P$ range over any finite or countable disjoint family of measurable pieces of relative diameter at most $C R_j^{-b_0}$ in band $j$. There exist $L_\alpha$ and $c>0$ such that for every $k\ge j+L_\alpha$,
\begin{equation}\label{epapp:mixed:crossbound}
 \int_{\R^2}\left(\sum_P |u_{j,P}|^2\right)^{1/2}|u_k|
 \lesssim_{b_0} R_j^{-c} e_j e_k .
\end{equation}
\end{proposition}
\begin{proof}
Bounded $j$ follows from the annular estimate. By monotone convergence we may use a finite family. In $X$ coordinates put $\lambda=R^{-d}$, where $0<d<1/40$ will be chosen below. Split band $k$ once into $O_\alpha(\lambda^{-2})$ patches of velocity diameter at most $c_*\lambda$, with $c_*>0$ small. Since $a_k/a_j=2^{-(1-\alpha)(k-j)}$, choose $L_\alpha$ so that all the high velocities have modulus at most the $c_\alpha$ in Lemma~\ref{epapp:mixed:rad}. Fix one high patch, of central velocity $p$ and input norm $h$. Let $Y$ be its $|V_k|$ and $h_Q$ its $h_{k,Q}$.

At a given stage let $\mathcal P$ consist of pieces of diameter $\lesssim\sigma$, initially $\sigma=R^{-b_0}$. In each parent use \eqref{epapp:mixed:polar} with $q=\lambda\sigma$ to form angular groups $A$ and radial pieces $\theta$. Unwrap the angle within each parent. There are $O(\lambda^{-1})$ groups per parent and $O(\lambda^{-1})$ radial pieces per group. Keeping the coordinates fixed for the high patch makes the constant in the diameter bound $\lesssim q$ independent of the stage. Put $z_A=V_{j,A}$ and write $|A-A'|$ for the distance between group indices. Then
\[
 |V_{j,P}|\lesssim\max_A |z_A|+
 \left(\sum_{|A-A'|>2}|z_A z_{A'}|\right)^{1/2}.
\]
Indeed, the neighboring terms in $(\sum_A|z_A|)^2$ contribute at most $5\max_A|z_A|\sum_A|z_A|$.

For $|A-A'|>2$, the determinant with third velocity $p$ has modulus at least $cq$. The two lower velocities are a fixed distance from $p$ and their angles differ by at least $q$ and at most $O(\sigma)$. Replacing $p$ by an actual high velocity costs $O(c_*\lambda\sigma)$. For small $c_*$ this gives \eqref{epapp:secmass:trans}. Set $S=(R\sigma)^{-1}$. In each unit square $Q$, group the points by $X\in C$ and $\tau(a_jX)\in I$. By \eqref{epapp:mixed:high} and \eqref{epapp:secmass:mix},
\[
 \begin{aligned}
 \int_Q |z_Az_{A'}| Y
 &\lesssim R^{-2/3} S^{-2+4/3} \sum_B A_1(B)A_2(B)H_3(B)\\
 &\lesssim_\eps R^\eps\lambda^{-C}
 \underbrace{R^{-2/3} S^{-2+4/3}\sigma^{-1/2}}_{\sigma^{1/6}}
 h_{A,Q}h_{A',Q}h_Q .
 \end{aligned}
\]
Here $h_{A,Q}$ is the weighted section norm of the unnormalized low wave for $A$. Each group has $O(\lambda^{-1})$ partners within its parent. Sum the products, apply Cauchy--Schwarz with measure $Y\,dX$, use $\int_Q Y\lesssim h_Q$, and apply Cauchy--Schwarz in $Q$. Since $\sum_{Q,A}h_{A,Q}^2\lesssim e_j^2$ and $\sum_Qh_Q^2\lesssim h^2$, we obtain
\[
 \int\left(\sum_{P\in\mathcal P}\ \sum_{|A-A'|>2}|z_A z_{A'}|\right)^{1/2}Y
 \lesssim_\eps R^\eps\lambda^{-C}\sigma^{1/12}e_j h .
\]
The exponent $C$ is independent of $\eps$.

Put $\mathcal I(\mathcal P)=\int(\sum_{P\in\mathcal P}|V_{j,P}|^2)^{1/2}Y$, and let
$\mathcal P'$ be the children. For the maximizing group in each parent use
Lemma~\ref{epapp:mixed:rad}. By Cauchy--Schwarz the marked part is
$O_\eps((1+\log R)^{3/2}\mathcal I(\mathcal P'))$; the unmarked part is at most
\[
 C\lambda^{-1/2}\|Y\|_2
 \left(\sum_{\theta\in\mathcal P'}
 \|\ind_{\{\theta\text{ unmarked}\}}V_{j,\theta}\|_2^2\right)^{1/2}
 \lesssim_\eps R^\eps\lambda^{-1/2}\sigma^{1/6}e_j h
\]
by \eqref{epapp:mixed:window} and the lemma. Together with the separated-group bound,
\begin{equation}\label{epapp:mixed:rec}
 \mathcal I(\mathcal P)\le C_\eps (1+\log R)^{3/2}\mathcal I(\mathcal P')
       +C_\eps R^\eps\lambda^{-C}\sigma^{1/12}e_j h .
\end{equation}
Iterate $\sigma\mapsto\lambda\sigma$ until $\sigma\le R^{-3/8}$, in at most $1+d^{-1}$
steps, with final $\sigma\ge R^{-2/5}$. On each final piece the phase oscillation is $O(R\sigma)$,
so \eqref{time} gives
\[
 \sum_{P\text{ final}}\|\sup_{0\le t\le1}|u_{j,P}(\cdot,t)|\|_2^2
 \lesssim R^{-2/3}(1+R\sigma)e_j^2\lesssim R^{-1/24}e_j^2,\qquad
 \mathcal I(\mathcal P_{\rm final})\lesssim R^{-1/48}e_jh .
\]
Sum the high patches, using $\sum h\lesssim\lambda^{-1}e_k$.
Choose $(C+2)d<\min(b_0/48,1/192)$ and then $\eps$ small; since $\sigma\le R^{-b_0}$
throughout, the powers absorb the logarithms in \eqref{epapp:mixed:rec}.
The initial $\mathcal P$ is independent of the high patch, so \eqref{epapp:mixed:crossbound} is uniform in $k$.
\end{proof}

\subsection{Summation at a common time}
\begin{proof}[Proof of Theorem~\ref{main}]
Put \(R_j=N_j^\alpha\) and let \(\supp\wh g_j\subset A_j\). For a measurable
\(\tau:\R^2\to[0,1]\) set
\[
 u_j(x,t)=R_j^{-1/3}U_tg_j(x),\qquad
 v_j(x)=|u_j(x,\tau(x))|,\qquad e_j=\|g_j\|_2 .
\]
By Lemma~\ref{epapp:thm:annulus} and dilation,
\begin{equation}\label{ep:single}
 \left\|\sup_{0\le t\le1}|u_j(\cdot,t)|\right\|_2\lesssim_\alpha e_j .
\end{equation}
By \eqref{epapp:ann:recon},
\[
 v_j\le \mathcal E_j+C(1+j)^C\sum_{\ell=1}^2
          \left(\sum_{P\in\mathcal P_{\ell,j}}|u_{j,P}(\cdot,\tau(\cdot))|^2\right)^{1/2},
 \qquad \|\mathcal E_j\|_2\lesssim R_j^{-c}e_j.
\]
Here \(u_{j,P}\) is \(u_j\) with its input restricted to \(N_j P\).
Within each \(\mathcal P_{\ell,j}\) the patches are disjoint, with diameter
\(O(R_j^{-b_0})\), taking \(0<b_0<1/10\) smaller if necessary.
Proposition~\ref{epapp:mixed:cross} bounds the integral of each square function against \(v_k\) by
\(C R_j^{-c'}e_j e_k\) for \(k\ge j+L_\alpha\).
Using \eqref{ep:single} on the error and absorbing \((1+j)^C\) into the
power saving gives, for some \(c_1>0\),
\begin{equation}\label{ep:pairs}
 \int_{\R^2}v_jv_k\lesssim_\alpha R_j^{-c_1}e_je_k
 \qquad (k\ge j+L_\alpha).
\end{equation}
The finitely many \(j\) with \(R_j<2\) are covered by \eqref{ep:single} and
an adjustment of the constant, using \eqref{time} for \eqref{ep:single} in the bounded-scale case.

For $J\ge1$, put $\|e\|_{\ell^2}^2=\sum_{j<J}e_j^2$ and
\[
 M_J=\max\left\{1,\
 \sup_{\substack{\tau:\R^2\to[0,1]\ \mathrm{measurable}\\
             \supp\wh g_j\subset A_j\ (0\le j<J),\ \|e\|_{\ell^2}=1}}
         \left\|\sum_{j<J}v_j\right\|_2\right\}
 \lesssim_\alpha 1+\sqrt J
\]
by \eqref{ep:single}. Fix $C_0>\max(3,(1-\alpha)^{-1})$.
By \eqref{ep:single}, \eqref{ep:pairs} and Cauchy--Schwarz,
\begin{align*}
 \sum_{j\le k<j+L_\alpha}\int v_jv_k
 &\lesssim_\alpha \|e\|_{\ell^2}^2,\\
 \sum_{1\le j,\,j+L_\alpha\le k\le C_0j}\int v_jv_k
 &\lesssim_\alpha \|e\|_{\ell^2}
       \sum_j (1+j)^{1/2}R_j^{-c_1}e_j
 \lesssim_\alpha\|e\|_{\ell^2}^2,\\
 \int v_0\sum_{0<k<J}v_k
 &\le \|v_0\|_2 M_J\|e\|_{\ell^2}\lesssim_\alpha M_J\|e\|_{\ell^2}^2.
\end{align*}
Here and below we sum over indices $<J$.

For the remaining terms fix \(j\ge1\). Put \(b=N_j^{-1}\), \(T=R_j^{-1}=b^\alpha\)
and \(Y_j=\sum_{C_0j<k<J}v_k\). Partition space into squares \(C\) of side \(b\)
and \([0,1]\) into intervals \(I\) of length \(T\), allowing the last interval
to extend past \(1\) and assigning each time endpoint once. Write
\[
 X_{CI}=C\cap\{x:\tau(x)\in I\},\quad
 H_C^2=\sum_{C_0j<k<J}\|\langle(\cdot-x_C)/b\rangle^{-6}g_k\|_2^2 .
\]
The local bound is
\begin{equation}\label{ep:local}
 \|\one_{X_{CI}}Y_j\|_2\lesssim_\alpha T^{1/3}M_J H_C .
\end{equation}
Take $\chi_k(\xi)=\chi(\xi/N_k)$, with $\chi=1$ on $1\le|\xi|\le2$ and supported in $1/2<|\xi|<4$.
For $1\le a\le6$ on $\supp\chi_k$,
\[
 b^{-a}|\nabla^a\chi_k|\lesssim(bN_k)^{-a}\lesssim 1,\qquad
 b^{-a}|\nabla^a\phi|\lesssim_\alpha (N_k^{\alpha-1}/b)(bN_k)^{1-a}\lesssim_\alpha1 .
\]
Apply \eqref{epapp:mixed:poly} with $(x_0,t_0)=(x_C,0)$, unit time scale and $m=3$.
On $C\times[0,1]$ the polynomial factors are bounded and the squared input norms
sum to $O(H_C^2)$ over $k$. Split the inputs into the annuli of index $k+r$, $r=-1,0,1$.
If \(w_k\) is one such piece, dilate
\(x=x_C+by,\ t=t_I+Ts\) with \(t_I\) the left endpoint of \(I\). For
\(\widetilde w_k(y)=b(U_{t_I}w_k)(x_C+by)\),
\[
 b(U_{t_I+Ts}w_k)(x_C+by)=U_s\widetilde w_k(y),\qquad
 R_k^{-1/3}=T^{1/3}2^{\alpha r/3}R_{k-j+r}^{-1/3}.
\]
For fixed \(r\) the indices \(k-j+r\) are distinct and belong to \([0,J)\).
Apply \(M_J\) with the selector \(s=(\tau(x_C+by)-t_I)/T\) on the dilated
\(X_{CI}\), extended by \(0\) elsewhere. The spatial dilation is isometric on
\(L^2\) with the factor \(b\), and the sum of the squared input norms is
\(O(H_C^2)\). This proves \eqref{ep:local}.

Put $p_{CI}=|X_{CI}|/b^2$ and $A_{CI}=b\sup_{C\times I}|u_j|$. At each $t$ the reproducing kernel at scale $b$ gives
\[
 \sum_C b^2\sup_C|\partial_t^\ell u_j(\cdot,t)|^2
 \lesssim R_j^{2\ell-2/3}e_j^2\qquad(\ell=0,1).
\]
Integrate from $t_I$ and use $TR_j=1$:
\[
 \sum_{C,I} A_{CI}^2\lesssim R_j^{1/3}e_j^2,\qquad
 \sum_I p_{CI}=1,\qquad \sum_C H_C^2\lesssim\sum_{C_0j<k<J}e_k^2.
\]
Using \eqref{ep:local} on each \(X_{CI}\) and then Cauchy--Schwarz, we obtain
\[
 \int v_jY_j\lesssim T^{1/3}M_J\sum_{C,I} A_{CI}p_{CI}^{1/2}H_C
 \lesssim R_j^{-1/6}M_J e_j\Big(\sum_{C_0j<k<J}e_k^2\Big)^{1/2}.
\]
Summing in $j$ gives $M_J^2\lesssim_\alpha 1+M_J$, hence $\sup_J M_J<\infty$.
Maximize the sum on a finite time grid, then pass to a dense grid.
With $g_j=R_j^{1/3}P_jf$ and by monotone convergence,
\[
 F_m(x):=\sup_{0\le t\le1}\sum_{j\ge m}|U_tP_jf(x)|,\qquad
 \|F_m\|_2^2\lesssim_\alpha \sum_{j\ge m}R_j^{2/3}\|P_jf\|_2^2\longrightarrow0.
\]
Since $F_m$ decreases, $F_m\downarrow0$ a.e. Thus
$U_tS_1f+\sum_{j\ge0}U_tP_jf$ converges uniformly in $t$ a.e. and agrees with
$U_tf$ in $L^2$ at each fixed $t$. In particular its value at $t=0$ is $f$ a.e.
Now \eqref{mainmax} follows from $\|F_0\|_2$ and \eqref{time}.

For the other time direction,
\[
 U_{-t}f(x)=\overline{U_t\overline f(x)}
 \xrightarrow[t\downarrow0]{} f(x)\qquad\text{a.e.}
\]
\end{proof}

\section[Proof of Theorem 1.2]{Proof of Theorem~\ref{divergence}}
\begin{lem}\label{lowerblock}
Let $L\ge1$, $0<T\le1$ and let $N$ be a sufficiently large dyadic integer depending on $\alpha,T$.
There exist a Schwartz function $g$ with $\supp\wh g\subset\{N\le|\xi|<2N\}$
and a finite set
$\mathcal T\subset[T/2,T)$ such that
\begin{align}
 \sup_{x\in\R^2,\,t\in\R}|U_tg(x)|&\le1,\qquad
 \max_{t\in\mathcal T}|U_tg(x)|\ge\tfrac34\quad (|x|\le L),
 \label{peak}\\
 \|g\|_{H^\sigma}&\asymp_\alpha LT^{-1/3}N^{\sigma-\alpha/3},
             \qquad 0\le\sigma\le\alpha/3 .
 \label{blocksize}
\end{align}
\end{lem}

\begin{proof}
For $e_1=(1,0)$ and $v=(1,\sqrt{1-\alpha})$,
$D^2\phi(e_1)=\alpha\operatorname{diag}(\alpha-1,1)$ and $D^2\phi(e_1)[v,v]=0$. Hence
\begin{equation}\label{nulltaylor}
 \phi(e_1+uv)=1+\alpha u+O_\alpha(|u|^3),\qquad |u|\le1/4 .
\end{equation}
Take $0\le\chi\in C_c^\infty(B(0,1))$ with $\int\chi=(2\pi)^2$. For $\kappa=\kappa(\alpha)>0$ small set
\[
 \begin{gathered}
 \Lambda=TN^\alpha,\quad d=4\pi/(\alpha TN^{\alpha-1}),\quad
 m=\lfloor\kappa N\Lambda^{-1/3}/d\rfloor\asymp_\alpha\Lambda^{2/3},
 \quad \rho=\kappa/L,\\
 \xi_k=Ne_1+kdv,\qquad \widehat g(\xi)=
 (m\rho^2)^{-1}\sum_{k=1}^m\chi((\xi-\xi_k)/\rho).
 \end{gathered}
\]
Since $(d/du)|Ne_1+uv|\ge1/2$ on $[0,md]$ and $d/2>2\rho$ for large $N$,
the packet radii are disjoint and ordered, in $[N,2N)$. Now
$(2\pi)^{-2}\|\widehat g\|_1=1$ and $\|g\|_2=\|\chi\|_2/(2\pi\rho\sqrt m)$
give the upper bound in \eqref{peak} and \eqref{blocksize}.
For $q=100m$ use $\mathcal T=\{T/2+\ell T/(2q):0\le\ell<q,\ \ell\in\mathbb Z\}$.
The phase increments modulo $2\pi$ have spacing $2\pi/q$, so some $t\in\mathcal T$ and $n\in\mathbb Z$ give
\begin{equation}\label{phasegrid}
 |d(x\cdot v+\alpha tN^{\alpha-1})-2\pi n|\le\pi/q.
\end{equation}

Write $\Phi_{x,t}(\xi)=x\cdot\xi+t\phi(\xi)$. By \eqref{nulltaylor},
\[
 \Phi_{x,t}(\xi_k)-\Phi_{x,t}(Ne_1)
 =kd(x\cdot v+\alpha tN^{\alpha-1})
    +O_\alpha\big(\Lambda(kd/N)^3\big).
\]
For $|x|\le L$ and $|\xi-\xi_k|\le\rho$, \eqref{phasegrid} gives
\begin{align*}
 |\Phi_{x,t}(\xi)-\Phi_{x,t}(Ne_1)-2\pi kn|
 &\le \frac{\pi m}{q}+C_\alpha\Lambda(md/N)^3
             +(L+C_\alpha TN^{\alpha-1})\rho\\
 &\le \frac{\pi}{100}+C_\alpha(\kappa^3+\kappa)
 \le\tfrac12 .
\end{align*}
Fix $\kappa$ this small before choosing $N$.
Taking the real part of
$e^{-i\Phi_{x,t}(Ne_1)}U_tg(x)$ gives at least $\cos(1/2)>3/4$.
\end{proof}

\begin{proof}[Proof of Theorem~\ref{divergence}]
Let $T_k=4^{-k}$, $\sigma_k=s_*k/(k+1)$, $R_0=1$ and $\mathcal Q_0=\{0\}$.
Use Lemma~\ref{lowerblock} with $(T,L,N)=(T_k,k,R_k)$ and set
$f_k=4^kg_k$, $\mathcal Q_k=\mathcal Q_{k-1}\cup\mathcal T_k$. The packet number is
$m_k\asymp_\alpha(T_kR_k^\alpha)^{2/3}$ and
$\|f_k\|_{H^{\sigma_k}}\asymp_\alpha4^k k T_k^{-1/3}R_k^{\sigma_k-s_*}$.
Write $f_k=\sum_{\ell=1}^{m_k}f_{k,\ell}$ in radial packet order and put
\[
 M_{k,t}=\max_{0\le p\le m_k}\left|\sum_{\ell\le p}U_tf_{k,\ell}\right|,
 \qquad W_k=\max_{t\in\mathcal Q_{k-1}}M_{k,t}.
\]
A prefix is a union of at most one dyadic block per scale. At each scale the square sum of
the evolved dyadic blocks has $L^2$ norm $\|f_k\|_2$ by Plancherel. Thus, for every $t$,
\[
 \|M_{k,t}\|_2\le(1+\lceil\log_2m_k\rceil)\|f_k\|_2,\qquad
 \sup_{L>0}|U_tS_L f_k|\le M_{k,t}+4^k/m_k .
\]
The last term bounds the one possible partial packet by its Fourier $L^1$ norm.
Choose dyadic $R_k>4R_{k-1}$ so that
\begin{equation}\label{tailchoice}
 \|f_k\|_{H^{\sigma_k}}+
 (\#\mathcal Q_{k-1})^{1/2}(1+\lceil\log_2m_k\rceil)\|f_k\|_2
 +4^k/m_k\le2^{-k}.
\end{equation}
For $f=\sum_k f_k$, $\sigma_k\uparrow s_*$ and annular orthogonality give
\[
 \sum_{k:\,\sigma_k\ge s}\|f_k\|_{H^s}\le\sum_k2^{-k}\quad(s<s_*),\qquad
 \|f\|_{H^{s_*}}^2=\sum_k\|f_k\|_{H^{s_*}}^2\gtrsim_\alpha
 \sum_k16^kk^2T_k^{-2/3}=\infty.
\]
By \eqref{tailchoice}, $\|W_k\|_2^2\le\sum_{t\in\mathcal Q_{k-1}}\|M_{k,t}\|_2^2\le4^{-k}$.
On the full-measure set $\{\sum_k W_k<\infty\}$, for every
$t\in\mathcal Q_\infty=\bigcup_k\mathcal Q_k$ and all sufficiently large $k$,
\[
 \sup_{L>0}|U_tS_Lf_k|\le W_k+2^{-k}.
\]
Thus $\sum_k U_tS_L f_k$ converges uniformly in $L$ there, and letting $L\to\infty$ gives
$\sum_k U_tf_k$. The fixed-$t$ $L^2$ limit identifies this sum with $U_tf$ on a common
full-measure set for the countably many $t$. On that set, for $k\ge |x|$, use
$\mathcal T_k\subset\mathcal Q_{i-1}$ for $i>k$ and \eqref{peak}:
\begin{align*}
 \max_{t\in\mathcal T_k}|U_tf(x)|
 &\ge\frac34\,4^k-\sum_{i<k}4^i-\sum_{i>k}W_i(x)\\
 &\ge\frac5{12}\,4^k-\sum_{i>k}W_i(x)\longrightarrow\infty .
\end{align*}
Concatenate the decreasing enumerations of $\mathcal T_k$. Then \eqref{blowup}
follows from
\[
 \max\mathcal T_{k+1}<T_{k+1}<T_k/2\le\min\mathcal T_k,\qquad
 T_k\longrightarrow0.\qedhere
\]
\end{proof}

\section*{Acknowledgments}
This work was supported by the National Natural Science Foundation of China (Nos. 12571109 and 12371105) and the National Key Research and Development Program of China (No. 2022YFA1005700).

\begingroup\scriptsize
\vspace{7.8bp}
\newcommand{\AuthorBlock}[2]{%
  \par\smallskip\noindent\textsc{#1}\par\vspace{5bp}\noindent#2\par\vspace{5bp}}
\newcommand{\ZJNU}{Department of Mathematical Science, Zhejiang Normal University, Jinhua 321004, Zhejiang, China}
\AuthorBlock{\ZJNU}{\textit{Email address}:\ \texttt{jcchen@zjnu.edu.cn}}
\AuthorBlock{Department of Mathematical Science, University of Wisconsin--Milwaukee,\\
Milwaukee 53211, Wisconsin, USA}{\textit{Email address}:\ \texttt{fandashan2@zjnu.edu.cn}}
\AuthorBlock{General Education College (Department of Military and Physical Education),\\
Jinhua University of Vocational Technology, Jinhua 321017, Zhejiang, China}%
{\textit{Email address, Corresponding author}:\ \texttt{zyliu0604@163.com}}
\AuthorBlock{\ZJNU}{\textit{Email address}:\ \texttt{202520500542@zjnu.edu.cn}}
\endgroup
\end{document}